\documentclass[10pt,a4paper]{amsart}
\usepackage[T1]{fontenc}
\usepackage{times}
\usepackage[left=3.3cm,right=3.3cm,top=3.7cm,bottom=3.2cm]{geometry}
\usepackage{amsmath,amssymb,mathrsfs,mathtools}
\usepackage{esint}
\usepackage{microtype}
\usepackage[hidelinks]{hyperref}
\hypersetup{bookmarksdepth=2}
\hypersetup{pdftitle={Growth conditions and quasiconvexity},pdfauthor={Judith Campos Cordero, Panas Kalayanamit and Jan Kristensen}}
\newtheorem{thm}{Theorem}[section]
\newtheorem{prop}[thm]{Proposition}
\newtheorem{lemma}[thm]{Lemma}
\newtheorem{cor}[thm]{Corollary}
\newtheorem{introtheorem}{Theorem}

\theoremstyle{remark}

\numberwithin{equation}{section}
\newcommand{\F}{\mathbf{F}}
\newcommand{\G}{\mathbf{G}}
\newcommand{\gradspace}{\mathcal G}
\newcommand{\R}{\mathbb R}
\newcommand{\C}{\mathbb C}
\newcommand{\M}{\mathbb R^{N\times n}}
\newcommand{\E}{\mathbb E}
\DeclareMathOperator{\Var}{Var}
\newcommand{\op}{\mathrm{op}}
\newcommand{\opn}[1]{\lVert #1\rVert_{\op}}
\newcommand{\dx}{\,\mathrm dx}
\newcommand{\dt}{\,\mathrm dt}
\newcommand{\pc}{\mathrm{pc}}
\newcommand{\rc}{\mathrm{rc}}
\newcommand{\T}{\mathbb T}
\newcommand{\tor}{\mathcal T}
\newcommand{\supp}{\operatorname{spt}}
\newcommand{\dd}{\,\mathrm d}
\newcommand{\qc}{\mathrm{qc}}
\newcommand{\BMO}{\mathrm{BMO}}
\newcommand{\loc}{\mathrm{loc}}
\newcommand{\HH}{\mathbb H}
\newcommand{\PP}{\mathbb P}
\newcommand{\cost}{\mathcal C}
\newcommand{\mean}[1]{\left\langle #1\right\rangle}
\DeclareMathOperator{\dist}{dist}
\DeclareMathOperator{\Div}{div}
\DeclareMathOperator{\Lip}{Lip}
\DeclareMathOperator{\co}{co}
\author[J.~{Campos~Cordero}]{Judith {Campos~Cordero}}
\address{Departamento de Matem\'{a}ticas, Facultad de Ciencias, Universidad Nacional Aut\'{o}noma de M\'{e}xico, Circuito exterior s/n, Ciudad Universitaria, C.P. 04510, Ciudad de M\'{e}xico, M\'{e}xico}
\email{judith@ciencias.unam.mx}
\author[P.~Kalayanamit]{Panas Kalayanamit}
\address{Department of Mathematics, Faculty of Science, Mahidol University, Bangkok, Thailand}
\email{panas.kal@mahidol.ac.th}
\author[J.~Kristensen]{Jan Kristensen}
\address{Mathematical Institute, Andrew Wiles Building, University of Oxford, Oxford OX2 6GG, United Kingdom}
\email{kristens@maths.ox.ac.uk}
\title{Growth conditions and quasiconvexity}
\date{28 December 2026}
\begin{document}
\begin{abstract}
Let a quasiconvex integrand be given in a neighborhood of a closed ball about zero in matrix space. For any $p\ge1$ we extend it to a quasiconvex integrand of the same regularity which equals $a|X|^p+b$ outside a prescribed larger concentric ball. We give the sharp condition on the radii for prescribing $c(1+|X|^p)$ and a criterion for polyconvex extension in terms of the minors.

For a compact set $K$ the extension problem leads to a question of M\"uller. If the distance of a sequence of gradients from $K$ tends to zero in $\mathrm L^1$, can we obtain convergence of the distance in $\mathrm L^\infty$ by changing the maps on sets of vanishing measure? We give a negative answer for path connected compact quasiconvex sets in $\M$ when $N\ge4$ and $n\ge2$. For $N\ge5$ we can take $K$ polyconvex. In four by two matrices the rank-one convex and quasiconvex hulls of a periodic gradient range coincide. A quartic polynomial is strongly quasiconvex in a connected neighborhood of this hull, yet its restriction to the hull has no global quasiconvex extension.

In two by two matrices we prove truncation and extension for several classes of compact quasiconvex sets, including all those of affine dimension at most two. For subsets of a $k$-Lipschitz graph in the conformal and anticonformal coordinates, $k<1$, the sharp exponent in the bound for the measure of the modification set is $1+k$. We also prove a sharp local energy estimate. For a family of planar polyconvex sets we compute the minimum area on which a given map of degree two must be changed and prove uniqueness of the optimal replacement.
\end{abstract}
\maketitle
\enlargethispage{3pt}
\tableofcontents

\section{Introduction}

Suppose we know an a priori bound on the gradient of a minimizer of a variational integral. Can we impose a growth condition of our choice on the integrand, retaining its values on the given ball and preserving quasiconvexity? What if we know more about the gradient, for instance that it takes values in a compact nonconvex set $K$?

The difficulty is already present in the quasiconvexity inequality at a single matrix $A\in K$. For a compactly supported test map $\varphi$ the gradient $A+D\varphi$ may be far from $K$ on part of the domain. Our first approach is to modify $x\mapsto Ax+\varphi(x)$ so that its gradient stays in the neighborhood where the integrand is given. To pay for the change in the integral we need an estimate for the measure of the set on which we modify the map.

This leads to M\"uller's question on truncating sequences of gradients. For a ball, his theorem gives the estimate we need. For general compact quasiconvex sets both truncation and extension can fail. In four by two matrices a single periodic map gives counterexamples to both assertions. In two by two matrices we obtain positive results for several classes of sets. Even in this case the least area on which we have to change a map can grow exponentially in a power of the reciprocal of the tolerance.

Let $N,n\ge1$. We write $\M$ for the space of real $N$ by $n$ matrices, $|X|$ for the Euclidean norm and $\opn X$ for the operator norm. We write $B_r=B_r(0)$ and denote by $tB$ the concentric dilate of a ball $B$ by $t>0$. We set $(V)_B=\fint_B V\dx$ and use $X:Y$ for the Euclidean inner product of matrices. Unless a representative is specified, assertions about the values of a Sobolev map or its gradient on a measurable set are understood up to sets of measure zero. We allow positive constants $C$ to change from line to line. By $p$-growth we mean the bound $|\F(X)|\le C(1+|X|^p)$.

Unless otherwise specified, integrands are finite and continuous. We use the following convention when the integrand is given only on an open set $U\subset\M$. We call $\F\colon U\to\R$ \emph{quasiconvex in $U$} if
\begin{equation}\label{local-qc}
 \F(A)\le\fint_Q \F(A+D\varphi)\dx
\end{equation}
whenever $A\in U$, $Q$ is a cube and $\varphi\colon Q\to\R^N$ is a compactly supported Lipschitz test map with $A+D\varphi$ taking values almost everywhere in a compact subset of $U$. For $U=\M$ this is the usual definition, since one can extend a test map with zero trace by zero to a larger cube. In particular every restriction of a quasiconvex integrand satisfies \eqref{local-qc}. We denote by $\G^{\mathrm c}$ the convex envelope of $\G$, that is, the greatest convex minorant when one exists.

\smallskip\noindent\textit{Quasiconvex surgery.}\par\nobreak
In connection with the nonlocality of quasiconvexity the third author~\cite[Lemma~2]{Kri99} considered the extension problem on a small ball. In their work on G\aa rding inequalities the first and third authors~\cite[Theorem~3.1]{CCK} obtained an extension with quadratic growth for a globally quasiconvex $\mathrm C^2$ integrand, retaining the coefficient of strong quasiconvexity. We first give a version in which the integrand is given only near the ball, and which includes linear growth.

\begin{introtheorem}[Prescribing the growth outside a ball]\label{radial}
Let $\nu$ be a norm on $\M$, smooth off zero, and let $0<r<R$. Suppose $\F$ is of class $\mathrm C^j$ and quasiconvex in an open neighborhood $U$ of $\{\nu\le r\}$, where $j=0,1,\ldots,\infty$. For every $1\le p<\infty$ there exists a quasiconvex $\mathrm C^j$ integrand $\G$ on $\M$ such that
\begin{equation}\label{radialresult}
 \G=\F\quad\text{on }\{\nu\le r\},\qquad
 \G(X)=\G^{\mathrm c}(X)=a\nu(X)^p+b\quad\text{for }\nu(X)\ge R
\end{equation}
for some $a>0$, $b<0$. For fixed $p,r,R$ we can require instead that $\G=\G^{\mathrm c}=c(1+\nu^p)$ on $\{\nu\ge R\}$ for every such $\F$, with $c>0$ depending on the data, if and only if
\begin{equation}\label{radius-condition}
 (p-1)R^p-prR^{p-1}>1 .
\end{equation}
For finite $j$ the extension retains local $\mathrm C^{j,\gamma}$ regularity, $0<\gamma\le1$, when present. It can be taken to have all common linear symmetries of $\F$ and $\nu$.
\end{introtheorem}

Thus, for instance, if $p=2$ the normalized expression can be required for every $R>r+\sqrt{r^2+1}$. For $p=1$ the freedom to choose the additive constant is essential. For the Euclidean norm the extension of an isotropic integrand can be taken isotropic. The same proof applies to translated balls by translation in matrix space.

\smallskip\noindent\textit{Truncation of gradients.}\par\nobreak
For a nonempty compact set $K\subset\M$ we write
\begin{equation}\label{neigh}
 d_K(X)=\dist(X,K),\qquad K_s=\{X:d_K(X)\le s\},\qquad
 d_{K_s}=(d_K-s)_+ .
\end{equation}
Zhang's truncation lemma~\cite{Z} and its sharp version due to M\"uller~\cite{M} concern sequences of maps for which
\begin{equation}\label{mean}
 u_j\in\mathrm W^{1,1}_{\loc}(\R^n,\R^N),\qquad
 \int_{\R^n} d_K(Du_j)\dx\longrightarrow0 .
\end{equation}
For convex $K$, M\"uller obtains Lipschitz maps $v_j$ with
\begin{equation}\label{desired}
 |\{v_j\ne u_j\}|\longrightarrow0,\qquad
 \|d_K(Dv_j)\|_\infty\longrightarrow0 .
\end{equation}
He asks whether quasiconvexity of $K$ suffices. We answer this question in Theorem~\ref{failure} below.

We write $K^{\qc}$ for the set of matrices $X$ such that $f(X)\le\max_K f$ for every quasiconvex $f$ on $\M$. The rank-one convex and polyconvex hulls $K^{\rc}$ and $K^{\pc}$ are defined similarly. Thus
\[
 K\subset K^{\rc}\subset K^{\qc}\subset K^{\pc} .
\]
We call $K$ quasiconvex if $K=K^{\qc}$, and likewise for the other two notions. If $T(X)$ lists all the minors of positive order, including the entries, then $K^{\pc}=\{X:T(X)\in\co T(K)\}$.

For convex $K$, Gallenm\"uller~\cite[Theorem~2.1]{Gal} extended M\"uller's result to fields $\mathcal B u_j$, where $\mathcal B$ is a homogeneous linear differential operator of order $\ell=1$ or $2$ with constant coefficients. He assumes in addition that $\|D^\ell u_j\|_\infty\le C\max_{A\in K}|A|$ uniformly in $j$. Schiffer~\cite[Theorem~1.1]{Sch} obtained a version of Zhang's truncation lemma for closed differential forms. Behn, Gmeineder and Schiffer~\cite[Section~1.3, p.~1272]{BGS} discuss M\"uller's question in connection with their truncation of symmetric divergence-free matrix fields.

We begin with two classes for which a quantitative form of \eqref{desired} holds. For the first we identify $\R^2$ with $\C$ and write $Xz=X^+z+X^-\bar z$. We assume
\begin{equation}\label{chords}
 K\subset\R^{2\times2},\qquad
 |X^--Y^-|\le k|X^+-Y^+|\quad(X,Y\in K),\qquad 0\le k<1 .
\end{equation}
For the second, with $0<m\le M<\infty$, we assume
\begin{equation}\label{conformal}
 K\subset\{tQ:Q\in\mathrm{SO}(n),\ t\in\{0\}\cup[m,M]\},\qquad n\ge3 .
\end{equation}
Both classes consist of polyconvex sets, as we recall in Section~\ref{sec:minorbarrier}.

\begin{introtheorem}[The measure of the modification set]\label{relative}
Let $N=n$ and suppose that the nonempty compact set $K$ satisfies \eqref{chords} or \eqref{conformal}. There exist $0<c<1$ and $C<\infty$ such that for $0<\epsilon\le1$ and $u\in\mathrm W^{1,1}_{\loc}(\R^n,\R^n)$ there is a Lipschitz map $g$ with
\begin{equation}\label{rel-benefit}
 \|d_K(Dg)\|_\infty\le\epsilon,\qquad
 |\{g\ne u\}|\le C\epsilon^{-\sigma}
 \int_{\R^n}d_{K_{c\epsilon}}(Du)\dx ,
\end{equation}
provided the integral is finite. We may take $\sigma=1+k$ in \eqref{chords} and $\sigma=1$ in \eqref{conformal}. The first exponent is optimal over the class \eqref{chords} with $k$ fixed, and the second is optimal even for each fixed $K$ in \eqref{conformal}. If in \eqref{chords} the correspondence $X^+\mapsto X^-$ extends to a $\mathrm C^1$ function on $\C$ with locally Dini continuous derivative and Lipschitz constant less than one, we may take $\sigma=1$ as well. If $u$ is affine outside a bounded set, then $g=u$ outside a possibly larger bounded set.
\end{introtheorem}

Local Dini continuity means that on each compact ball the modulus of continuity $\mu$ satisfies $\int_0^1\mu(t)\,\mathrm dt/t<\infty$. For a $\mathrm C^1$ extension with Lipschitz constant less than one, every $\sigma>1$ suffices, but $\sigma=1$ can fail by \eqref{logloss}.

For surgery the enlargement on the right of \eqref{rel-benefit} is important. The gradient of the affine map being tested need only be close to $K$. With $d_K$ in place of $d_{K_{c\epsilon}}$ the integral could then be infinite. We do not assert \eqref{rel-benefit} with $c$ arbitrarily close to one.

\begin{introtheorem}[Agreement near a compact set]\label{general-surg}
Let $K$ be a nonempty compact convex set in $\M$, or a nonempty compact set as in Theorem~\ref{relative}. Suppose $\F$ is of class $\mathrm C^j$ and quasiconvex in an open neighborhood of $K$. With $j$ and $\nu$ as in Theorem~\ref{radial}, fix $1\le p<\infty$ and $\max_K\nu<r<R$. There exists a globally quasiconvex $\mathrm C^j$ integrand $\G$ agreeing with $\F$ in a neighborhood of $K$ and satisfying the exterior conclusion of \eqref{radialresult}. Under \eqref{radius-condition} we may again prescribe $c(1+\nu^p)$ there for some $c>0$.
\end{introtheorem}

When $K$ is nonconvex, the neighborhood on which $\F$ is given need not contain the convex hull of $K$. We can even prescribe the integrands independently near disjoint compact pieces of the sets in Theorem~\ref{relative} (Corollary~\ref{independent}).

In two by two matrices both truncation and the conclusion of Theorem~\ref{general-surg} hold for every nonempty compact quasiconvex set of affine dimension at most two. More generally, Theorem~\ref{thm:planepos} treats compact quasiconvex sets in an affine hyperplane with rank-one normal, two classes of subsets of the rank-one cone and sets for which the determinant of each difference controls the squared length of one row. We obtain \eqref{rel-benefit} with $c\epsilon$ replaced by some $s\in(0,\epsilon)$ and $C\epsilon^{-\sigma}$ by $C_\epsilon$. To prove this it suffices to control the mean gradient on one rectangle for every entire solution of the inclusion, possibly in new coordinates. For one of the classes both the change of variables and the rectangle depend on $\epsilon$.

Section~\ref{sec:polygrowth} treats polyconvex extensions. We also show that the nonlocality examples of the third author~\cite{KriPC} persist when all extensions have the same prescribed values at infinity.

\smallskip\noindent\textit{The cost of modification in the plane.}\par\nobreak
Even when a modification is possible at every positive tolerance, how large a set must we change? For $u\in\mathrm W^{1,1}_{\loc}(\R^n,\R^N)$ put
\begin{equation}\label{cost}
 \cost_K(u,\epsilon)=\inf\{|\{v\ne u\}|:v\colon\R^n\to\R^N
 \text{ Lipschitz},\ Dv\in K_\epsilon\ \text{a.e.}\}.
\end{equation}
For a fixed $K$, M\"uller's question is equivalent to asking whether, for each $\epsilon>0$, the cost is bounded by a constant $C_\epsilon$ times the integral of $d_K(Du)$. This follows by scaling, as we show in Section~\ref{fixedtol}. How fast must $C_\epsilon$ grow as $\epsilon\downarrow0$?

For every $q>1$ we give a compact polyconvex set $K=K(q)$ in $\R^{2\times2}$ and a Lipschitz map $u$ for which $d_K(Du)$ is bounded and vanishes outside the unit disk, yet
\begin{equation}\label{costintro}
 \lim_{\epsilon\downarrow0}\epsilon^{(q-1)/q}\log\cost_K(u,\epsilon)
 = \frac{2}{q-1}(2\sqrt5)^{-(q-1)/q}.
\end{equation}
The map $u$ has degree two. For small $\epsilon$ every admissible replacement of finite cost has the same degree and a unique branch point. The constraint on its gradient gives a sharp lower bound for the growth of the map on disks centered at that point. The datum approaches the limiting rate only logarithmically at infinity. We allow both the branch point and its image to move. The optimal replacement is unique and agrees with a cone on the disk where we change $u$ (Theorem~\ref{modelcost}). In Section~\ref{patches} we show that near each point of $K(q)$ a change of independent variables gives a polynomial bound for a smaller constraint. Even on one such piece, averaging can move the gradient a fixed distance away from the set.

\smallskip\noindent\textit{The local comparison.}\par\nobreak
For $u\in \mathrm W^{1,2}(B,\R^N)$ on a ball $B\subset\R^n$ put
\begin{equation}\label{energy}
 E_s(u;B)=\int_B d_{K_s}^2(Du)\dx,\qquad
 m_s(u;B)=\inf_{v-u\in \mathrm W^{1,2}_0(B,\R^N)} E_s(v;B).
\end{equation}
One way of estimating the cost is to reduce the integral of the squared distance on a family of balls and then repeat the construction with a slightly larger constraint. With a polynomial smallness condition, saving a fixed fraction of the energy at each step suffices to sum the measures of the modification sets (Proposition~\ref{iteration}). The balls on which we make the comparison have small average energy and a definite fraction of their energy in the concentric half-ball. More precisely, for $p\ge2$ and $c_0>0$ assume
\begin{equation}\label{stop}
 0<E_s(u;B)\le c_0\delta^p |B|,\qquad
 E_s(u;\tfrac12 B)\ge 2^{-n} E_s(u;B).
\end{equation}
The desired comparison, with $\theta<1$ independent of $s$ and $\delta$,
is
\begin{equation}\label{comparison}
 m_{s+\delta}(u;B)\le\theta E_s(u;B),
 \qquad 0\le s<s+\delta\le s_0 .
\end{equation}
For a convex target we obtain \eqref{comparison} with $s_0=1$, $p=n+2$
and $c_0$ sufficiently small. In Section~\ref{sec:convexcomparison} we give the
argument for powers of the distance, using Gallenm\"uller's
variant~\cite[Lemma~3.1]{Gal} of the construction of
M\"uller~\cite[Lemma~5]{M}. To investigate the nonconvex case we write
\begin{equation}\label{gain}
 E=E_s(u;B),\qquad \Gamma=E-m_{s+\delta}(u;B).
\end{equation}
How much of $E$ can we save by allowing the additional distance $\delta$? The next result gives the optimal power of $\delta$ in a lower bound for the gain, uniform over compact sets in a fixed ball.

\begin{introtheorem}[The gain in the local comparison]\label{main}
Let $K\subset\M$ be compact and nonempty.
\begin{enumerate}
\item If $0\le s\le1$, $0<\delta\le1$, $E\le |B|$ and the half-ball condition in \eqref{stop} holds, then
$\Gamma\ge c\delta E$, with $c>0$ depending only on $n,N$ and
$\max_{A\in K}|A|$.
\item For every $q>1$ the compact polyconvex set
\begin{equation}\label{K}
 K(q)=\{ A\in\R^{2\times2}:1\le J\le2,\quad
 \opn A^2+4^{-q}|2-J|^q\le 2J,\quad J=\det A\}
\end{equation}
has the following property. For every $p\ge2$, $c_0,s_0>0$ and
$0\le\alpha<1$,
\[
 \inf\left\{\frac{\Gamma}{\delta^\alpha E}:
  \eqref{stop}\ \text{holds},\quad 0\le s<s+\delta\le s_0\right\}=0 .
\]
Here $B$ can be taken to be the unit disk and $\delta$ arbitrarily small. In particular \eqref{comparison}
fails for every polynomial threshold in \eqref{stop}.
\end{enumerate}
\end{introtheorem}

Polyconvexity of \eqref{K} follows from convexity of the defining
inequalities in $(A,J)$, with $J$ treated as an independent variable.
The matrices $\pm I$ belong to $K(q)$ and their midpoint does not.
The planar result concerns the comparison uniformly over successive
neighborhoods of one target. Theorem~\ref{initial} also gives a compact
polyconvex set in $\R^{4\times2}$ for which \eqref{comparison} fails
already at $s=0$. A large cost for a particular choice of the tolerance is compatible with \eqref{desired}, since the tolerance may tend to zero arbitrarily slowly.

\smallskip\noindent\textit{Failure of truncation and of quasiconvex surgery.}\par\nobreak
In the next result even a fixed small tolerance forces a change on a set of measure bounded away from zero.

\begin{introtheorem}[Failure of truncation]\label{failure}
For $N\ge4$ and $n\ge2$ there are a path connected compact quasiconvex set $K\subset\M$ containing zero and a sequence $(u_j)$ satisfying \eqref{mean} for which \eqref{desired} is impossible. The $u_j$ can be taken smooth and uniformly Lipschitz, supported in a fixed bounded set and converging uniformly to zero. There are constants $\epsilon_0,c_0>0$ such that, for all large $j$,
\[
 \|d_K(Dv)\|_\infty\le\epsilon_0\quad\Longrightarrow\quad
 |\{v\ne u_j\}|\ge c_0
\]
for every Lipschitz map $v$. For $N\ge5$ we can in addition take $K$ polyconvex.
\end{introtheorem}

For a fixed $\epsilon_*>0$ we can even find a smooth bounded Lipschitz map $u$ tending to zero at infinity, with the integral of $d_K(Du)$ as small as we please and $\cost_K(u,\epsilon_*)=+\infty$ (Corollary~\ref{infinite-cost}).

The waves used for truncation in four and in six rows also give counterexamples to quasiconvex surgery. We emphasize that \eqref{local-qc} holds on a single neighborhood of the entire set, so that we allow test maps for which $A+D\varphi$ takes values in different parts of that neighborhood.

\begin{introtheorem}[Failure of quasiconvex extension]\label{surgery}
For $N=4$ and for $N=6$ there exist a path connected compact quasiconvex set $K\subset\R^{N\times2}$ containing zero, a connected open neighborhood $U$ of $K$, a polynomial $\F$ and $c>0$ such that $\F-c|\cdot|^2$ is quasiconvex in $U$, yet $\F|_K$ is not a uniform limit on $K$ of restrictions of global quasiconvex integrands. In four rows $\F$ can be taken to be a globally rank-one convex polynomial of degree four. In six rows $K$ can be taken polyconvex.
\end{introtheorem}

Our starting point is a torus of matrices due to \v Sver\'ak. It is the range of the gradient of a periodic map $W$ with six components. We add a disk to the torus to obtain a connected polyconvex set containing zero. Cutting off rapidly oscillating copies of $W$ gives \eqref{mean}. A modification as in \eqref{desired}, viewed on the scale of the oscillation at suitable points, would recover a nonconstant wave in the limit. To exclude this we smooth the gradient at a variable scale. At a suitable scale we recover the two phases of the wave from the averaged gradient. They furnish local coordinates on a level set in the space of positions and scales. Continuing the inverse coordinates shows that if this level is attained at one point, it must be attained above every point of the plane. This is incompatible with the behavior at infinity.

A compactly supported probability measure $\mu$ on $\M$ with barycenter $A=\bar\mu$ is a \emph{homogeneous gradient Young measure} if it is generated on a cube by uniformly Lipschitz maps $v_j$, in the sense that $f(Dv_j)$ converges weakly star in $\mathrm L^\infty$ to the constant $\int f\dd\mu$ for every continuous $f$. Equivalently, $f(A)\le\int f\dd\mu$ for every quasiconvex $f$ on the whole space, by the characterization of Kinderlehrer and Pedregal (see M\"uller~\cite[Lemmas~4.22 and~4.23]{ML}). If this inequality holds for every finite rank-one convex $f$ we call $\mu$ a \emph{laminate}.

In four rows we use the map
\[
 x\longmapsto(\sin x_1,\sin x_2,\sin(x_1+x_2),\sin(x_1-x_2)).
\]
Let $\tor$ be the range of its gradient. We show that $\tor^{\rc}=\tor^{\qc}$ and that every point of the common hull lies in $\tor$ or on a rank-one segment joining two points of $\tor$. In particular the barycenter zero of the periodic gradient distribution is obtained by a single splitting. The distribution itself fails Jensen's inequality for a rank-one convex quartic. We can use the common hull as the constraint in both Theorems~\ref{failure} and~\ref{surgery}. Its polyconvex hull is strictly larger and permits a transition to zero by varying the amplitudes. To obtain a polyconvex constraint in Theorem~\ref{failure} we use a fifth row.

For the extension problem we combine the estimates on the averaged gradient with the heat flow argument of Bruno and Pasqualotto~\cite{BP} for the Dacorogna--Marcellini integrand. In six rows we show that if a map has affine trace and its gradient stays sufficiently close to $K$, the mean squared distance to $K$ controls the variance of the gradient. In four rows suppose the maps have affine boundary values and the distance of their gradients to the common hull tends to zero in $\mathrm L^\infty$. Any limiting gradient distribution other than a point mass must be supported where at least one of the first two rows vanishes. Thus in both examples we exclude the law of the periodic gradient even if we are free to choose new generators subject to the same boundary and distance requirements. In fact a homogeneous gradient Young measure supported on the common hull of the four waves admits such generators if and only if it is a laminate (Corollary~\ref{cross-law}). We compare this with the approximation of laminates by M\"uller and \v Sver\'ak~\cite{MS}.

\smallskip\noindent\textit{Plan of the paper.}\par\nobreak
In Section~\ref{sec:surg} we prove Theorem~\ref{radial} and deduce Theorem~\ref{general-surg} from Theorem~\ref{relative}. We end that section with a consequence for the local Lipschitz regularity of minimizers, following Strong~\cite{StrongA}. In Section~\ref{sec:conform} we use the elliptic comparison of Faraco and Zhong~\cite{FZ}. In Section~\ref{sec:beltrami} we follow Astala and Faraco~\cite{AF} in constructing a projection by means of a Beltrami equation. Here we need an estimate for the correction at the lower endpoint of the range of invertibility. The power $1+k$ is already necessary for the map in \eqref{anti-data}.

In Section~\ref{sec:projection} we return to the comparison for arbitrary compact sets. We distinguish the energy saved by a linear correction from that saved by changing the choice of nearest matrices. In Section~\ref{sec:bmo} we combine the differential constraints with a local estimate of the type used by Dolzmann, the third author and Zhang~\cite{DKZ} and by Strong~\cite{StrongD}. Both parts of Theorem~\ref{main} extend to every power $\ell$ of the distance, $1<\ell<\infty$ (Proposition~\ref{ellgain} and Corollary~\ref{ellsharp}). Section~\ref{sec:iteration} gives the passage from a local improvement to the measure of the modification set. Sections~\ref{sec:branch} and~\ref{sec:example} give the planar example and the proof of \eqref{costintro}. In Section~\ref{sec:initial} we combine planar constraints using two extra components. We return to the residuals and the critical rate of truncation in Section~\ref{sec:end}. In Section~\ref{patches} we study averaging and changes of variables for the planar sets \eqref{K} and prove Theorem~\ref{thm:planepos}.

For the counterexamples in Theorems~\ref{failure} and~\ref{surgery} one can go directly to Section~\ref{torus}. Sections~\ref{torus} and~\ref{heat} give the six-row examples. In Section~\ref{five} we reduce the number of rows to five for truncation with a polyconvex constraint. Section~\ref{four} completes the proof of Theorem~\ref{failure} using rigidity near a corner. Section~\ref{corner-surgery} treats extension near this constraint. After comparing the examples of \v Sver\'ak and Milton in Section~\ref{fr:heritage}, we compute the quasiconvex hull of the four waves in Section~\ref{fr:exacthull}. This permits us to use the quartic of \v Sver\'ak in Section~\ref{fr:quartic}, completing the proof of Theorem~\ref{surgery}. We conclude in Section~\ref{laminates} with the support of approximating laminates and the relation to locality and Morrey's question.

\smallskip\noindent\textit{Acknowledgment and AI Declaration.}\par\nobreak
We have used LLMs to streamline and optimize the presentation and proofs.

\section{Quasiconvex surgery}\label{sec:surg}

The maximum of two quasiconvex integrands on $\M$ is quasiconvex. How can we use this observation when one integrand is given only near $K$? We first modify the test map so that we may apply the quasiconvexity inequality for this integrand. The cost of the modification determines how large we must take the other integrand away from $K$.

\subsection{The cost of modifying a test map}
Let $K$ be a nonempty compact subset of an open set $U\subset\M$. We shall use the following property. There are $s>0$, a compact set $L$ with $K_s\subset L\subset U$ and a constant $C_0$ such that, whenever $A\in K_s$ and $v(x)=Ax+\varphi(x)$ for a compactly supported Lipschitz map $\varphi\colon\R^n\to\R^N$, we can find a Lipschitz map $w\colon\R^n\to\R^N$ satisfying
\begin{equation}\label{rel-test}
 \begin{split}
 &w(x)=Ax\text{ outside a bounded set},\qquad Dw\in L\quad\text{a.e.},\\
 &|\{v\ne w\}|\le C_0\int_{\R^n} d_{K_s}(Dv)\dx .
 \end{split}
\end{equation}
The modification need not preserve the boundary values on the original cube. We can apply the quasiconvexity inequality on any larger cube containing the support of $w-Ax$ in its interior.

For convex $K$ this follows from M\"uller's theorem and its assertion on the support of the modification~\cite[Theorem~7 and Corollary~8]{M}. Indeed, choose $0<s<t$ with $K_t\subset U$ and apply the result to the convex set $K_s$ with fixed enlargement at most $t-s$, taking $L=K_t$. We may decrease the enlargement to allow for equivalent matrix norms. Since $Dv=A\in K_s$ outside a bounded set, the modification is confined to a bounded set as well. For the other sets in Theorem~\ref{general-surg} we deduce \eqref{rel-test} from Theorem~\ref{relative}.

We use the regularized maximum from the proof of~\cite[Theorem~3.1]{CCK}. Take an even, nonnegative $\rho\in\mathrm C_c^\infty((-1,1))$ of integral one and put
\[
 \mathsf M(a,b)=\int_{-1}^1\max\{a,b+t\}\rho(t)\dt .
\]
This is a smooth convex function, nondecreasing in each variable. It majorizes the maximum and equals it when $|a-b|\ge1$. Indeed, $\mathsf M(a,b)-a$ is the convolution of the positive part with $\rho$ evaluated at $b-a$. In particular
\[
 \mathsf M(a+c,b+c)=\mathsf M(a,b)+c\qquad(c\in\R).
\]
By Jensen's inequality, $\mathsf M$ applied to two globally quasiconvex integrands is again quasiconvex. The same holds for polyconvex integrands, by applying $\mathsf M$ to their convex representatives in the space of minors.

\begin{lemma}\label{glue}
Suppose that \eqref{rel-test} holds and that $\F$ is continuous and quasiconvex in $U$. Let $P$ be a continuous quasiconvex integrand on $\M$ with
\begin{equation}\label{sep}
 \max_K P<0,\qquad P(X)\ge c(1+|X|)\quad(X\notin K_s)
\end{equation}
for some $c>0$. For every sufficiently large $d$ the integrand
\begin{equation}\label{formula-G}
 \G(X)=
 \begin{cases}
 \mathsf M(\F(X),dP(X))&X\in K_s,\\
 dP(X)&X\notin K_s
 \end{cases}
\end{equation}
is quasiconvex on $\M$. It equals $\F$ in a neighborhood of $K$ and $dP$ in a neighborhood of $\M\setminus\mathrm{int}\,K_s$. If $\F$ has the regularity in Theorem~\ref{radial} and $P$ is smooth off $K$, then $\G$ has that regularity. If $P$ is convex, $\G=\G^{\mathrm c}=dP$ wherever $\G=dP$.
\end{lemma}

\begin{proof}
Put $B=1+\max_L|\F|$. Choose $d$ so large that $dP<-B-1$ on $K$ and
\[
 dP(X)-1\ge B+2BC_0d_{K_s}(X)\qquad(X\notin K_s).
\]
The latter inequality extends to $\partial K_s$ by continuity. Thus $dP-\F\ge2$ there and $\F-dP>2$ on $K$. This proves the assertions on agreement and regularity. Set $h=\F$ on $K_s$ and $h=dP-1$ elsewhere. Then $\G=\mathsf M(h,dP)$ everywhere.

Take $A\in K_s$ and $v,w$ as in \eqref{rel-test}. Let $Q$ be a cube containing the support of $\varphi$ in its interior and $Q'$ a larger cube containing also the support of $w-Ax$ in its interior. Put $D=\{Dv\notin K_s\}$ and $E=\{v\ne w\}$. On $D$ we have $h(Dv)-\F(Dw)\ge 2BC_0d_{K_s}(Dv)$, since $Dw\in L$ almost everywhere. On $E\setminus D$ the difference is at least $-2B$. Off $D\cup E$ it vanishes almost everywhere by locality of weak derivatives. Thus
\[
 \int_{Q'}\big(h(Dv)-\F(Dw)\big)\dx
 \ge 2B\left(C_0\int_D d_{K_s}(Dv)\dx-|E\setminus D|\right)\ge0
\]
by \eqref{rel-test}, since $d_{K_s}(Dv)=0$ off $D$. Quasiconvexity in $U$ gives $\int_{Q'}\F(Dw)\dx\ge |Q'|\F(A)$. Subtracting $|Q'\setminus Q|\F(A)$ gives $\int_Q h(Dv)\dx\ge |Q|\F(A)$. Hence
\[
 \fint_Q\G(Dv)\dx\ge
 \mathsf M\left(\fint_Q h(Dv)\dx,\fint_Q dP(Dv)\dx\right)
 \ge\mathsf M(\F(A),dP(A))=\G(A).
\]
For $A\notin K_s$ we simply use $\G\ge dP$ with equality at $A$. This also proves the last assertion when $P$ is convex.
\end{proof}

\subsection{Prescribing the growth and the two radii}
\begin{proof}[Proof of Theorem~\ref{radial}]
Write $\nu$ for the norm in the statement, and $K=\{\nu\le r\}$. Choose $r<r'<r''<R$ with $\{\nu\le r''\}\subset U$. In Lemma~\ref{glue} we may use $\{\nu\le r'\}$ in place of $K_s$ throughout. Indeed M\"uller's theorem applied to this convex set gives \eqref{rel-test} with $L=\{\nu\le r''\}$. For the first assertion take $r<t<r'$ and $P(X)=\nu(X)^p-t^p$. This gives $a=d$ and $b=-dt^p$. In particular the possible lack of smoothness of the norm at zero is of no consequence.

Consider now the prescribed expression $c(1+\nu^p)$. Choose a rank-one matrix $E$ with $\nu(E)=1$. By rank-one convexity $t\mapsto\G(tE)$ is convex and coincides with $c(1+t^p)$ for $t\ge R$. The supporting line at $R$ with slope $cpR^{p-1}$ gives
\begin{equation}\label{tan-ob}
 \F(rE)\ge c\big(1-(p-1)R^p+prR^{p-1}\big).
\end{equation}
Taking $\F=-1$ proves necessity of \eqref{radius-condition}, even without asking for agreement with the convex envelope. In particular the normalized prescription for arbitrary data is impossible when $p=1$.

For sufficiency let $p>1$ and denote by $l_T$ the tangent to $1+t^p$ at $T>0$. Its zero is
\[
 b(T)=\frac{(p-1)T^p-1}{pT^{p-1}} .
\]
This function is strictly increasing from $-\infty$ to $+\infty$, and $b(T)<T$. Since $b(R)>r$, we can choose a compact interval $I\subset(0,R)$ of positive length on which $r<b(T)<r'$. For a smooth probability density $\zeta$ supported in the interior of $I$, put
\[
 H(t)=\int_I H_T(t)\zeta(T)\,\mathrm dT,\qquad
 H_T(t)=\begin{cases}l_T(t)&0\le t<T,\\1+t^p&t\ge T.\end{cases}
\]
The function $H$ is increasing and convex, is affine near zero and equals $1+t^p$ for $t\ge\max I$. It is smooth since
$H''(t)=p(p-1)t^{p-2}\int_0^t\zeta(T)\,\mathrm dT$ for $t>0$. Also $H(r)<0$ and $H(r')>0$. Apply Lemma~\ref{glue} with $P=H\circ\nu$. Both constructions retain every common linear symmetry of the norm and the integrand.
\end{proof}

If $\F-\ell V$ is quasiconvex in $U$ for some $\ell\ge0$ and a smooth convex $V$ on $\M$, apply the construction to $\F-\ell V$ and add $\ell V$ back. Then $\G-\ell V$ is quasiconvex on $\M$ and the exterior expression acquires the term $\ell V$. In particular, with $p=2$, $\nu=|\cdot|$ and $V(X)=|X|^2$, the coefficient of strong quasiconvexity is unchanged.

When $\F$ is given globally one can also ask for $\G\le\F$. Under natural quadratic growth and strong quasiconvexity, the first and third authors~\cite[Theorem~3.7]{CCK} characterize the possible quadratic coefficients $a>0$ for surgery from below. For $\F$ of class $\mathrm C^2$ the condition is $\inf_X(\F(X)-a|X|^2)>-\infty$, with the outer radius left free.

The additional requirement $\G\le\F$ in Theorem~\ref{radial} can be impossible, even for a nonnegative polyconvex integrand. Take $N=n\ge2$, $\F(X)=(\det X)^2$ and $1\le p<n$. Suppose that $\G\le\F$ is continuous and quasiconvex, satisfies $|\G(X)|\le C(1+|X|^p)$ and agrees with $\F$ at $I$. By zero extension and strong approximation, the quasiconvexity inequality at $I$ holds for test maps in $\mathrm W^{1,p}_0(B_1,\R^n)$. Indeed the growth bound gives uniform integrability along any strongly convergent sequence. Take $\varphi(x)=x/|x|-x$. It has zero trace and belongs to $\mathrm W^{1,p}$ since $|D\varphi(x)|\le C/|x|$ and $p<n$. As $I+D\varphi$ has rank $n-1$ almost everywhere, we obtain
\[
 1=\G(I)\le\fint_{B_1}\G(I+D\varphi)\dx\le0 .
\]
Compare the discussion of growth and lower semicontinuity by the third author in~\cite{KriLSC}.

\subsection{Agreement near a nonconvex set}\label{sec:minorbarrier}
Here is a sufficient condition for the existence of $P$ in Lemma~\ref{glue}. Recall that $T(X)$ lists the minors of $X$, including its entries. An integrand is polyconvex if it is a convex function of $T(X)$. Suppose that $K$ is a polyconvex set, that is,
\[
 T(X)\in C:=\co T(K)\quad\Longrightarrow\quad X\in K .
\]
Then $P_0(X)=\dist(T(X),C)^2$ is polyconvex, vanishes precisely on $K$ and is bounded below by $(|X|-\max_{Y\in K}|Y|)_+^2$. Fix $s>0$. Convolve $P_0$ in matrix space with a smooth probability kernel supported near zero and subtract a small positive constant. We thereby obtain a smooth polyconvex $P$ satisfying \eqref{sep}. Indeed $P_0$ has a positive infimum off $K_s$. We subtract less than half this infimum and then choose the support sufficiently small, using uniform convergence on compact sets and the uniform quadratic lower bound at infinity for kernels supported in the unit ball. Translations preserve polyconvexity since $T(X-Y)$ is affine in $T(X)$ for fixed $Y$.

\begin{proof}[Proof of Theorem~\ref{general-surg}, subject to the truncation estimate]
If $K$ is convex it is polyconvex, as one sees by considering the entries alone, and \eqref{rel-test} follows from M\"uller's theorem as above.

For the sets in Theorem~\ref{relative} let $T(X)\in\co T(K)$. Take a probability measure $\mu$ on $K$ with $\int T(Y)\,\mathrm d\mu(Y)=T(X)$. In particular its barycenter is $X$. In the planar case \eqref{chords} gives $\det(Y-Z)\ge c|Y-Z|^2$ for $Y,Z\in K$ with $c>0$. By polarization,
\[
 \iint\det(Y-Z)\,\mathrm d\mu(Y)\,\mathrm d\mu(Z)
 =2\int\det Y\,\mathrm d\mu(Y)-2\det X=0 .
\]
Thus $\mu$ is a point mass. In case \eqref{conformal}, the determinant inequality and equality on $K$ give
\[
 \det X\le (|X|/\sqrt n)^n
 \le \int (|Y|/\sqrt n)^n\,\mathrm d\mu(Y)
 =\int\det Y\,\mathrm d\mu(Y)=\det X .
\]
Strict convexity in Jensen's inequality again forces $\mu$ to be a point mass. Hence $X\in K$ in both cases. To obtain \eqref{rel-test}, choose $\epsilon>0$ sufficiently small that $L=K_\epsilon\subset U$, and apply Theorem~\ref{relative} with $s=c\epsilon$.

In all cases Lemma~\ref{glue} with the preceding $P$ yields a global quasiconvex extension agreeing with $\F$ near $K$. Apply Theorem~\ref{radial} to this extension with a ball containing $K$ in its interior. This last application prescribes the growth and gives the convex-envelope identity at infinity. Left and right orthogonal symmetries preserving the data are retained by using a radial convolution kernel and the Euclidean norm, since the induced actions on minors are orthogonal.
\end{proof}

Polyconvexity of $K$ was used to give an explicit separator. In fact every nonempty compact quasiconvex set $K$ admits a smooth quasiconvex $P$ satisfying \eqref{sep} for each $s>0$. Choose $R>\max_{Y\in K}|Y|$. For each $X$ in the compact set
\[
 \{X:d_K(X)\ge s,\ |X|\le 2R\}
\]
there is a global quasiconvex function strictly negative on $K$ and positive near $X$, by the definition of $K^{\qc}$. Take a finite subcover and form the maximum of the corresponding functions and $|\cdot|^2-R^2$. This maximum is quasiconvex, strictly negative on $K$ and uniformly positive where $d_K\ge s$. Convolution in matrix space with a smooth probability kernel of sufficiently small support gives \eqref{sep}, by the quadratic lower bound at infinity. Quasiconvexity is preserved since we average translates.

Thus, for a compact quasiconvex set, \eqref{rel-test} for every open neighborhood $U$ of $K$ suffices for the conclusion of Theorem~\ref{general-surg}. We use this observation in Section~\ref{patches}.

In particular \eqref{rel-test} must fail for each pair $K,U$ of Theorem~\ref{surgery}, in four as well as in six rows. Otherwise Lemma~\ref{glue} would extend the polynomial in question. We return to the role of affine boundary values in Section~\ref{generation}.

\subsection{Which minors can be retained?}\label{sec:polygrowth}
If the extension itself is to be polyconvex, the growth at infinity restricts the minors that may occur in its supporting functions. Fix $1\le p<\infty$. Write $T_m(X)$ for the list of minors of orders $1,\ldots,m$ and put
\[
 m=\min\{N,n,\lfloor p\rfloor\}.
\]
Suppose that the nonempty compact set $K$ satisfies
\begin{equation}\label{minor-hull}
 T_m(X)\in\co T_m(K)\quad\Longrightarrow\quad X\in K .
\end{equation}
This holds for every convex $K$, and for every polyconvex $K$ if $p\ge\min\{N,n\}$.

\begin{prop}\label{pcgrowth}
Let $\F$ be of class $\mathrm C^j$ near $K$, with $j$ as in Theorem~\ref{radial}, and assume \eqref{minor-hull}. The following are equivalent.
\begin{enumerate}
\item There is a polyconvex $\mathrm C^j$ integrand $\G$ on $\M$ agreeing with $\F$ near $K$ and satisfying $\G(X)\le C(1+|X|^p)$.
\item There is an open neighborhood $U$ of $K$ on which $\F$ is of class $\mathrm C^j$ and such that for every $A\in U$ there is an affine function $l_A$ satisfying
\[
 l_A(T_m(A))=\F(A),\qquad l_A(T_m(X))\le\F(X)\quad(X\in U).
\]
\end{enumerate}
In (i) we can prescribe the exterior behavior in Theorem~\ref{general-surg} for this $p$. For the ball $K=\{\nu\le r\}$ we can use the radii of Theorem~\ref{radial} itself.
\end{prop}

\begin{proof}
A finite polyconvex integrand has at each matrix a supporting affine function of all the minors. Indeed the convex hull of the range of $T$ is the whole space of minors. Otherwise separation would give a nonzero linear combination of minors bounded above on $\M$. Such a polynomial is affine in each entry separately and therefore would have to be constant, contrary to linear independence of the minors and the constant. Thus a convex representative is finite everywhere and has supporting planes.

Consider such a support for $\G$ in (i). If its highest order is $k>p$, choose a nonzero coefficient of order $k$. Take $Y$ zero outside the corresponding block and diagonal in that block, with diagonal entries $\pm1$. This isolates the chosen minor among those of order $k$. Choosing the signs, we make the leading coefficient of the support on $tY$ positive. This contradicts the upper bound as $t\to\infty$. Taking $U$ to be a neighborhood of agreement gives (ii).

Conversely take $s>0$ with $K_s\subset U$. The coefficients of the supports for $A\in K_s$ are bounded. Otherwise, dividing by their norms and passing to a limit with $A\to A_0\in K_s$, we obtain a nonzero affine function $l$ with $l(T_m(X))\le0$ on $U$ and equality at $A_0$. This polynomial is harmonic, since it is affine in each entry. By the maximum principle it vanishes on a ball and hence identically. Linear independence of the minors and the constant gives a contradiction. It follows that
\[
 H(X)=\sup_{A\in K_s} l_A(T_m(X))
\]
is finite and polyconvex, has at most $m$th order growth and agrees with $\F$ on $K_s$.

Take $t>\max_{A\in K}|A|$. As in Section~\ref{sec:minorbarrier}, convolve
\[
 X\mapsto\dist(T_m(X),\co T_m(K))+(|X|-t)_+^m
\]
with a smooth probability kernel of sufficiently small support and subtract a small positive constant. By \eqref{minor-hull} the resulting polyconvex function $P$ satisfies \eqref{sep}, now with $1+|X|^m$ on the right, and has at most $m$th order growth. Thus for large $d$, $\mathsf M(H,dP)$ equals $\F$ near $K$ and $dP$ near the complement of $K_s$. It is polyconvex by convexity and monotonicity of $\mathsf M$, and has the required regularity and growth.

Finally take the regularized maximum with a sufficiently large multiple of the convex function constructed in the proof of Theorem~\ref{radial}. It is negative on the ball of agreement and bounded below by a positive multiple of $1+|X|^p$ outside a slightly larger ball. For $K=\{\nu\le r\}$ we can apply this last step directly to $H$, choosing the larger ball inside $K_s$.
\end{proof}

In particular, for $1\le p<2$ a polyconvex extension of $p$-growth must be convex. More generally the order restriction is sharp even on a ball. If $\F$ is a minor of order $k>p$, a support in (ii) would differ from $\F$ by a harmonic polynomial with an interior extremum. This would express the minor in terms of lower order ones, which is impossible. Theorem~\ref{radial} applies to every minor even with $p=1$.

\subsection{Nonlocality with prescribed growth}\label{sec:nonlocal}
The requirement in Proposition~\ref{pcgrowth} that the supports be valid on the same set is essential. The third author~\cite[Theorem~1 and Corollary~2]{KriPC} constructed a smooth function which fails to be polyconvex although on every unit ball it agrees with a smooth polyconvex function. In dimensions $N\ge3$, $n\ge2$ the function can even fail to be quasiconvex. Compare also~\cite{Kri99}. We show that one can prescribe the same values at infinity for all the functions in this assertion.

The additive constant in the exterior quadratic is useful already in the cutoff on p.~1796 of~\cite{KriPC}. A convex function vanishing up to $s-1$ and equal to $t^2$ from $s+1$ onwards would, by the tangent at $s+1$, satisfy $0\ge(s+1)(s-3)$. For arbitrary $s>1$ one may instead take
\[
 \xi_s(t)=\int_0^t 2r\chi_s(r)\,\mathrm dr\qquad(t\ge0),
\]
where $\chi_s$ is smooth, nondecreasing, zero up to $s-1$, positive thereafter and one from $s+1$ onwards. Then $\xi_s''>0$ in the transition interval and $\xi_s(t)=t^2-b_s$ for $t\ge s+1$. The Hessian of $\xi_s(|\cdot|)$ is uniformly positive on $s\le |X|\le s+1$ for fixed $s$. A sufficiently large multiple therefore compensates for the derivatives of the cutoff there, without changing the function on $B_{s-1}(0)$.

\begin{cor}\label{sameoutside}
Let $N,n\ge2$, $2\le p<\infty$ and $\rho>0$. There exist a smooth nonpolyconvex function $f$ on $\M$ and a number $R>0$ such that for every $A\in\M$ there is a smooth polyconvex $g_A$ with
\[
 g_A=f\quad\text{on }B_\rho(A),\qquad
 g_A(X)=f(X)=|X|^p\quad\text{for }|X|\ge R .
\]
When $N\ge3$ we can take $f$ nonquasiconvex. For $N\ge3$, $n\ge2$ and $1\le p<2$ the same conclusion holds with $f$ nonquasiconvex and the $g_A$ quasiconvex.
\end{cor}

\begin{proof}
Take the example $h$ of~\cite[Theorem~1]{KriPC} on $\R^{2\times2}$ if $N=2$ and on $\R^{3\times2}$ otherwise. By dilation we may assume that the balls of agreement have radius $4\rho$. View $h$ as a function of the corresponding block of $X$. If the resulting function were polyconvex, restriction back to the block would give polyconvexity of the original example. For failure of quasiconvexity, extend a test map by zero components. If $n>2$, multiply it in the remaining variables by a cutoff on $(0,L)^{n-2}$ equal to one except in a boundary strip of width one, with derivative bounded independently of $L$. The gradients remain uniformly bounded and the strip has vanishing relative volume as $L\to\infty$. Thus a strict violation persists for large $L$, also after extending the test map by zero to a cube.

The failure is witnessed in some ball $B_t(0)$ with $t>0$. For quasiconvexity use a single Lipschitz test map giving a strict inequality in the wrong direction. For polyconvexity in $\R^{2\times2}$ use a finite convex combination preserving the determinant and violating Jensen's inequality, as in~\cite[Proposition~3]{KriPC}.

Put $R=t+1$ and cover $\overline B_{R+\rho}(0)$ by finitely many balls $B_\rho(A_i)$. For each $i$ we need a smooth global function $h_i$ of $p$-growth agreeing with $h$ on $B_{2\rho}(A_i)$. If $p\ge2$, apply Proposition~\ref{pcgrowth} on the original block to the closed ball of radius $2\rho$ centered at the block projection of $A_i$. The smooth polyconvex extension on the ball of radius $4\rho$ supplies the supports in (ii), since every minor in this block has order at most two. Composing with the block projection gives the required polyconvex $h_i$. For $1\le p<2$ the local data in $\M$ still agree with a smooth polyconvex function on $B_{4\rho}(A_i)$. Apply Theorem~\ref{radial} on the translated ball to obtain a quasiconvex $h_i$.

Choose $t<t'<R$ and put $P(X)=|X|^p-(t')^p$. Since there are only finitely many $h_i$ and $P$ dominates a positive multiple of $1+|X|^p$ for $|X|\ge R$, we can choose $d>0$ so large that each $\mathsf M(h_i,dP)$ equals $dP$ there and $h_i$ on $\overline B_t(0)$. Increasing $d$ if necessary, $\mathsf M(h,dP)$ equals $h$ on $\overline B_t(0)$ and $dP$ near $\partial B_R(0)$. Put
\[
 f_0=\mathsf M(h,dP)\quad\text{in } B_R(0),\qquad
 f_0=dP\quad\text{elsewhere}.
\]
All these functions are smooth, including at zero. If $B_\rho(A)$ meets $B_R(0)$, choose $i$ with $A\in B_\rho(A_i)$. Then $B_\rho(A)\subset B_{2\rho}(A_i)$, so $f_0=\mathsf M(h_i,dP)$ on $B_\rho(A)$. For the other balls any $i$ suffices. Taking $f=f_0/d+(t')^p$ and $g_A=\mathsf M(h_i,dP)/d+(t')^p$ proves the claim, since the strict violation on $B_t(0)$ is preserved.
\end{proof}

\subsection{Local Lipschitz regularity after surgery}\label{sec:strong}
For $\mathrm C^1$ integrands local Lipschitz regularity follows from Strong~\cite[Theorem~6.3]{StrongA}. The exact form at infinity allows us to use his comparison without differentiating the integrand and to make the dependence of the estimate on the data explicit.

\begin{prop}\label{minlip}
Let $1<p<\infty$, $a,R>0$ and $b\in\R$. Suppose that $\G$ is continuous and $\G(X)=a|X|^p+b$ for $|X|\ge R$. Put $H=(\G-b)/a-|\cdot|^p$. Let $\Omega\subset\R^n$ be open and suppose that $u\in\mathrm W^{1,p}_{\loc}(\Omega,\R^N)$ minimizes $\int_B\G(Dv)\dx$ over $u+\mathrm W^{1,p}_0(B,\R^N)$ on every ball $B\Subset\Omega$. Then, with $C=C(n,N,p)$,
\[
 \operatorname*{ess\,sup}_{\frac12 B}|Du|^p
 \le C\left(R^p+\|H\|_\infty+\fint_B|Du|^p\dx\right).
\]
\end{prop}
\begin{proof}
Write $V(X)=|X|^{(p-2)/2}X$, with $V(0)=0$. Let $h$ minimize the $p$-Dirichlet integral in $u+\mathrm W^{1,p}_0(B,\R^N)$ and put
\[
 U=V(Du),\qquad W=V(Dh),\qquad
 e_B=\fint_B|U-(U)_B|^2\dx,\qquad D_B=\fint_B|U-W|^2\dx .
\]
The first variation at $h$ in the direction $u-h$ vanishes. By the convexity estimate for $|\cdot|^p$ and minimality of $u$,
\[
 D_B\le C\fint_B(|Du|^p-|Dh|^p)\dx
 \le C\fint_B\big(H(Dh)-H(Du)\big)\dx .
\]
Comparing $U$ with $(W)_{\theta B}$ on $\theta B$ and using the excess estimate for $W$ gives, for $0<\theta<1/2$,
\[
 e_{\theta B}\le C\theta^{2\alpha} e_B+C\theta^{-n}D_B
\]
with $\alpha>0$. See~\cite[Proposition~2.2\,(iii) and Lemma~2.3\,(v)]{StrongA} for both estimates. When $n=1$ the comparison map $h$ is affine and the excess of $W$ vanishes.

Put $M=\|H\|_\infty$. We always have $D_B\le CM$. Suppose that $|(U)_B|>L\ge 2R^{p/2}$. The difference $H(Dh)-H(Du)$ vanishes unless $|U|\le R^{p/2}$ or $|W|\le R^{p/2}$. In either case $|U-(U)_B|+|U-W|\ge L/2$. By Chebyshev's inequality,
\[
 D_B\le CM L^{-2}(e_B+D_B).
\]
Choose $\theta$ small and then $L^2=C_0(R^p+M)$ with $C_0$ sufficiently large. Absorbing the last term and combining the two cases gives
\[
 e_{\theta B}\le\tfrac14 e_B+C M\boldsymbol1_{\{|(U)_B|\le L\}} .
\]
Hence either $e_{\theta B}\le e_B/2$ or $\fint_B |U|^2\dx\le L^2+4CM=:M_0$.

For completeness we give the iteration of Strong~\cite[Lemma~2.5]{StrongA}. For a Lebesgue point $x\in\tfrac12 B$ of $U$, let $B_j$ be centered at $x$ with radius $\theta^j$ times half the radius of $B$. Fix $k\ge1$. If there is a $j<k$ with $\fint_{B_j}|U|^2\dx\le M_0$, take $i$ one more than the last such $j$. Otherwise set $i=0$. Then
\[
 \fint_{B_i}|U|^2\dx\le\theta^{-n}M_0+2^n\fint_B|U|^2\dx,\qquad
 e_{B_j}\le 2^{i-j}e_{B_i}\quad(i\le j\le k).
\]
Since $|(U)_{B_{j+1}}-(U)_{B_j}|\le\theta^{-n/2}\sqrt{e_{B_j}}$, summation gives $|(U)_{B_k}|^2\le C\fint_{B_i}|U|^2\dx$ uniformly in $k$. Let $k\to\infty$ and use $|U|^2=|Du|^p$.
\end{proof}

This applies to the extensions in Theorems~\ref{radial} and~\ref{general-surg} with $1<p<\infty$ and $\nu=|\cdot|$, even when $j=0$. The estimate concerns minimizers of the modified integral. Agreement of the two integrands on the range of $Du$ alone does not compare the energies of all competing maps.

\section{Truncation near conformal matrices}\label{sec:conform}

We turn to the truncation estimate used in proving Theorem~\ref{general-surg}. We first treat the sets in \eqref{conformal}. The point is to estimate the oscillation of the gradient on \emph{all} balls centered at a point where we want to retain the map. As in Gallenm\"uller~\cite[Lemma~3.1]{Gal}, we then average the map over balls of variable radius. Here we take the radius to be half the distance to the closed set of such points.

\subsection{Two elementary observations}
Throughout the proof let $0<s\le1$ and put
\[
 h=d_{K_s}(Du),\qquad I=\int_{\R^n}h\dx<\infty .
\]
We shall obtain a bound $Cs$ on the distance of the new derivative from $K$. At the end we take $s=c\epsilon$ with $c$ sufficiently small. We write $\mathcal M$ for the centered Hardy--Littlewood maximal operator.

We may assume that $u$ is Lipschitz with a fixed bound depending only on the dimensions and $\max_{X\in K}|X|$. Indeed $|Du|\le1+\max_{X\in K}|X|+h$. Retain the Lebesgue values of $u$ where $\mathcal Mh\le1$. For any two such points, compare averages on balls of dyadically decreasing radii about the two points starting with twice their distance. Poincar\'e's inequality and comparison on a common larger ball give a Lipschitz bound on this set. Extend componentwise. The weak $(1,1)$ estimate gives $|\{\mathcal Mh>1\}|\le C I$, and by locality the new integral is at most $C I$. If $u$ is affine outside a bounded set, then $h$ has bounded support and this first modification is confined to a bounded set. We continue to write $u,h,I$ for the modified map, its defect and the integral of the defect, respectively.

For the second observation let $G$ be a nonempty closed set and let $v$ be continuous on $\R^n$ and Lipschitz on $G$. Suppose that for each $B=B_r(y)$, $y\in G$, there exists an affine map $l_B$ with
\begin{equation}\label{mean-aff}
 d_K(Dl_B)\le Cs,\qquad
 \fint_B |v-l_B|\dx\le Csr .
\end{equation}
Then there is a Lipschitz map $\widetilde v$ agreeing with $v$ on $G$ such that $d_K(D\widetilde v)\le Cs$ almost everywhere off $G$. To see this take a radial smooth probability kernel $\rho$ supported in $B_1$ and put
\begin{equation}\label{variable-average}
 \widetilde v(x)=\int_{B_1}\rho(z)v(x+t(x)z)\,\mathrm dz,
 \qquad t(x)=\tfrac12\dist(x,G).
\end{equation}
For $x\notin G$ choose $y\in G$ nearest to $x$ and take $B=B_{4t(x)}(y)$. The average reproduces affine maps. Subtract $l_B$ from $v$ and, keeping $l_B$ fixed, differentiate the kernel $t^{-n}\rho((\,\cdot-x)/t)$, with $t=t(x)$. Its derivative is bounded by $Ct^{-n-1}$ and supported in $B$. Thus $|D\widetilde v(x)-Dl_B|\le Cs$ almost everywhere off $G$. The map is locally Lipschitz there and continuous everywhere. Splitting a segment at its first and last intersections with $G$ gives the global Lipschitz bound.

\subsection{A comparison by scalar equations}
We recall the argument of Faraco and Zhong~\cite[Lemma~4.3 and Remark~4.4]{FZ}. Their rigidity theorem compares a map with a M\"obius transformation on an interior subdomain. For the present purpose the intermediate Dirichlet problems suffice. In particular we need neither invariance of $K$ under rotations nor a restriction on the number of its components.

Write $X_i$ for the $i$th row of a matrix. Here and in Section~\ref{sec:smoothgraph} we use $T$ for a map acting on the rows. Suppose that there are maps $T_i\colon\R^n\to\R^n$ of class $\mathrm C^1$, satisfying
\begin{equation}\label{row-ell}
 |T_i(a)-T_i(b)|\le L|a-b|,\qquad
 (T_i(a)-T_i(b))\cdot(a-b)\ge\lambda |a-b|^2
\end{equation}
for some $\lambda>0$, and put $T(X)_i=T_i(X_i)$. We require
\begin{equation}\label{piola-match}
 T(X)=\mathcal N(X)\quad(X\in K),\qquad
 \Div\mathcal N(Dv)=0
\end{equation}
for every locally Lipschitz map $v$, where $\mathcal N$ is locally Lipschitz. For \eqref{conformal} take $\mathcal N(X)=\operatorname{cof}X$ and use the Piola identity. If $X=tQ$, $Q\in\mathrm{SO}(n)$, then $(\operatorname{cof}X)_i=t^{n-2}X_i$. Thus we may take $T_i(a)=g(|a|)a$ with $g$ smooth, positive, nondecreasing, equal to $t^{n-2}$ on the specified interval of positive scales and constant near zero and infinity. Such a function is obtained by cutting off the derivative just outside the interval and integrating with the value fixed at its left endpoint. This also gives $T_i(0)=0$.

We shall impose a Dini condition on $DT_i$ only in the next subsection. For a matrix field $V$ put
\[
\omega(V;B)=\left(\fint_B|V-(V)_B|^2\dx\right)^{1/2} .
\]
Take $G=\{\mathcal Mh\le s\}$. This set is closed and $|\R^n\setminus G|\le CI/s$. On each ball $B$ centered in $G$ we have
\begin{equation}\label{row-data}
 \fint_B d_K(Du)\dx\le 2s,\qquad
 \fint_B d_K(Du)^2\dx\le Cs
\end{equation}
by the preliminary Lipschitz bound. Solve $\Div T(Dz)=0$ on $B$, $z-u\in\mathrm W^{1,2}_0(B,\R^N)$, using strong monotonicity. By \eqref{piola-match},
\[
 \lambda\int_B |Du-Dz|^2\dx
 \le\int_B(T(Du)-\mathcal N(Du)):(Du-Dz)\dx .
\]
The right hand side is bounded by $C\|d_K(Du)\|_2\|Du-Dz\|_2$, with norms on $B$. Hence $\fint_B|Du-Dz|^2\dx\le Cs$.

Each first derivative of $z_i$ solves a scalar uniformly elliptic equation in divergence form, with coefficient $DT_i(Dz_i)$. Indeed difference quotients solve the equations with the derivative averaged on the segment between the two gradients. The interior Caccioppoli inequality gives local $\mathrm W^{1,2}$ bounds on these quotients and allows passage to the limit. The De Giorgi--Nash estimate, applied after subtraction of a constant, gives $\omega(Dz;\theta B)\le C\theta^\alpha\omega(Dz;B)$ for $0<\theta<1/4$ and some $\alpha>0$ (see~\cite[Chapter~8]{GT}). Consequently
\[
 \omega(Du;\theta B)\le C\theta^\alpha\omega(Du;B)+C_\theta\sqrt s .
\]
Choose $\theta$ so the first coefficient is at most $1/2$. Apply the estimate starting from $\theta^{-j}B$ and let $j\to\infty$, using the Lipschitz bound. We obtain
\begin{equation}\label{rough}
 \omega(Du;B)^2\le Cs\qquad\text{for every ball centered in }G.
\end{equation}

\subsection{The estimate with the first power of the distance}
Using \eqref{rough} directly in \eqref{mean-aff} would give an error of order $\sqrt s$. We would have to take $s$ of order $\epsilon^2$, at a cost of order $I/\epsilon^2$. We use \eqref{rough} once more, now to estimate the remainder on linearizing the equation. For Lipschitz continuous $DT$ this remainder is quadratic, so its mean is bounded by $Cs$. We now assume that $DT$ is locally Dini continuous. Mere continuity does not suffice, as we shall see in Section~\ref{sec:smoothgraph}.

Write
\[
 [V]_{1,\infty;B}=\sup_{t>0}t\,\frac{|\{x\in B:|V(x)|>t\}|}{|B|},
 \qquad X=\sup_{B}\inf_A[Du-A]_{1,\infty;B},
\]
where the supremum is over balls centered in $G$ and the infimum over constant matrices. By \eqref{rough}, $X\le C\sqrt{s}$. On each such $B=B_r(y)$ take a minimizing $A$, which exists by lower semicontinuity and coercivity. The quasi-triangle inequality with constant two, applied to $A-(Du)_B$, gives
\[
 |A-(Du)_B|\le C\sqrt s,\qquad \fint_B|Du-A|^2\dx\le Cs .
\]
In particular $A$ stays in a fixed ball. Set $\mathbb A=DT(A)$. Then
\[
 \Div(\mathbb A Du)=\Div H,\qquad
 H=T(Du)-\mathcal N(Du)-\big(T(Du)-T(A)-\mathbb A(Du-A)\big).
\]
Let $\mu$ be a Dini modulus of $DT$ on a ball containing all the matrices under consideration. For $0<d<1$ we have
\begin{equation}\label{freezeb}
 \fint_B|H|\dx\le C_d s+\eta(d) X,\qquad
 \eta(d)=2\sum_{j=0}^\infty\mu(2^{-j}d)\longrightarrow0
 \quad(d\downarrow0).
\end{equation}
Indeed \eqref{piola-match} and \eqref{row-data} bound the mean of $|T(Du)-\mathcal N(Du)|$ by $Cs$. The Taylor remainder in parentheses is bounded by $t\mu(t)$ with $t=|Du-A|$. On $\{t>d\}$ use $Ct^2/d$ and the mean square bound for $t$. On $\{2^{-j-1}d<t\le2^{-j}d\}$ the remainder is at most $2^{-j}d\mu(2^{-j}d)$, while the relative measure of this set in $B$ is at most $2^{j+1}X/d$. Summation gives \eqref{freezeb}.

Solve $\Div(\mathbb A Dg)=\Div(\boldsymbol1_B H)$ on $\R^n$ using the fundamental solutions of the scalar constant coefficient equations. By commutation of derivatives the skew-symmetric part of each constant matrix $DT_i(A_i)$ drops out of the second order operator. The kernels acting on $H$ have size $C|x|^{1-n}$, and their derivatives give singular integral operators of weak type $(1,1)$, including a possible constant multiple of the identity~\cite[Chapter~II]{Stein}. The bounds are uniform by \eqref{row-ell}, since a linear change of variables reduces each equation to the Laplace equation. Thus, writing $h_B=\fint_B|H|\dx$,
\begin{equation}\label{weakpot}
 r^{-1}\fint_B|g|\dx+[Dg]_{1,\infty;B}\le Ch_B .
\end{equation}

The map $f=u-g$ solves the homogeneous constant coefficient system in $B$. Hence
\begin{equation}\label{lin-decay}
 \sup_{\frac12 B}\big(|Df-A|+r|D^2f|\big)
 \le C\left(\fint_B |Df-A|^{1/2}\dx\right)^2\le C(X+h_B).
\end{equation}
To obtain the exponent $1/2$, for $5/8\le a<b\le3/4$ bound the supremum of $|Df-A|$ on $aB$ by $C(b-a)^{-n}$ times its mean on $bB$. Estimate one factor $|Df-A|^{1/2}$ by its supremum and use Young's inequality with coefficient $2^{-2n-1}$ on the outer supremum. Iterating on the radii $3/4-2^{-j}/8$, $j\ge0$, bounds the supremum on $\tfrac58 B$. The interior derivative estimate then gives the first inequality on $\tfrac12 B$. For the second use the distribution function bound $(\fint_B |V|^{1/2}\dx)^2\le4[V]_{1,\infty;B}$ for $V=Du-A$ and $V=Dg$.

Taking $Df(y)$ as comparison matrix on $\theta B$, $0<\theta<1/2$, and using \eqref{weakpot} and \eqref{lin-decay} gives
\[
 \inf_P [Du-P]_{1,\infty;\theta B}
 \le C\theta X+C_\theta h_B.
\]
Every ball in the supremum defining $X$ occurs as $\theta B$. Choose $\theta$ with $C\theta\le1/4$, then $d$ with $C_\theta\eta(d)\le1/4$. Taking the supremum and using \eqref{freezeb} yields $X\le Cs$ and consequently $h_B\le Cs$.

It remains to check that $A$ is close to $K$. On a subset of positive measure of $\tfrac12 B$ we have both $d_K(Du)\le Cs$ and $|Dg|\le Cs$, by \eqref{row-data} and \eqref{weakpot}. Since $|Df-A|\le Cs$ there, we infer $d_K(A)\le Cs$. Moreover $l(x)=f(y)+A(x-y)$ satisfies $\fint_{\frac12 B}|u-l|\dx\le Crs$ by \eqref{weakpot} and \eqref{lin-decay}. Applying this argument on the doubled ball gives \eqref{mean-aff} for $v=u$. Use \eqref{variable-average} and note that $d_K(Du)\le2s$ almost everywhere on $G$. For data affine off a bounded set the complement of $G$ is bounded. The measure of the set changed in the two modifications together is at most $CI/s$ in terms of the original integral. Taking $s=c\epsilon$ with $c$ small proves \eqref{rel-benefit} with $\sigma=1$ under \eqref{row-ell} and \eqref{piola-match} when $DT$ is locally Dini continuous. This proves the assertion of Theorem~\ref{relative} for \eqref{conformal}.

No exponent smaller than one is possible in \eqref{rel-benefit}, even for a fixed $K$. Indeed choose $A\in K$ maximizing $|A|$, put $E=A/|A|$ if $A\ne0$ and take any matrix $E$ of norm one otherwise. For a fixed smooth cutoff $\chi$ equal to one on $B_1$ and zero outside $B_2$, let $u(x)=Ax+2\epsilon\chi(x)Ex$. Its total distance integral is $O(\epsilon)$, whereas the derivative has distance $2\epsilon$ from $K$ on $B_1$. By locality any admissible map must differ from $u$ almost everywhere there.

\section{Truncation by means of the Beltrami equation}\label{sec:beltrami}

We return to two dimensions. Write a real linear map as $Xz=X^+z+X^-\overline z$, so that
\[
 |X|^2=2(|X^+|^2+|X^-|^2),\qquad
 \opn X=|X^+|+|X^-|,\qquad \det X=|X^+|^2-|X^-|^2 .
\]
With $\partial=(\partial_1-i\partial_2)/2$ and $\bar\partial=(\partial_1+i\partial_2)/2$ we have $(Du)^+=\partial u$ and $(Du)^-=\bar\partial u$. Throughout this section we suppose that \eqref{chords} holds. By Kirszbraun's theorem there is a $k$-Lipschitz function $\mathcal H\colon\C\to\C$ such that
\begin{equation}\label{graph}
 K\subset\{X:X^-=\mathcal H(X^+)\}.
\end{equation}
Only the inclusion is required. In particular $K$ may be disconnected.

\subsection{The projection and the oscillation of the gradient}
In proving their result on gradient Young measures Astala and Faraco~\cite[Theorem~1.2]{AF} first choose a measurable $\mu$, $|\mu|\le k$, minimizing $|\bar\partial u-\mu\partial u|$ pointwise. They then solve an inhomogeneous Beltrami equation for a correction $w$. Thus $\bar\partial(u-w)=\mu\partial(u-w)$ on the domain in question, and the norm of $Dw$ is estimated by that of the initial error. They also point out the use of nonlinear Beltrami operators for elliptic graphs~\cite[Remark~4.2]{AF}. The invertibility theorem of Astala, Iwaniec and Saksman~\cite[Theorem~1]{AIS} applies for $1+k<p<1+1/k$, with the usual interpretation for $k=0$.

For our purpose the correction can be made in $\mathrm L^2$. The issue is that even a small correction of the gradient in this space can change the map everywhere. Also, the solution may have gradients in the part of the graph outside $K$. We shall therefore leave a bounded error in the equation and estimate separately the oscillation of the corrected gradient and the measure of the set where we have to change values.

For $u\in\mathrm W^{1,2}_{\loc}(\C,\C)$ write $\mathcal R(u)=\bar\partial u-\mathcal H(\partial u)$. Given $e\in\mathrm L^2(\C)$ solve
\begin{equation}\label{solve-nl}
 \bar\partial w=\mathcal H(\partial u)-\mathcal H(\partial u-\partial w)+e .
\end{equation}
Indeed, writing $\partial w=\mathcal S\bar\partial w$ with $\mathcal S$ the Beurling transform, the right hand side is a contraction in $\bar\partial w$ since $\mathcal S$ is an isometry of $\mathrm L^2$. The fixed point determines $w$ up to an additive constant in the homogeneous Sobolev space~\cite{AIM}. Thus
\begin{equation}\label{nlsplit}
 \|Dw\|_2\le\frac{2}{1-k}\|e\|_2,\qquad
 \mathcal R(u-w)=\mathcal R(u)-e .
\end{equation}

\begin{lemma}\label{oscgraph}
Suppose that $v\in\mathrm W^{1,2}_{\loc}(\C,\C)$, $Dv\in\mathrm L^\infty+\mathrm L^2$ and $\|\mathcal R(v)\|_\infty\le s$. Then
\begin{equation}\label{graphbmo}
 \sup_B\omega(Dv;B)\le C(k)s ,
\end{equation}
where the supremum is taken over all disks in the plane.
\end{lemma}
\begin{proof}
On a disk $B$ correct $v$ by \eqref{solve-nl} with $e=\boldsymbol1_B\mathcal R(v)$. The resulting $f$ solves the autonomous equation on $B$, and $\fint_B|Dv-Df|^2\dx\le Cs^2$. Subtracting $\mathcal H(0)\bar z$ normalizes the equation without changing the mean oscillations of the gradient. By Astala, Clop, Faraco, J\"a\"askel\"ainen and Koski~\cite[Proposition~2.1 and Corollary~2.3(2)]{ACFJK}, the directional derivatives of $f$ are quasiregular or constant and
\[
 \omega(Df;\theta B)\le C(k)\theta^{(1-k)/(1+k)}\omega(Df;B)
 \qquad(0<\theta\le1/2).
\]
The power here is obtained by dividing the $\mathrm L^2$ norm estimate by $|\theta B|^{1/2}$. Choosing $\theta$ sufficiently small gives
\[
 \omega(Dv;\theta B)\le\tfrac12\omega(Dv;B)+C(k)s .
\]
For every fixed center the oscillations are bounded on large disks by the assumption on $Dv$. Iteration proves \eqref{graphbmo}.
\end{proof}

For instance, if $u\in\mathrm W^{1,2}_{\loc}(\C,\C)$ and $d_K(Du)\in\mathrm L^2(\C)$, take $e=\mathcal R(u)$ in \eqref{solve-nl}. By choosing a nearest matrix in $K$ at each point we see that $Du\in\mathrm L^\infty+\mathrm L^2$. Since $|\mathcal R(u)|\le C d_K(Du)$, the lemma gives $D(u-w)=A$ constant. Necessarily $A\in K$, since $d_K(A)\le d_K(Du)+|Dw|$ is square integrable on the plane. We have proved
\[
 \|Du-A\|_2\le C(k)\|d_K(Du)\|_2.
\]
We next estimate the correction at the lower endpoint, where the strong norm estimate for the general Beltrami operator is unavailable.

\subsection{An estimate for the correction}
\begin{lemma}\label{weak-end}
Let $u\in\mathrm W^{1,2}_{\loc}(\C,\C)$ and $e\in\mathrm L^1(\C)\cap\mathrm L^\infty(\C)$ with $\|e\|_1\le I$ and $\|e\|_\infty\le L$, $L>0$. The solution of \eqref{solve-nl} has a representative $w$ such that for each $s>0$ there is a measurable set $D$ with
\begin{equation}\label{endpoint}
 |D|\le C L^k I s^{-(1+k)},\qquad
 \Lip(w|_{\C\setminus D})\le Cs,\qquad |Dw|\le Cs\quad\text{a.e. off }D .
\end{equation}
The constant depends only on $k$. If $u$ is affine off a disk and $e$ has bounded support, we can take $D$ bounded.
\end{lemma}

\begin{proof}
Suppose first $0<k<1$ and put $p=1+k$. We use the quasiconvexity theorem of Agazzi, Astala, the third author and others~\cite[Theorem~1]{Agazzi26}. With $t=\opn X$ and $y=|X^-|$ it gives
\begin{equation}\label{signedL}
 \int_\C L_a(Dw)\dx\le0,\qquad
 L_a(X)=
 \begin{cases}
 t^2-2ty&t\le a,\\
 a^2-2ay&t>a
 \end{cases}
 \quad (a>0).
\end{equation}
Indeed, first let $w$ be smooth and compactly supported. Periodize it on a square containing its support in the interior. Apply the theorem at zero to $\bar w/a$ and multiply by $-a^2$. Here one passes to the unit square by rescaling the independent and dependent variables by the same factor. Conjugation of the values interchanges the moduli of the conformal and anticonformal parts and reverses the sign of the determinant. Thus the integrand is $\det Dw=t^2-2ty$ on $\{t\le a\}$ and $-a^2(2y/a-1)$ on $\{t>a\}$. To pass to $Dw\in\mathrm L^2$, subtract the average of $w$ on $B_{2R}\setminus B_R$ before cutting off between the two circles. Poincar\'e's inequality on the annulus and smoothing give approximation of $Dw$ in $\mathrm L^2$ by compactly supported smooth gradients. Strong convergence in $\mathrm L^2$ gives uniform integrability and tightness of the squares. Thus continuity and $|L_a(X)|\le t^2$ justify passage to the limit.

Integrate \eqref{signedL} in $a$ against $a^{p-3}$ from $\tau>0$ to infinity. Fubini's theorem applies by the same quadratic bound. Write $\Phi_\tau(t,y)$ for the resulting integral of $L_a(X)$. For fixed $t$ it is nonincreasing and affine in $y$, with the absolute value of its slope bounded by
\[
 2\int_0^\infty a^{p-3}\min(t,a)\,\mathrm da\le C_p t^{p-1}.
\]
For $t>\tau$ we have
\[
 \Phi_\tau(t,y)=\int_\tau^t(a^{p-1}-2ya^{p-2})\,\mathrm da
                 +\frac{t^{p-2}}{2-p}(t^2-2ty).
\]
At $y_0=(p-1)t/p$ the terms of order $t^p$ cancel. Including the case $t\le\tau$ gives
\begin{equation}\label{criticalprofile}
\Phi_\tau(t,y_0)
 =\frac1p
 \begin{cases}
 \tau^{p-2}t^2&t\le\tau,\\
 \tau^{p-1}(2t-\tau)&t>\tau .
 \end{cases}
\end{equation}
For $X=Dw$, \eqref{solve-nl} gives $y\le k(t-y)+|e|$, whence $y\le y_0+|e|/p$.
Thus $\Phi_\tau(t,y)\ge\Phi_\tau(t,y_0)-C_p t^{p-1}|e|$.
Since $\int_\C\Phi_\tau(t,y)\dx\le0$, it follows from \eqref{criticalprofile} that
\begin{equation}\label{weak-tail}
 \tau^{p-1}\int_{\{t>\tau\}}t\dx
 \le C_p\int_\C t^{p-1}|e|\dx
 \le C_p\|t\|_2^{p-1}\|e\|_{2/(3-p)}\le C_p L^{p-1}I .
\end{equation}
In the last step we used \eqref{nlsplit} and $\|e\|_r\le I^{1/r}L^{1-1/r}$. Here $t=\opn{Dw}$ in integrals over the plane.

Apply the weak $(1,1)$ estimate to $t\boldsymbol1_{\{t>s/2\}}$ and use \eqref{weak-tail} with $\tau=s/2$ to obtain $|D|\le C_p L^{p-1}I s^{-p}$ for $D=\{\mathcal Mt>s\}$. At every point off $D$, Poincar\'e's inequality bounds the mean oscillation of $w$ on each centered disk of radius $r$ by $Crs$. The means therefore converge as $r\downarrow0$, by summation on dyadic radii, and the point is a Lebesgue point for this representative. Comparing means as in Section~\ref{sec:conform} gives the Lipschitz bound.

If outside a disk $u$ is affine and $e=0$, $w$ solves an autonomous equation there. Its first derivatives satisfy the interior supremum estimate for quasiregular maps. Since $Dw\in\mathrm L^2$, $|Dw|$ tends uniformly to zero in the essential supremum norm at infinity. Large disks have small averages of $t$ by Cauchy--Schwarz. Thus $\{\mathcal Mt>s\}$ is bounded in this case.

For $k=0$ we have $\bar\partial w=e$. Up to a constant $w$ is the Cauchy transform of $e$, since the derivative of the entire holomorphic difference is square integrable. The integral is continuous since $e\in\mathrm L^1\cap\mathrm L^\infty$, as is seen by splitting off a small disk about the singularity. Write $\mathcal S_* e$ for the maximal truncated Beurling transform. For $r=|x-y|>0$ we have
\[
 |w(x)-w(y)|\le Cr\big(\mathcal M|e|(x)+\mathcal M|e|(y)+\mathcal S_* e(x)\big).
\]
Indeed on $B_{2r}(x)$ the two integrals with kernels of order $-1$ are estimated by summing on dyadic annuli about $x$ and $y$, respectively. Outside this disk, the linear term in the difference of the kernels gives a truncated Beurling transform multiplied, up to sign, by $x-y$. The remainder is bounded by
$Cr^2\int_{|z-x|>2r}|e(z)|\,|z-x|^{-3}\,\mathrm dz\le Cr\mathcal M|e|(x)$.
The weak $(1,1)$ estimates for the two maximal operators~\cite[Chapters~I and~II]{Stein} give \eqref{endpoint} by deleting the set where their sum exceeds $s$. Both maximal functions tend to zero at infinity for compactly supported $e$. The derivative estimate follows also by locality after Lipschitz extension.
\end{proof}

\subsection{Returning to the compact set}
\begin{proof}[Proof of Theorem~\ref{relative} for \eqref{chords}]
Take $0<s\le1$ and use the notation and preliminary truncation of Section~\ref{sec:conform}. Let $C_0$ be such that $|\mathcal R(u)|\le C_0d_K(Du)$. Let $e$ be the difference between $\mathcal R(u)$ and its nearest point in the closed disk of radius $C_0s$ about zero. Solve \eqref{solve-nl} for $w$. We have
\[
 |e|\le C_0 h,\qquad \|e\|_\infty\le C,\qquad
 \|\mathcal R(u-w)\|_\infty\le C_0s
\]
by \eqref{nlsplit}. Put $v=u-w$. Lemma~\ref{oscgraph} gives $\omega(Dv;B)\le Cs$ on every disk. By the John--Nirenberg inequality~\cite{JN}, $Dv$ is locally in $\mathrm L^p$ for every finite $p$. Hence $v$ and $w$ have continuous representatives.

Apply Lemma~\ref{weak-end} with $\|e\|_1\le C_0I$. Enlarge $D$ by $\{d_K(Du)>2s\}$, of measure at most $I/s$, and put
\[
G_0=\{\mathcal M\boldsymbol1_D\le 1/2\},\qquad G=\overline{G_0\setminus D} .
\]
Since $G_0$ is closed and $G_0\cap D$ is null, $G\subset G_0$ and $|\C\setminus G|\le C|D|\le C I s^{-(1+k)}$. Off $D$ the representative in Lemma~\ref{weak-end} agrees with the continuous representative, by the convergence of the means for $k>0$ and continuity of the Cauchy transform for $k=0$. Thus $w$ is $Cs$-Lipschitz on $G$ by continuity and $v|_G$ is Lipschitz as well.

Every disk $B$ centered in $G$ has at least half its measure outside $D$. There $d_K(Dv)\le Cs$ almost everywhere. Since $\omega(Dv;B)\le Cs$ on the whole disk, it follows that $d_K((Dv)_B)\le Cs$. By Poincar\'e's inequality \eqref{mean-aff} holds with $l_B$ of gradient $(Dv)_B$ and mean $(v)_B$. Consequently \eqref{variable-average} gives $\widetilde v$ with $d_K(D\widetilde v)\le Cs$ off $G$. Add a $Cs$-Lipschitz extension of $w|_G$. On $G$ the sum equals $u$, so its derivative agrees with $Du$ almost everywhere there by locality. Thus the distance bound holds on $G$ as well as off $G$. If $u$ was affine outside a bounded set, $e$ has bounded support and $\C\setminus G$ is bounded. The initial truncation costs at most $CI$ in terms of the original integral. Taking $s=c\epsilon$ with $c$ small proves the assertion.
\end{proof}

\subsection{Sharpness of the exponent}
The graph need not be differentiable, and its behavior at a single point can determine the optimal power. Put
\begin{equation}\label{anti-data}
 K=\{X:|X^+|\le1,\ X^-=k|X^+|\},\qquad
 \alpha=\frac{1-k}{1+k},\qquad
 u(re^{i\theta})=
 \begin{cases}
 r e^{-i\theta}&r\le1,\\
 r^{-\alpha}e^{-i\theta}&r>1 .
 \end{cases}
\end{equation}
This map is Lipschitz. Outside $B_1$ we have
\[
 \partial u=-\tfrac12(1+\alpha)r^{-1-\alpha}e^{-2i\theta},\qquad
 \bar\partial u=\tfrac12(1-\alpha)r^{-1-\alpha}=k|\partial u|.
\]
Inside $B_1$ the gradient has a fixed positive distance from $K$. We claim that
\begin{equation}\label{endpoint-sharp}
 c\epsilon^{-(1+k)}\le \cost_K(u,\epsilon)\le C\epsilon^{-(1+k)}
\end{equation}
for all sufficiently small $\epsilon>0$. The upper bound follows from Theorem~\ref{relative}. Alternatively cut the map off to zero in $B_R$, recovering it outside $B_{2R}$, where $R=C_1\epsilon^{-1/(1+\alpha)}$ with $C_1$ large. Indeed a cutoff with gradient bounded by $C/R$ gives a gradient of norm at most $CR^{-1-\alpha}\le\epsilon$ on the intervening annulus, and $0\in K$.

Let $g$ be an admissible replacement. By Lemma~\ref{oscgraph}, $\omega(Dg;B)\le C\epsilon$ on every disk. In $R<|z|<2R$, $R>1$, consider the two subsets defined by $\cos(2\theta)>1/2$ and $\cos(2\theta)<-1/2$. Each has area $\pi R^2$. If $|\{g\ne u\}|<\pi R^2/2$, the real part of $\partial g$ has opposite signs and modulus at least $c R^{-1-\alpha}$ on subsets of area at least $\pi R^2/2$ in each of these sectors, by locality. Whatever the sign of the mean of $\operatorname{Re}\partial g$ on $B_{2R}$, one of these two subsets contributes at least $c R^{-2-2\alpha}$ to the mean square oscillation. Thus $\omega(Dg;B_{2R})\ge c R^{-1-\alpha}$. Taking now $R=c_1\epsilon^{-1/(1+\alpha)}$ with $c_1$ small gives a contradiction. This proves \eqref{endpoint-sharp} since $2/(1+\alpha)=1+k$.

\subsection{Differentiable graphs}\label{sec:smoothgraph}
Suppose that the correspondence on $K$ admits a $\mathrm C^1$ extension $\mathcal H$ as in \eqref{graph} with locally Dini continuous derivative and $k'=\Lip\mathcal H<1$. We allow $k'$ to exceed the constant $k$ in \eqref{chords}. We show that the power one suffices in \eqref{rel-benefit}.

We use the construction of Lamy, Lorent and Peng~\cite[Lemma~3.1 and Proposition~1.3]{LLP}. For a smooth compact connected one-dimensional submanifold without boundary satisfying \eqref{chords} they obtain a smooth extension and the two monotone fields below. The conclusion therefore applies to every compact subset of such a curve.

Write $P,Q$ for the rows of the matrix with coefficients $(a,\mathcal H(a))$. Each row, as a function of $a$, is an isometry perturbed by a $k'$-Lipschitz map. Hence each gives a global bi-Lipschitz coordinate on the graph. Surjectivity follows by contraction and differentiability of the inverse by the inverse function theorem. The formula for the derivative of the inverse also gives its local Dini continuity. Let $J$ denote rotation through $\pi/2$ and put
\[
 T_1(P)=-JQ(P),\qquad T_2(Q)=JP(Q).
\]
These are the two rows of the cofactor on the graph. For either row the monotonicity product in \eqref{row-ell} is the determinant of the difference of the two matrices. For parameters $a,a'$ this is
\[
 |a-a'|^2-|\mathcal H(a)-\mathcal H(a')|^2\ge(1-(k')^2)|a-a'|^2 .
\]
Since each row difference has length between $(1-k')|a-a'|$ and $(1+k')|a-a'|$, we have \eqref{row-ell} with $\lambda=(1-k')/(1+k')$ and $L=1/\lambda$. Section~\ref{sec:conform} now applies.

If $D\mathcal H$ is merely continuous, every exponent $\sigma>1$ in \eqref{rel-benefit} is still possible. Fix $1<p<2$ and repeat the proof in Section~\ref{sec:conform} with
\[
 h=d_{K_{c\epsilon}}(Du),\qquad G=\{\mathcal Mh\le c\epsilon^p\},\qquad 0<c\le1 .
\]
The two bounds in \eqref{row-data} now have right hand sides $C c\epsilon$ and $C c\epsilon^p$, respectively, since $d_K(Du)\le c\epsilon+h$ and $h$ is bounded. Only the second bound enters the comparison with $z$. Hence $\omega(Du;B)^2\le C c\epsilon^p$ for all disks centered in $G$. We give the remaining details.

Use the notation $\|V\|_{p,B}=(\fint_B|V|^p\dx)^{1/p}$ and put $Y=\sup_B\|Du-(Du)_B\|_{p,B}$, again over disks centered in $G$. Freeze the equation at $A=(Du)_B$. For $0<d<1$ the same decomposition as in \eqref{freezeb} gives
\[
 \|H\|_{p,B}\le C_d c^{1/p}\epsilon+\mu(d)Y .
\]
Indeed $\fint_B d_K(Du)^p\dx\le C c\epsilon^p$, and on $\{|Du-A|>d\}$ use $|Du-A|^p\le d^{p-2}|Du-A|^2$. The strong $\mathrm L^p$ estimate gives $\|Dg\|_{p,B}\le C_p\|H\|_{p,B}$. Applying the interior estimate to $f=u-g$ and subtracting $Df(y)$, $y$ the center of $B$, on $\theta B$ gives
\[
 Y\le C\theta Y+C_{p,\theta}(C_d c^{1/p}\epsilon+\mu(d)Y).
\]
Choose $\theta$ and then $d$ small, obtaining $Y\le C_p c^{1/p}\epsilon$. Consequently $d_K((Du)_B)\le\fint_B d_K(Du)\dx+Y\le C_p c^{1/p}\epsilon$. On $G$ we have $d_K(Du)\le 2c\epsilon$ almost everywhere. Now Poincar\'e's inequality and \eqref{variable-average} give the assertion with $\sigma=p$ on choosing $c$ small, since $|\C\setminus G|\le C(c\epsilon^p)^{-1}\int_\C h\dx$. This also suffices for $\sigma\ge2$.

To see why continuity alone does not give the exponent one, consider the map
\[
 u(re^{i\theta})=
 \begin{cases}
 2r e^{-i\theta}&r\le1,\\
 r^{-1}(2+\log r)e^{-i\theta}&r>1 .
 \end{cases}
\]
On the exterior of the unit disk we have
\[
 \partial u=-x(r)e^{-2i\theta},\qquad \bar\partial u=y(r),\qquad
 x(r)=\frac{3/2+\log r}{r^2},\qquad y(r)=\frac1{2r^2}.
\]
Define $h(x(r))=y(r)$, $h(0)=0$, and continue $h$ by its tangent for $x>3/2$. Since $x$ is strictly decreasing and
\[
 h'(x(r))=\frac1{2(1+\log r)},
\]
the map $\mathcal H(a)=h(|a|)$ is a $\mathrm C^1$ function on the plane with Lipschitz constant $1/2$. Its derivative vanishes at zero and is not Dini continuous there, since $-x'(r)/x(r)\sim 2/r$ at infinity and hence $\int_0^1 h'(t)\,\mathrm dt/t=\infty$. Take $K$ to be the part of its graph with $|X^+|\le3/2$. The defect again vanishes off the unit disk and is a positive constant inside. This time
\begin{equation}\label{logloss}
 c\epsilon^{-1}\log(1/\epsilon)\le\cost_K(u,\epsilon)
 \le C\epsilon^{-1}\log(1/\epsilon)
\end{equation}
for small $\epsilon>0$. Indeed on the two sectors used in proving \eqref{endpoint-sharp} agreement off a set of area less than $\pi R^2/2$ now forces mean oscillation of order at least $R^{-2}\log R$. On cutting off as in that proof the gradient on the transition annulus is bounded by $C R^{-2}\log R$. Taking $R^2=b\epsilon^{-1}\log(1/\epsilon)$, first with $b$ small and then with $b$ large, gives the two bounds.

\subsection{Prescribing the integrands independently}
In Theorem~\ref{general-surg} we assumed \eqref{local-qc} for every admissible test map, including those for which $A+D\varphi$ might visit different components of $U$. For the sets in Theorem~\ref{relative} it suffices, after shrinking the neighborhoods, to use test maps for which $A+D\varphi$ stays in one of the prescribed neighborhoods.

\begin{cor}\label{independent}
Suppose $K$ satisfies \eqref{chords} or \eqref{conformal}, and let $E_1,\ldots,E_m$ be pairwise disjoint nonempty compact sets with union $K$. For each $i$ let $\F_i$ be of class $\mathrm C^j$ and quasiconvex in an open neighborhood $U_i$ of $E_i$. There is a globally quasiconvex $\mathrm C^j$ integrand agreeing with each $\F_i$ on a neighborhood of $E_i$ and with the exterior behavior in Theorem~\ref{general-surg}.
\end{cor}

\begin{proof}
The case $m=1$ follows from Theorem~\ref{general-surg}. Suppose $m\ge2$ and let $d$ be the minimum distance between the sets. Choose $0<s<\min(1,d/4)$ so that $(E_i)_s\subset U_i$ for each $i$. On the union of the open $s$-neighborhoods define $\F$ by the given integrands. Extend a test map in \eqref{local-qc} by zero and put $v(x)=Ax+\varphi(x)$. Thus $d_K(Dv)\le s$ almost everywhere on $\R^n$. In the planar case Lemma~\ref{oscgraph} gives $\sup_B\omega(Dv;B)\le Cs$. In the conformal case \eqref{rough} gives $\sup_B\omega(Dv;B)\le C\sqrt{s}$ since we can take $G=\R^n$. In both cases $C$ is independent of the test map and of $s$.

If the gradient visits one of the neighborhoods not containing $A$ on a set of positive measure, take a density point of this set. There is a ball about this point on which the set occupies precisely half the volume, since $Dv=A$ off a bounded set. The variance identity
\[
 2\omega(Dv;B)^2=\fint_B\fint_B|Dv(x)-Dv(y)|^2\,\mathrm dx\,\mathrm dy
\]
gives $\omega(Dv;B)\ge(d-2s)/2$. Choose $s$ so small that $C\sqrt{s}<(d-2s)/2$. The essential range of $Dv$ is then contained in a compact subset of the same $U_i$ as $A$, so that \eqref{local-qc} follows from the inequality for $\F_i$. Theorem~\ref{general-surg} applies.
\end{proof}

For example, one may prescribe
\[
 \G(X)=\det X\quad\text{near }I,\qquad
 \G(X)=1-2\det X\quad\text{near }-I
 \qquad(X\in\R^{2\times2})
\]
and obtain a smooth quasiconvex integrand even of linear growth. Here $k=0$ in \eqref{chords}. At two rank-one connected matrices one cannot prescribe arbitrary affine functions, since their slopes in the direction joining the matrices must be ordered.

There is no polyconvex extension of these two prescriptions, irrespective of the growth. Indeed, a supporting affine function of the minors at $I$ would coincide with $\det$ everywhere by the harmonicity argument in Proposition~\ref{pcgrowth}. At $-I$ this gives $-1\ge1$.

We record a further consequence for the planar case of Corollary~\ref{sameoutside}. With $p=2$ one can take the nonpolyconvex function there to be strongly quasiconvex. Here strong quasiconvexity means that the integrand remains quasiconvex after subtraction of a small positive multiple of $|X|^2$. Take the preceding $\G$ with quadratic exterior and put $h(X)=\G(X)+\eta|X|^2$, $0<\eta<1/8$. If $L(X)=a+B:X+c\det X$ supports $h$ at $I$, then near $I$
\[
 h(I+Z)-L(I+Z)=\eta|Z|^2+(1-c)\det Z .
\]
Testing with $Z=tI$ and $Z=t\operatorname{diag}(1,-1)$ gives $|1-c|\le2\eta$. The same polynomial identity at $Z=-2I$, with the local expression $\det X+\eta|X|^2$ continued from $I$, gives
\[
 L(-I)=1+2\eta-8\eta-4(1-c)\ge1-14\eta>-1+2\eta=h(-I),
\]
a contradiction.

For the local assertion we use the argument of the third author~\cite[Proposition~4 and Lemma~5]{KriPC}. At every $A$, rank-one convexity gives $D^2\G(A)-c_A D^2\det\ge0$ for some $c_A\in\R$. Since $D^2\G$ is uniformly continuous, $h-c_A\det$ is convex on a ball about $A$ of radius independent of $A$. Its tangent planes, with $c_A\det$ added back, give the supports in Proposition~\ref{pcgrowth} on that ball. We may therefore use $h$, after dilation, in the proof of Corollary~\ref{sameoutside}, choosing $B_t(0)$ to contain both neighborhoods after dilation. Since $h$ is quadratic at infinity, for large $d$ the regularized maximum with $dP$ used there equals $dP$ on the entire exterior. It retains strong quasiconvexity since we may subtract the same small multiple of $|X|^2$ from both arguments before taking the maximum.

\section{Projection onto gradients and the choice of matrices}
\label{sec:projection}

The sets $K(q)$ in Theorem~\ref{main} have interior in matrix space. In particular they contain rank-one connections and cannot satisfy \eqref{chords}. Projecting onto the larger cone of matrices of bounded distortion would discard both the bounds on the determinant and its coupling to the distortion in \eqref{K}.

We return to an arbitrary nonempty compact set $K\subset\M$. How much energy can we save by solving a linear Dirichlet problem once a nearest matrix has been chosen at each point? We shall see that if the gain $\Gamma$ in \eqref{gain} is small, this choice is stable under the resulting change of gradient.

Let $u\in\mathrm W^{1,2}(B,\R^N)$, $s\ge0$ and $\delta>0$. All norms in this section are on $B$ unless otherwise indicated.
Choose a measurable nearest matrix $P(x)\in K_s$ to $Du(x)$ and put
$R=Du-P$. Such a choice exists by the measurable selection theorem.
Let $\PP$ be the orthogonal projection in $\mathrm L^2(B,\M)$ onto
$\gradspace=\{Dw:w\in \mathrm W^{1,2}_0(B,\R^N)\}$ and let $\HH=I-\PP$. The space
$\gradspace$ is closed by Poincar\'e's inequality. Define
\begin{equation}\label{correct}
 Dw=\PP R,\qquad z=u-w,\qquad S=\HH R=Dz-P .
\end{equation}
In particular $\Div S=0$ by rows, $\Delta z=\Div P$ and
\begin{equation}\label{orth}
 E_s(z;B)\le\|Dz-P\|_2^2=E-\|\PP R\|_2^2,\qquad
 \|\Div R\|_{\mathrm H^{-1}}=\|\PP R\|_2 .
\end{equation}
For the last equality we equip the space $\mathrm W^{1,2}_0(B,\R^N)$ of test maps with the norm $\|D\varphi\|_2$.

\begin{prop}\label{identity}
With the above notation we have
\begin{equation}\label{reselect}
 \Gamma=\|\PP R\|_2^2+
 \sup_{P+D\in K_{s+\delta}}
 \big(2\langle S,D\rangle_{\mathrm L^2}-\|\HH D\|_2^2\big).
\end{equation}
The constraint holds almost everywhere and $D$ ranges over measurable
matrix fields. If $\Gamma/E\to0$ along a sequence with $E>0$, then
\begin{equation}\label{bad}
 \frac{\|\Div R\|_{\mathrm H^{-1}}}{\sqrt E}\to0,\qquad
 \frac1E\int_{\{|R|\le A\delta\}}|R|^2\dx\to0
 \quad\text{for every fixed }A\ge1 .
\end{equation}
\end{prop}
\begin{proof}
For each competitor in \eqref{energy}, minimizing first over fields
$P+D$ with values in $K_{s+\delta}$ gives the squared-distance integral. Reversing the order of the
two infima gives
\[
 m_{s+\delta}(u;B)=
 \inf_{P+D\in K_{s+\delta}}\|\HH(R-D)\|_2^2 ,
\]
which proves \eqref{reselect}. The choice $D=0$ proves the first limit
in \eqref{bad}. For the second, use $u$ as a competitor and observe that
$h^2-(h-\delta)_+^2\ge h^2/A$ for $0\le h\le A\delta$.
\end{proof}

\subsection{Stability under changes of the nearest matrix}
For a measurable $Q$ with values in $K_{s+\delta}$ write $D=Q-P$.
At the corrected gradient $Dz$ the change in the squared distance on replacing $P$ by $Q$ is
\[
 b_Q=|Dz-Q|^2-|Dz-P|^2=|D|^2-2S:D .
\]
Replacing $D$ in \eqref{reselect} by $\chi D$ for any characteristic function $\chi$ gives
\begin{equation}\label{switch}
 \Gamma-\|\PP R\|_2^2\ge
 \|\PP(\chi D)\|_2^2-\int_B\chi b_Q\dx .
\end{equation}
The projection term detects differences between nearest matrices,
even when the two pointwise costs coincide.

\begin{lemma}\label{unique}
For every such $Q$, every unit vector $e\in\R^n$ and $0<t<1$,
\begin{equation}\label{lam}
 t(1-t)\int_B|D\,e|^2\dx
 \le \Gamma-\|\PP R\|_2^2+t\int_B b_Q\dx .
\end{equation}
In particular, for any measurable choice $Q$ of nearest matrices
to $Dz$ in $K_s$ or in $K_{s+\delta}$,
\begin{equation}\label{uniqueq}
 \|Q-P\|_2^2\le4n(\Gamma-\|\PP R\|_2^2).
\end{equation}
\end{lemma}
\begin{proof}
Let $\chi_k(x)$ indicate that the fractional part of $k x\cdot e$
lies in $[0,t)$. Choose a bounded periodic Lipschitz primitive $h$ of
$\boldsymbol1_{[0,t)}-t$ extended with period one. Given
$a\in \mathrm C^\infty_c(B,\R^N)$, the test map
$\varphi_k=k^{-1}h(k x\cdot e)a(x)$ satisfies
\[
 D\varphi_k=(\chi_k-t)a\otimes e+o_{\mathrm L^2}(1).
\]
Use $\|\PP(\chi_k D)\|_2^2\ge
2\int_B\chi_k D:D\varphi_k\dx-\|D\varphi_k\|_2^2$ in
\eqref{switch}. Periodic averaging gives
\[
 \Gamma-\|\PP R\|_2^2+t\int_B b_Q\dx
 \ge t(1-t)\int_B (2(D\,e)\cdot a-|a|^2)\dx .
\]
Approximation of $D\,e$ in $\mathrm L^2$ proves \eqref{lam}. If $Q$ is nearest to $Dz$ in either set then $b_Q\le0$, since $P$ belongs to both. Take $t=1/2$ and sum over an orthonormal basis.
\end{proof}

Thus if $\Gamma=o(E)$, the residual $Dz-Q$ for \emph{any} new choice of nearest matrices differs from the divergence-free field $S=Dz-P$ by $o(\sqrt E)$ in $\mathrm L^2$. The proof uses oscillations both in the choice of matrices and in the test maps.

\section{An energy estimate from bounded mean oscillation}\label{sec:bmo}

Dolzmann, the third author and Zhang~\cite{DKZ} proved that minimizers
of the relaxed squared-distance integral have gradients locally of
bounded mean oscillation. Strong~\cite[Theorem~1.1]{StrongD}
obtained the same conclusion for local minimizers of
\[
 v\mapsto\int_\Omega (d_K^\ell)^{\qc}(Dv)\dx,\qquad 1<\ell<\infty ,
\]
where the superscript denotes the greatest quasiconvex minorant. Writing
$A_\ell(X)=|X|^{\ell-2}X$ for $X\ne0$ and $A_\ell(0)=0$, he uses
the estimate~\cite[Lemma~2.8\,(iii)]{StrongD}
\[
 \big|D[(d_K^\ell)^{\qc}](X)-\ell A_\ell(X)\big|
 \le C(1+|X|)^{\ell-2}
\]
and his regularity theorem for asymptotically $p$-Dirichlet integrals~\cite[Theorem~5.4]{StrongA}, here with $p=\ell$.

In our problem the map $z$ in \eqref{correct} minimizes the integral of $|Dv-P|^2$ in the Dirichlet class of $u$, with $P$ fixed. We have no minimality assumption for the relaxed distance integral. Since $\Div S=0$, one might try to
truncate $S$ directly. On $\R^n$ Schiffer's truncation of closed
$(n-1)$-forms~\cite[Proposition~5.3]{Sch} applies row by row to
divergence-free matrix fields in $\mathrm L^2$. On $B$, however, the
gradient constraint and the boundary values leave no freedom to
change $S$ alone. Indeed, if $\Div\widetilde S=0$,
$P+\widetilde S=D\widetilde z$ and
$\widetilde z-z\in\mathrm W^{1,2}_0(B,\R^N)$, then
\[
 \Delta(\widetilde z-z)=\Div(\widetilde S-S)=0 .
\]
Thus $\widetilde z=z$ and $\widetilde S=S$.

Instead we use the equation for $z$ to estimate the part of the energy carried by large values of $|S|$ in the concentric half-ball. It is important that the exponential estimate below contain the factor $E$, since the mean energy can be arbitrarily small. We use the seminorm
\[
 [V]_{\BMO(U)}=\sup_{D\subset U}\fint_D|V-(V)_D|\dx ,
\]
where the supremum is taken over balls.

\begin{lemma}\label{tails}
Assume $0\le s\le1$ and $E\le|B|$. Write $M=1+\max_{A\in K}|A|$.
The constants $C,c>0$ below depend only on $n,N,M$.
For $S$ and $z$ in \eqref{correct},
\begin{equation}\label{bmobound}
 [Dz]_{\BMO(\frac34 B)}+[S]_{\BMO(\frac34 B)}\le C .
\end{equation}
Moreover,
\begin{equation}\label{tail}
 \int_{\frac12 B\cap\{|S|>T\}} |S|^2\dx\le Ce^{-cT}E
 \qquad(T\ge1).
\end{equation}
\end{lemma}
\begin{proof}
Rescale to $B=B_1$. We have $\|P\|_\infty\le M$ and
$\int_B |Dz|^2\dx\le 2E+2M^2|B|$. For $B_r(x)\subset B$, split
$z=v+h$ there, where $\Delta v=\Div P$ with zero boundary values
and $h$ is harmonic. Testing with $v$ gives
$\fint_{B_r(x)} |Dv|^2\dx\le M^2$. If
\[
 \Phi(r,x)=\fint_{B_r(x)}
  |Dz-(Dz)_{B_r(x)}|^2\dx ,
\]
the interior derivative estimate for the harmonic matrix field $Dh$
after subtraction of a constant yields, for $0<\lambda<1/2$,
\[
 \Phi(\lambda r,x)\le
 C\lambda^2\Phi(r,x)+C\lambda^{-n}M^2 .
\]
Fix $\lambda$ so that $C\lambda^2\le1/2$. For $x\in B_{3/4}$
iterate from $r=1/4$ and compare intermediate radii by inclusion.
Larger radii are controlled by the initial $\mathrm L^2$ bound. This proves
\eqref{bmobound}, since $S=Dz-P$.

For later use in Section~\ref{sec:otherpowers} we give the last step
for $1<\ell<\infty$. Suppose that
$[S]_{\BMO(B_{3/4})}\le C$ and $\int_B|S|^\ell\dx\le E\le |B|$.
The constants in this step may depend also on $\ell$.
Cover $B_{1/2}$ by a fixed finite collection of cubes whose
circumscribed balls lie in $B_{3/4}$. Comparison of each subcube
with its circumscribed ball bounds the mean oscillation of $|S|$
on all subcubes by a fixed constant. By H\"older's inequality the
mean of $|S|$ on each initial cube is bounded by a fixed $L\ge1$.

In each initial cube select the maximal dyadic subcubes $Q$ on which
the mean of $|S|$ exceeds $L$. By maximality it is at most $2^n L$
on each $Q$. The selected cubes are disjoint within each initial cube
and satisfy
\[
 \sum_Q |Q|\le L^{-\ell}\sum_Q\int_Q|S|^\ell\dx\le L^{-\ell}E .
\]
By differentiation $|S|\le L$ almost everywhere on the rest of the
initial cube.
The John--Nirenberg inequality~\cite{JN} on $Q$ and the bound on
the mean give
$|Q\cap\{|S|>t\}|\le Ce^{-ct}|Q|$ for $t\ge L$.
Summing first within each initial cube and then over the fixed finite cover, and integrating the distribution function,
we obtain for $T\ge L$
\[
 \int_{B_{1/2}\cap\{|S|>T\}}|S|^\ell\dx
 \le C E\left(T^\ell e^{-cT}
       +\ell\int_T^\infty t^{\ell-1}e^{-ct}\dt\right)
 \le C E e^{-cT/2}.
\]
For $1\le T<L$ the original integral bound suffices after increasing
$C$. Taking $\ell=2$ and using \eqref{orth} proves \eqref{tail}.
\end{proof}

\begin{proof}[Proof of Theorem~\ref{main}\,(i)]
In \eqref{reselect} take $D=S\min(1,\delta/|S|)$, with $D=0$ at
zeros of $S$. Since $|D|\le\delta$, this change is admissible. Using
$\|\HH D\|_2\le\|D\|_2$ gives
\begin{equation}\label{basicgain}
 \Gamma\ge\|\PP R\|_2^2+
 \int_B\big(|S|^2-(|S|-\delta)_+^2\big)\dx .
\end{equation}
Set $\mu=2^{-n}$. If $\|\PP R\|_2^2\ge\mu E/4$ the result follows.
Otherwise, since $S=R-\PP R$, the second inequality in \eqref{stop} gives
$\|S\|_{\mathrm L^2(\frac12 B)}\ge\sqrt{\mu E}/2$.
Choose a fixed $T\ge1$ so that \eqref{tail} is at most $\mu E/8$.
For $0\le h\le T$, $h^2-(h-\delta)_+^2\ge(\delta/T)h^2$.
The second term in \eqref{basicgain} is therefore at least
$\delta\mu E/(8T)$.
\end{proof}

\begin{cor}\label{window}
Under the hypotheses of Theorem~\ref{main}\,(i), for $A\ge1$, $T\ge1$,
\begin{equation}\label{windoweq}
 \int_{\frac12 B\cap\{A\delta<|R|\le T\}}|R|^2\dx
 \ge 2^{-n} E-(A+C)\Gamma-Ce^{-cT}E .
\end{equation}
\end{cor}
\begin{proof}
The integral of $|R|^2$ over $\{|R|\le A\delta\}$ is at most
$A\Gamma$ as in the proof of \eqref{bad}. For $T\ge2$,
\[
 \int_{\frac12 B\cap\{|R|>T\}}|R|^2\dx
 \le 4\|\PP R\|_2^2+
 4\int_{\frac12 B\cap\{|S|>T/2\}}|S|^2\dx
 \le 4\Gamma+Ce^{-cT}E
\]
by \eqref{reselect} and \eqref{tail}. For $1\le T<2$ the same bound
follows from $\|R\|_2^2=E$ after increasing $C$. Subtract both
contributions from the energy in the half-ball.
\end{proof}

If $\Gamma=o(E)$ along a sequence with $E>0$, divide
\eqref{windoweq} by $E$. For each fixed $A\ge1$ and sufficiently
large fixed $T$, a positive fraction of the energy must then lie
in the half-ball where $A\delta<|R|\le T$. This is consistent
with concentration on sets of vanishing measure.

\subsection{Other powers of the distance}\label{sec:otherpowers}
We keep $p$ for the exponent in the smallness condition \eqref{stop} and denote the power of the distance by $\ell$. For $1<\ell<\infty$ write
\[
 E_{s,\ell}(u;B)=\int_B d_{K_s}^\ell(Du)\dx,\qquad
 m_{s,\ell}(u;B)=\inf_{v-u\in\mathrm W^{1,\ell}_0(B,\R^N)}E_{s,\ell}(v;B).
\]

\begin{prop}\label{ellgain}
Let $0\le s\le1$, $0<\delta\le1$ and $u\in\mathrm W^{1,\ell}(B,\R^N)$. If $E=E_{s,\ell}(u;B)\le |B|$ and $E_{s,\ell}(u;\tfrac12 B)\ge2^{-n}E$, then
\[
 \Gamma_\ell:= E-m_{s+\delta,\ell}(u;B)\ge c\delta E
\]
with $c>0$ depending only on $n,N,\ell$ and $\max_{A\in K}|A|$.
\end{prop}

\begin{proof}
Assume $E>0$. Fix a measurable choice $P(x)$ of a nearest matrix in $K_s$ to $Du(x)$ and minimize
\[
 \int_B|Dv-P|^\ell\dx,\qquad v-u\in\mathrm W^{1,\ell}_0(B,\R^N).
\]
Coercivity and strict convexity give a unique minimizer $z$.
Write $R=Du-P$ and $S=Dz-P$. Then
\[
 \Div A_\ell(S)=0,\qquad \|S\|_\ell^\ell\le\|R\|_\ell^\ell=E .
\]
The midpoint $(u+z)/2$ is admissible in the problem with $P$ fixed,
and $z$ is admissible in the definition of $m_{s+\delta,\ell}$. Hence
\[
 \left\|\frac{R+S}{2}\right\|_\ell^\ell
 \ge\|S\|_\ell^\ell\ge E_{s+\delta,\ell}(z;B)\ge E-\Gamma_\ell .
\]
Put $\mu=2^{-n}$. After division by $E^{1/\ell}$ the two fields
$R,S$ lie in the closed unit ball of $\mathrm L^\ell(B,\M)$.
By uniform convexity there exists $c_*>0$ depending only on $n,\ell$
such that either $\Gamma_\ell\ge c_* E$ or
$\|R-S\|_\ell\le(\mu E)^{1/\ell}/2$. In the first case we are done
since $\delta\le1$. In the second the half-ball hypothesis gives
$\int_{\frac12 B}|S|^\ell\dx\ge 2^{-\ell}\mu E$.

If $n=1$, the flux $A_\ell(S)$ is constant. Thus $S$ is constant as well.
For $n\ge2$ the equation $\Div A_\ell(Dz-P)=0$ is the one considered by
Strong~\cite[Lemma~5.3]{StrongA}, with the bounded field $-P$.
More precisely, applying the estimate of Diening, Kaplick\'y and
Schwarzacher~\cite[Remark~5.9, (5.6)]{DKS} to the $\R^N$-valued
one-form $Dz-P$ with weight one gives
\[
 [Dz]_{\BMO(D)}\le C\left([P]_{\BMO(2D)}
            +\fint_{2D}|Dz-(Dz)_{2D}|\dx\right)\qquad(2D\Subset B).
\]
In the conjugation argument of~\cite[Remark~5.9]{DKS} the Hodge star acts on each component and preserves the norm of the whole tuple, so it commutes with the radial maps $A_\ell$ and $A_\ell^{-1}$.
Write $r$ for the radius of $B$. For $D=B_{r/16}(x)$ with
$x\in\tfrac34 B$ the right hand side is uniformly bounded since
$\|P\|_\infty\le 1+\max_{A\in K}|A|$ and
$\int_B|S|^\ell\dx\le |B|$. This controls the mean oscillation on all
smaller concentric balls. For larger balls in $\tfrac34 B$ the same
integral bound suffices directly. Thus $[S]_{\BMO(\frac34 B)}\le C$
and the last part of the proof of Lemma~\ref{tails} gives
\[
 \int_{\frac12 B\cap\{|S|>T\}}|S|^\ell\dx\le C e^{-cT} E
 \qquad(T\ge1).
\]
Fix $T$ so the right hand side is at most $2^{-\ell-1}\mu E$.
Since $d_{K_{s+\delta}}(Dz)\le(|S|-\delta)_+$, we obtain
\[
 \Gamma_\ell\ge\int_B\big(|S|^\ell-(|S|-\delta)_+^\ell\big)\dx
 \ge\frac{\delta}{T}\int_{\frac12 B\cap\{|S|\le T\}}|S|^\ell\dx
 \ge\frac{\delta}{T}\,2^{-\ell-1}\mu E .
\]
Here we used $(1-\delta/h)_+^\ell\le 1-\delta/T$ for $0<h\le T$.
\end{proof}

\subsection{The comparison for a convex set}\label{sec:convexcomparison}
Let $K$ be convex. In his estimate for the first power of the distance,
M\"uller~\cite[Lemma~5]{M} uses a mollification of fixed radius and a
cutoff to recover the original map near the boundary. We follow
Gallenm\"uller~\cite[Lemma~3.1]{Gal} in varying the radius of
mollification instead. For gradients we can estimate the terms arising
from differentiation of the radius by using $|Du|\le M+d_{K_s}(Du)$,
where $M=1+\max_{A\in K}|A|$. This allows us to treat all powers
$1<\ell<\infty$ without an a priori $\mathrm L^\infty$ bound on $Du$.

Under the hypotheses of Proposition~\ref{ellgain} there are constants
$c_0>0$ and $0<\theta<1$, depending only on $n,N,\ell$ and $M$, such that
\[
 E\le c_0\delta^{n+\ell}|B|
 \quad\Longrightarrow\quad m_{s+\delta,\ell}(u;B)\le\theta E .
\]
Thus for $\ell=2$ we may take $p=n+2$ in \eqref{stop}.

Rescale to $B=B_1$ and put $h=d_{K_s}(Du)$. Choose a smooth cutoff
$0\le\chi\le1$ equal to one on $B_{5/8}$ and supported in $B_{7/8}$.
With $t=c\delta<1/8$ put
\[
 F_y(x)=x+t\chi(x)y,\qquad v(x)=\fint_{B_1}u(F_y(x))\,\mathrm dy .
\]
For $c$ small and $y\in B_1$ the maps $F_y$ are bi-Lipschitz
maps of $B$ onto itself, since $\|DF_y-I\|_\infty\le Ct$ and they
are the identity near the boundary. Their Jacobians are at least
$1-Ct$. In particular $v$ is admissible and its derivative is the
average of $Du(F_y)DF_y$. On $B_{5/8}$, convexity and H\"older's
inequality give
\[
 d_{K_s}(Dv(x))\le\fint_{B_t(x)}h(z)\,\mathrm dz
 \le C t^{-n/\ell} E^{1/\ell}\le\delta
\]
provided $c_0$ is sufficiently small depending on $c$.
On $B\setminus B_{5/8}$ use $|Du|\le M+h$ to obtain
\[
 d_{K_s}(Dv(x))\le (1+Ct)\fint_{B_1} h(F_y(x))\,\mathrm dy+Ct M .
\]
Choose $c$ so small that $Ct M\le\delta$. Since $F_y$ sends this
annulus into $B\setminus B_{1/2}$, Jensen's inequality and a change
of variables now give
\[
 E_{s+\delta,\ell}(v;B)
 \le \frac{(1+Ct)^\ell}{1-Ct}\int_{B\setminus B_{1/2}}h^\ell\dx
 \le \frac{(1+Ct)^\ell}{1-Ct}(1-2^{-n})E .
\]
Decreasing $c$ if necessary makes the last coefficient at most
$1-2^{-n-1}$. We then fix $c_0$ as above. Convexity enters in passing
from the average of the distances to the distance of the average.

\section{From a local gain to a bound on the modification set}
\label{sec:iteration}

To keep the final tolerance at most $\epsilon$ we shall make successive enlargements of $K$ whose widths sum to at most $\epsilon$. The gain $c\delta E$ of Theorem~\ref{main}\,(i) alone cannot ensure that the energy tends to zero in this procedure. Indeed if $\sum_j\delta_j<\infty$ and $c\delta_j\le1/2$, the product $\prod_j(1-c\delta_j)$ is positive. How large a gain suffices? How small may we require the mean energy to be at each step?

Let $0<\tau(\delta)\le\delta^2$ for small positive $\delta$. Suppose
that for some $s_0,c_1>0$ and $0\le\alpha<1$ we have
\begin{equation}\label{assumption}
 \left.
 \begin{aligned}
  &0<E_s(u;B)\le\tau(\delta)|B|,\\
  &E_s(u;\tfrac12 B)\ge2^{-n} E_s(u;B)
 \end{aligned}
 \right\}
 \quad\Longrightarrow\quad
 \Gamma\ge c_1\delta^\alpha E_s(u;B)
\end{equation}
for all sufficiently small $\delta>0$, uniformly in $0\le s<s+\delta\le s_0$, the ball $B$ and $u\in\mathrm W^{1,2}(B,\R^N)$. By translation and dilation it
suffices to impose \eqref{assumption} on the unit ball.

\begin{prop}\label{iteration}
Under \eqref{assumption} let $u$ be Lipschitz on $\R^n$ and
$E_0=\int_{\R^n} d_K^2(Du)\dx<\infty$.
For all sufficiently small $\epsilon>0$ the following estimates hold.
\begin{enumerate}
\item If $\tau(\delta)=c_0\delta^p$ with $p\ge2$ and $0<c_0\le1$, then
\begin{equation}\label{poly}
 \cost_K(u,\epsilon)\le C E_0 \epsilon^{-(p+\alpha)/(1-\alpha)} .
\end{equation}
\item If $\tau(\delta)=\exp(-L\delta^{-b})$ with $L>0$, $b>0$
and $\alpha+b<1$, then
\begin{equation}\label{stretched}
 \cost_K(u,\epsilon)\le C E_0
 \exp\big(C\epsilon^{-b/(1-\alpha-b)}\big).
\end{equation}
\end{enumerate}
The constants are independent of $u$ and $\epsilon$.
\end{prop}
\begin{proof}
\emph{One step.}
Write $h=d_{K_s}^2(Du)$, $H=\int_{\R^n}h\dx$, $0<H<\infty$.
Only $u\in \mathrm W^{1,2}_{\loc}$ is needed in this step.
If $H=0$ at any stage the iteration stops.
Let $O=\{\mathcal Mh>\tau(\delta)\}$ for the centered maximal
operator. Off $O$ we have $d_{K_{s+\delta}}(Du)=0$ almost everywhere.
For $x\in O$ take the largest radius $r>0$ for which the average of
$h$ on $B_r(x)$ is $\tau(\delta)$. This radius exists by continuity
and decay of the averages. For $B=B_{2r}(x)$ the choice of $r$ gives
\[
 2^{-n}\tau(\delta)|B|=\int_{\frac12 B}h\dx
 \le\int_B h\dx\le \tau(\delta)|B|.
\]
The radii are uniformly bounded by the first equality. By the covering
lemma there is a countable disjoint subfamily whose fivefold dilates
cover $O$. Denote the union of the disjoint balls by $U$. Since the average over $5B$ is
at most $\tau(\delta)$ by the choice of $r$, we have
\[
 |U|\le 2^n H/\tau(\delta),\qquad
 \int_O h\dx\le \sum_B\int_{5B}h\dx
       \le 5^n\tau(\delta)|U|\le 10^n\int_U h\dx .
\]
If $O$ is empty no change is needed. On the selected balls take
competitors in \eqref{assumption} achieving at least half the stated
gain and leave $u$ unchanged elsewhere. The resulting map $v$ satisfies
\begin{equation}\label{step}
 \int_{\R^n}d_{K_{s+\delta}}^2(Dv)\dx
 \le (1-c_2\delta^\alpha)H,\qquad
 |\{v\ne u\}|\le |U|.
\end{equation}
Indeed the energy saved is at least
$\int_{(O\cup U)^c} h\dx+(c_1/2)\delta^\alpha\int_U h\dx$.
Since $\int_{O\cup U}h\dx\le(1+10^n)\int_Uh\dx$, this proves \eqref{step} with $c_2=\min\{1/2,c_1/(2(1+10^n))\}$ for $\delta\le1$.

Boundedness of $K_{s_0}$ and the zero trace of the changes give
\begin{equation}\label{energy-glue}
 \|Dv-Du\|_2^2\le C(H+|U|),\qquad
 \|v-u\|_2^2\le C|U|^{2/n}(H+|U|).
\end{equation}
The second estimate follows from Poincar\'e's inequality on each ball.
These estimates justify gluing also for countably many balls.

\emph{Choice of the increments.}
Begin at $s=0$. Group the steps into blocks indexed by $k\ge0$.
In block $k$ use the increment $\delta_k=d\,2^{-k}$ a total of
$N_k=\lceil D\delta_k^{-\alpha-b}\rceil$ times, where we put
$b=0$ in case (i). At each step we replace $s$ by $s+\delta_k$.
For fixed $D\ge1$ we have
\[
 \sum_k N_k\delta_k\le C_D d^{1-\alpha-b}.
\]
Take $d=(\epsilon/C_D)^{1/(1-\alpha-b)}$ with $C_D$ sufficiently
large. By \eqref{step} the energy at the beginning of block $k$ is
at most
\[
 H_k=E_0\exp\left(-c_2D\sum_{j<k}\delta_j^{-b}\right).
\]
By the bound for $|U|$ in each step, the sum of the measures of the modification sets is at most $C\sum_k N_k H_k/\tau(\delta_k)$.

In case (i) this sum is bounded by
\[
 C_D E_0 d^{-p-\alpha}\sum_{k\ge0}
 2^{k(p+\alpha)} e^{-c_2Dk}.
\]
Take $c_2D>(p+2\alpha)\log 2$ so that this series and the one with square roots below converge. In case (ii) the $k=0$ term is at most
$C_D E_0d^{-\alpha-b}\exp(Ld^{-b})$. For $k\ge1$ the preceding
block alone contributes $2^{-b}\delta_k^{-b}$ to the sum in the
exponent of $H_k$. Choose $D$ so that $c_2 D2^{-b}>L+1$. The
remaining terms are then bounded by
$C_D E_0\delta_k^{-\alpha-b}\exp(-\delta_k^{-b})$.

In both cases $\sum_k N_k\big(H_k/\tau(\delta_k)\big)^{1/2}<\infty$.
Since the measures $|U|$ are summable, the factors $|U|^{1/n}$ in the estimates for $\|v-u\|_2$ are bounded. Thus \eqref{energy-glue} gives convergence in $u+\mathrm W^{1,2}(\R^n,\R^N)$.
At each stage $d_{K_\epsilon}\le d_{K_s}$. By strong convergence of the gradients and decay of the energies, the limit has gradient in $K_\epsilon$ almost everywhere. It has a Lipschitz representative and agrees
with $u$ almost everywhere off the union of the selected balls.
The measure estimates give \eqref{poly} and \eqref{stretched}.
\end{proof}

The same proof applies with $E_{s,\ell}$ and $\Gamma_\ell$ from Section~\ref{sec:otherpowers}. Require $\tau(\delta)\le\delta^\ell$ and $p\ge\ell$ in the polynomial case. In fact take $h=d_{K_s}^\ell(Du)$ and replace the two squared norms in \eqref{energy-glue} by the $\ell$th powers of the $\mathrm L^\ell$ norms, with $|U|^{\ell/n}$ in the second bound. For convergence it suffices to sum $N_k(H_k/\tau(\delta_k))^{1/\ell}$. This is finite on increasing $D$ in the polynomial case, and the same exponential comparison works in case (ii). The bounds on the measure are unchanged, with $E_0=\int_{\R^n}d_K^\ell(Du)\dx$.

\subsection{A necessary condition on the threshold}\label{summable}
There is a useful consequence of the proof when no particular rate in $\epsilon$ is sought. Let $\delta_k=2^{-k}$ and $L_k=\log(1/\tau(\delta_k))$. Suppose
\begin{equation}\label{threshold-series}
 \sum_{k\ge k_0}\delta_k^{1-\alpha}L_k<\infty .
\end{equation}
Then \eqref{assumption} implies $\cost_K(u,\epsilon)\le C_\epsilon E_0$ for each fixed $\epsilon>0$. Indeed, take
\[
 N_k=\left\lceil D\delta_k^{-\alpha}L_{k+1}\right\rceil .
\]
Since $\delta_k=2\delta_{k+1}$, \eqref{threshold-series} gives $\sum_k N_k\delta_k<\infty$. Fix $D$ large and start sufficiently far out that the total enlargement is at most $\min(\epsilon,s_0)$. Writing $H_k$ for the energy at the beginning of block $k$, we find from \eqref{step} applied in the preceding block that
\[
 \frac{H_k}{\tau(\delta_k)}\le E_0\exp\big(-(c_2D-1)L_k\big)
\]
for every block except the first. Since $N_k\le C/\delta_k$ and $L_k\ge2k\log 2$, both series in the preceding proof converge for $c_2D>2$. The first block costs at most $C_\epsilon E_0$. The same argument applies to the power $\ell$ with $\tau(\delta)\le\delta^\ell$, using $L_k\ge\ell k\log 2$ and the series with exponent $1/\ell$.

Under \eqref{threshold-series} and \eqref{assumption} we thus obtain the estimate \eqref{fixed-cost} below, with the first power of the distance on the right. Indeed the preliminary Lipschitz modification in Section~\ref{sec:conform}, with $h=d_K(Du)$, costs at most $C\int h\dx$. By locality and the uniform Lipschitz bound the integral of the squared distance for the modified map is at most $C\int h\dx$ as well.

For each of the sets in Theorem~\ref{failure}, \eqref{assumption} therefore forces the series in \eqref{threshold-series} to diverge. In fact the maps there have uniformly bounded gradients and hence $\int_{\R^n}d_K^\ell(Du_j)\dx\to0$ for every $\ell>1$, whereas $\cost_K(u_j,\epsilon_0)\ge c_0$. In particular no threshold $\exp(-L\delta^{-b})$ with $\alpha+b<1$ suffices for any of these sets, even if $L$ may depend on $K$. The conclusion applies also to
\[
 \tau(\delta)=\exp\left(-\frac{L\delta^{-(1-\alpha)}}{(\log(1/\delta))^{1+\gamma}}\right),
 \qquad L,\gamma>0 .
\]

\section{Sharp growth at a branch point}\label{sec:branch}

To prove Theorem~\ref{main}\,(ii) we shall construct a map of degree
two for which the cost of modification grows faster than any power
of $1/\epsilon$. How far from the branch point must we change the map
to bring the gradient within distance $\epsilon$ of $K(q)$? We first
determine the least possible growth at a branch point under this
constraint.

Identify $\R^2$ with $\C$ and fix $K=K(q)$ as in \eqref{K}, $q>1$.
In this and the next section constants may depend on $q$, and
$X\ge Y$ denote the singular values of a matrix. For small
$\epsilon\ge0$ every matrix in $K_\epsilon$ has positive determinant,
$1/2\le J=XY\le2+C\epsilon$ and $X\le2+\epsilon$. Put
\[
 A=A_\epsilon=\min\{a>0:\operatorname{diag}(2a,a)\in K_\epsilon\}.
\]
Thus $A$ is the least positive $a$ for which the gradient of
$r e^{i\theta}\mapsto a r e^{2i\theta}$ belongs to $K_\epsilon$
almost everywhere. We shall see that the same constant governs the
growth of arbitrary proper Lipschitz maps of degree two under this
constraint. The proof uses a supporting line in the plane of singular
values and an area estimate for the square root of the map after
subtraction of the branch value.

\subsection{The supporting line}
For $0<\epsilon$ sufficiently small there is $0<m<1/2$ such that,
with $\kappa=1-2m$,
\begin{equation}\label{supportline}
 Y\ge mX+\kappa A\qquad\text{on }K_\epsilon ,
\end{equation}
with equality only for $(X,Y)=(2A,A)$. Moreover, as $\epsilon\downarrow0$,
\[
 \eta:=1-A\sim (2\sqrt5\,\epsilon)^{1/q},\qquad
 \kappa\sim \tfrac q4\,\eta^{q-1}.
\]

To verify this, let $G$ denote the inverse of the increasing concave
function $j\mapsto 2j-4^{-q}(2-j)^q$ on $[0,2]$, restricted to
arguments in $[0,4]$. The pairs in $K$ satisfy $X\le2$ and
$Y\ge f(X)$, where $f(x)=G(x^2)/x$ for $0<x\le2$. The pairs
$(x,f(x))$ are attained in $K$ for $x$ sufficiently close to $2$
from below, since $G(x^2)\in[1,2]$ and $f(x)<x$ there. For $0<x<2$,
\[
 f''(x)=4xG''(x^2)+\frac{2}{x^3}
 \big(G(x^2)-x^2G'(x^2)\big)>0
\]
by convexity of $G$, $G(t)>t/2$ and $G'(t)\le1/2$ for $0<t<4$.
At the endpoint $f(2)=1$, $f'(2-)=1/2$.

Take $\xi<2$ close to $2$ and put
\[
 m=f'(\xi),\qquad
 d=\frac{f(\xi)-\xi/2}{1+m/2},\qquad
 \epsilon=d\sqrt{1+m^2},\qquad
 (2a,a)=(\xi,f(\xi))+d(m,-1).
\]
The tangent at $\xi$, translated outwards by $\epsilon$, passes
through $(2a,a)$. It supports the singular-value pairs of $K_\epsilon$.
Indeed the ordered singular-value map is $1$-Lipschitz for the
Euclidean matrix norm. In the present setting this follows by writing
a matrix of positive determinant as $z\mapsto \alpha z+\nu\overline z$, with singular values
$|\alpha|\pm|\nu|$ and squared norm $2(|\alpha|^2+|\nu|^2)$.
The original tangent has a unique contact by strict convexity, and
equality after translation requires displacement in its outward
normal direction. The diagonal pair $(2a,a)$ is realized, and the
supporting inequality on the ray $(2t,t)$ gives $t\ge a$.
Thus $a=A_\epsilon$. Continuity in $\xi$ and the limit at $2$ cover
every sufficiently small positive $\epsilon$.

Finally, for $h=1-\xi/2$ one has $2-G(\xi^2)\sim4h$.
The defining equation of $G$ and its first derivative give
\[
 f(\xi)-\xi/2=\frac{(2-G(\xi^2))^q}{2\cdot4^q\xi}
 \sim h^q/4,\qquad
 1-2f'(\xi)\sim(q/4)h^{q-1}.
\]
Since $\eta=h-md/2\sim h$, the claimed asymptotics follow.
For $\epsilon=0$ the ray meets $K$ only at $(2,1)$, so $A_0=1$.

\subsection{Growth and rigidity}
\begin{lemma}\label{branch}
Let $g\colon\C\to\C$ be a proper Lipschitz map of topological degree
two with $Dg\in K_\epsilon$ almost everywhere, where $0\le\epsilon$
is sufficiently small. There is a unique branch point $p$.
Writing $b=g(p)$, we have
\begin{equation}\label{expansion}
 \sup_{x\in B_r(p)}|g(x)-b|\ge A_\epsilon r\qquad(r>0).
\end{equation}
The constant is optimal. Equality at a radius $r_0$ implies that
for some $\omega\in\C$ with $|\omega|=1$,
\[
 g(p+r e^{i\theta})=b+\omega A_\epsilon r e^{2i\theta}
 \qquad(0<r\le r_0).
\]
If $\epsilon=0$, this formula holds on the whole plane.
\end{lemma}

\begin{proof}
\emph{The square root.}
The bounds on $X$ and $J^{-1}$ imply that $g$ is quasiregular.
Let $\chi$ be a quasiconformal homeomorphism of the plane solving
the Beltrami equation with coefficient $\bar\partial g/\partial g$.
By the Sto\"ilow factorization theorem~\cite[Theorem~5.5.1]{AIM},
$g\circ\chi^{-1}$ is entire. It is proper, hence a polynomial, of
degree two since $\chi$ preserves orientation. Completing the square
gives an orientation preserving quasiconformal homeomorphism $\phi$
of $\C$ such that
\[
 g=b+\phi^2,\qquad p=\phi^{-1}(0).
\]
This proves uniqueness of the branch point. Write $\Omega_r=\phi(B_r(p))$.
By the area formula for quasiconformal maps and $|\phi|^2=|g-b|$,
\begin{equation}\label{area}
 F(r):=\frac{|\Omega_r|}{\pi r}
 =\frac{1}{\pi r}\int_{B_r(p)}J_\phi\dx
 \le\frac{\sup_{B_r(p)}|g-b|}{r}\le \Lip(g).
\end{equation}
The function $F$ is locally absolutely continuous on $(0,\infty)$.

\emph{The circle identities.}
Put $z(\theta)=r^{-1/2}\phi(p+r e^{i\theta})$ and let
$\mean{\cdot}$ denote angular average. For almost every $r$, $z$
is a positively oriented $\mathrm W^{1,2}$ Jordan curve of winding
number one about zero. We work at such radii where also polar
differentiation and the Sobolev chain rule hold. Write $z'=dz/d\theta$,
$F'=dF/dr$ and evaluate $g,Dg$ at $p+r e^{i\theta}$. Put
$\tau=i e^{i\theta}$, $v=Dg\,\tau$, $J=J_g$ and
\[
 L=v\cdot i\frac{g-b}{|g-b|}.
\]
Here the dot denotes the real Euclidean inner product. Since
$|z|^2=|g-b|/r$, $J=4|\phi|^2J_\phi$ and $2zz'=v$, we have
\[
 F+rF'=\mean{\frac{J}{2|z|^2}},\qquad
 U:=\mean{|z'|^2}=\mean{\frac{|v|^2}{4|z|^2}},\qquad
 1=\mean{\operatorname{Im}(z'/z)}=\mean{\frac{L}{2|z|^2}} .
\]
Green's formula and the periodic Wirtinger inequality give
\[
 F=\mean{\operatorname{Im}(\overline{z-\mean z}\,z')}
 \le\mean{|z-\mean z|^2}^{1/2} U^{1/2}\le U .
\]

\emph{An identity with nonnegative terms.}
Assume first $\epsilon>0$. Put
$H=J-mX^2-\kappa AX=X(Y-mX-\kappa A)$, with $X,Y$
evaluated at $Dg$. The preceding identities give
\begin{equation}\label{surplus}
 rF'+\kappa(F-A)=2m(U-F)+
 \mean{\frac{H+m(X^2-|v|^2)+\kappa A(X-L)}{2|z|^2}} .
\end{equation}
Every term on the right is nonnegative by \eqref{supportline}
and $L\le|v|\le X$. In particular
\begin{equation}\label{monotone}
 r\longmapsto r^\kappa(F(r)-A)\quad\text{is nondecreasing}.
\end{equation}
Its limit at zero is zero by \eqref{area}, since $\kappa>0$.
This proves $F\ge A$ at every radius, hence \eqref{expansion}.
The cone $A r e^{2i\theta}$ attains equality. The winding term
gives the constant $A$ in \eqref{surplus}. The two differences
$U-F$ and $X^2-|v|^2$ will control translations in the next section.

\emph{Equality.}
Equality in \eqref{expansion} at $r_0$ implies $F(r_0)=A$ by
\eqref{area}. This last condition alone gives $F=A$ up to $r_0$
by \eqref{monotone}. On almost every inner
circle $H=0$ and $L=X$, so $X=2A$, $Y=A$, and
$v=2A i(g-b)/|g-b|$. Hence $|g-b|$ is constant along each such circle.
The winding identity then gives $|g-b|=Ar$. Substituting in the
formula for $v$ gives $\partial_\theta(g-b)=2i(g-b)$. Thus
$g(p+r e^{i\theta})=b+r A\omega(r)e^{2i\theta}$.
Continuity extends this representation to all inner circles,
with $\omega$ locally Lipschitz for $r>0$. Since $\tau$ is a
maximizing right singular direction, the radial and tangential
columns of $Dg$ are orthogonal. This forces $\omega'=0$ almost
everywhere, proving the equality assertion.

\emph{The exact constraint.}
If $Dg\in K$ almost everywhere, the bound $F\ge A_\epsilon$ holds
for every small $\epsilon>0$. Hence $F\ge1$. On the other hand,
\begin{equation}\label{moment}
 2\pi r^2\ge\int_{B_r(p)}J_g\dx
 =4\int_{\Omega_r}|w|^2\dd w
 \ge \frac2\pi|\Omega_r|^2=2\pi r^2 F(r)^2 .
\end{equation}
The last inequality follows by replacing $\Omega_r$ by the centered
disk of the same area, which minimizes the second moment.
Hence $F=1$ and equality holds throughout. The Jordan domain
$\Omega_r$ is the disk of radius $\sqrt r$ centered at zero,
since equality in the moment bound gives agreement up to a null
set and every boundary point of a Jordan domain is approached
from both open sides. Thus $|g-b|=r$ on each circle. As $X\le2$,
the winding identity forces $L=|v|=X=2$ almost everywhere.
The same orthogonality argument proves the asserted global formula.
\end{proof}

The growth estimate and the characterization of equality are local.
For a Lipschitz map with $Dg\in K_\epsilon$ almost everywhere they hold
on every disk centered at $p$ on which $g-g(p)$ has a quasiconformal
square root mapping the disk homeomorphically onto its image. Such
a disk exists at every branch point of local index two. In local Sto\"ilow coordinates the holomorphic
factor, after subtraction of $g(p)$, is $\zeta^2 h(\zeta)$ with $h(0)\ne0$.
Then $\zeta\sqrt{h(\zeta)}$ is conformal on a neighborhood of zero.

\section{The exact cost for a family of maps of degree two}\label{sec:example}

Fix $q>1$ and write $\beta=(q-1)/q$. For $r\ge1$ put
\[
 s(r)=\big(8^{q-1}+(q-1)\log r\big)^{-1/(q-1)},\qquad
 a(r)=1-s(r).
\]
On $0\le r\le1$ set $a(r)=7/8$. The map
\begin{equation}\label{model}
 u(re^{i\theta})=r a(r)e^{2i\theta}
\end{equation}
is Lipschitz and proper of degree two. For $r>1$ we have
$r a'(r)=s(r)^q$. In the positively oriented polar frame the two
columns of $Du$ point along $e^{2i\theta}$ and $i e^{2i\theta}$, with
lengths $Y=a+s^q$ and $X=2a$, respectively. In particular
$Y\le1$, $X-Y\ge3/4$, $1\le J_u=2aY\le2$, and
\[
 2-J_u\le 4s,\qquad
 2J_u-\opn{Du}^2=4as^q\ge4^{-q}|2-J_u|^q .
\]
Thus $Du\in K(q)$ outside the unit disk. Inside the disk the two
lengths are $7/8$ and $7/4$, so $\opn{Du}^2=2J_u$ and $J_u<2$.
The distance from $K(q)$ is a positive constant there by rotational
invariance. In particular $0<\int_{\R^2}d_{K(q)}^2(Du)\dx<\infty$.

\begin{thm}\label{modelcost}
Let $K=K(q)$, $u$ be given by \eqref{model} and $A=A_\epsilon$ be
as in Lemma~\ref{branch}. For all sufficiently small $\epsilon>0$
let $R>1$ be determined by $a(R)=A$. Then
\begin{equation}\label{sharp}
 \boxed{\quad \cost_K(u,\epsilon)=\pi R^2,\qquad
 \log R=\frac{(1-A)^{1-q}-8^{q-1}}{q-1} .\quad}
\end{equation}
The unique optimal replacement is $u$ for $r\ge R$ and
$A r e^{2i\theta}$ for $r<R$. In particular
\begin{equation}\label{limit}
 \lim_{\epsilon\downarrow0}\epsilon^\beta\log\cost_K(u,\epsilon)
 =\frac{2}{q-1}(2\sqrt5)^{-\beta}.
\end{equation}

Let $v\colon\R^2\to\R^2$ be Lipschitz with $Dv\in K_\epsilon$
almost everywhere and put $E=\{v\ne u\}$. If $|E|<\infty$ then
$v$ has a unique branch point $p_v$. For some $c=c(q)>0$ we have
\begin{equation}\label{stabilityarea}
 \frac{|E|-\pi R^2}{R^2}\ge
 c\left(\frac{|E\setminus B_R|}{R^2}\right)^2+
 c\frac{|p_v|^2+|v(p_v)|^2}{(1-A)^q R^2}
 \qquad\text{if } |E|\le2\pi R^2 .
\end{equation}
\end{thm}

The cone of least amplitude agrees with the datum on $\partial B_R$.
Could we reduce the cost by retaining some of the values inside this
disk? The difficulty is that both the branch point and its image may
move. In \eqref{surplus} the tangential derivative controls the
displacement of the branch point and the deficit $U-F$ that of its
image. This leaves the term involving $H$ to compare the areas.

\begin{proof}
\emph{The upper bound and normalization.}
The proposed replacement is continuous across $\partial B_R$.
Inside, its singular values are $2A,A$ with positive determinant,
so its derivative belongs to $K_\epsilon$ by rotational invariance.
It changes $u$ on $B_R$ except at the origin. This proves the upper
bound. Now take any competitor $v$ with $|E|<\infty$ and rescale
both variables and values by $R$, writing
\[
 w(x)=R^{-1}u(Rx),\quad g(x)=R^{-1}v(Rx),\quad
 \mathcal D=\{g\ne w\},\quad M=|\mathcal D| .
\]
Denote the agreement set by $\mathcal A=\R^2\setminus\mathcal D$
and put $M_o=|\mathcal D\setminus B_1|$. For $r=|x|$ set
$a_R(r)=a(Rr)$ and, for $r\ge R^{-1}$, $\sigma(r)=s(Rr)$.
In particular $\sigma(1)=\eta=1-A$. The set
$\mathcal A\cap B_{1/R}$ is null for small $\epsilon$, since
$Dg=Dw$ almost everywhere on $\mathcal A$ and $Dw$ has a fixed
positive distance from $K$ on $B_{1/R}$.

\emph{A preliminary bound for the displacement.}
The Lipschitz constants of $g$ and $w$ are bounded uniformly.
If $|g-w|>h$ at a point then $g\ne w$ on a disk of radius $ch$
about that point. Consequently $D:=\|g-w\|_\infty\le C\sqrt M$.
Since $|w(x)|\ge7|x|/8$, the straight homotopy from $w$ to $g$
is proper. Hence $g$ is proper of degree two, and
Lemma~\ref{branch} gives its unique branch point $p$ and branch
value $b=g(p)$. In the original variables $p_v=Rp$ and $v(p_v)=Rb$. We claim
\begin{equation}\label{location}
 \Delta:=|p|+|b|\le C D\le C\sqrt M .
\end{equation}
If $p\ne0$, $w$ is injective and orientation preserving on
$B_{|p|/4}(p)$. Its radial modulus has derivative at least $7/8$
almost everywhere, and angular differences there have modulus less
than $\pi/2$. Expanding squared distances and using
$|e^{2i\theta}-1|\ge|e^{i\theta}-1|$ on this range gives
$|w(x)-w(p)|\ge c|x-p|$ on the closed disk. If $|p|>C D$ for $C$ large enough, the boundary curves $w-w(p)$
and $g-g(p)$ would be homotopic in $\C\setminus\{0\}$, since they
differ by at most $2D$. Their winding numbers, however, are one and
two, respectively, the latter by the square root factorization.
This proves the bound
for $p$, and $|b|\le D+|w(p)|$ proves \eqref{location}.

\emph{Integration of the circle identity.}
For the lower bound and \eqref{stabilityarea} it suffices henceforth
to take $M\le2\pi$, so $\Delta\le C$. We shall compare circles
about $p$ with circles about zero. Write $t=|x-p|$, keeping $r=|x|$,
and put $v_{\rm tan}=Dg\,i(x-p)/t$. With $U,F,z$ as in the proof
of Lemma~\ref{branch} set
\[
 Q(t)=2m(U-F)+m\mean{\frac{X^2-|v_{\rm tan}|^2}{2|z|^2}}\ge0 .
\]
On $\mathcal A$ we have almost everywhere
\[
 X=2a_R,\qquad Y=a_R+\sigma^q,\qquad
 H=2a_R d(r),\qquad d(r)=\sigma^q+\kappa(a_R-A).
\]
Use the nonnegative weights
\begin{equation}\label{weights}
 W=\frac{a_R d(r)|x-p|^{\kappa-1}}{|w-b|}\quad(x\in\mathcal A),
 \qquad W_0=d(r)r^{\kappa-2}\quad(r\ge1).
\end{equation}
Here $d(r)\ge0$ on $\mathcal A$ almost everywhere by \eqref{supportline},
and $g^{-1}(b)=\{p\}$ by the factorization. On the null set
$\mathcal A\cap(B_{1/R}\cup\{p\})$ we put $W=0$.
Multiplying \eqref{surplus} by $2\pi t^{\kappa-1}$, retaining $Q$
on all circles and $H$ on the agreement set, gives
\[
 2\pi T^\kappa(F(T)-A)\ge\int_{\mathcal A\cap B_T(p)}W\dx
 +2\pi\int_0^T t^{\kappa-1}Q(t)\dt .
\]
Indeed $|z|^2=|g-b|/t$, and the lower endpoint vanishes by
\eqref{area}. In particular $W$ is locally integrable on $\mathcal A$.
For comparison, $r a_R'=\sigma^q$ for $r>1$ and $a_R(1)=A$.
Integrating $(r^\kappa(a_R-A))'=r^{\kappa-1}d(r)$ gives
\[
 2\pi T^\kappa(a_R(T)-A)=\int_{B_T\setminus B_1}W_0\dx
 \qquad(T>1).
\]
On $\partial B_T(p)$ we have $|g-b|=T a_R(T)+O(1)$ by
\eqref{location} and the Lipschitz bound on the radial modulus of $w$.
Since $|\phi|^2=|g-b|$ and $\phi(B_T(p))$ contains zero, this domain
lies between the two centered disks of squared radii $T a_R(T)\pm C$
for large $T$. Thus $F(T)-a_R(T)=O(T^{-1})$.
Also the change from $B_T(p)$ to $B_T$ in the first integral costs
$O(T^{\kappa-1})$, since the symmetric difference has area $O(T)$
and $W=O(T^{\kappa-2})$ there on $\mathcal A$.

The two spatial integrals may diverge separately. On
$\mathcal A\setminus B_1$, writing $x=r e^{i\theta}$, we have
\[
 \frac{W}{W_0}=|e^{i\theta}-p/r|^{\kappa-1}
       |e^{2i\theta}-b/(r a_R)|^{-1}.
\]
Hence $W-W_0=O(r^{\kappa-3})$ at infinity, which is integrable since
$\kappa<1$. Moreover $W_0$ is bounded on $\mathcal D\setminus B_1$,
a set of finite measure. Subtracting before letting $T\to\infty$
and retaining $Q$ only on a fixed interval $[T_0,2T_0]$ gives
\begin{equation}\label{compareweighted}
 \int_{\mathcal A\cap B_1}W\dx
 +\int_{\mathcal A\setminus B_1}(W-W_0)\dx
 +2\pi\int_{T_0}^{2T_0}t^{\kappa-1}Q(t)\dt
 \le\int_{\mathcal D\setminus B_1}W_0\dx .
\end{equation}

\emph{The angular terms control both displacements.}
For a sufficiently large fixed $T_0$, we claim
\begin{equation}\label{angular}
 \int_{T_0}^{2T_0} t^{\kappa-1} Q(t)\dt\ge c\Delta^2 .
\end{equation}
Take $T_0$ larger than twice the bound for $\Delta$ in \eqref{location}
and at least $5$. For $t\in[T_0,2T_0]$ put
$S_t=\{\theta:p+t e^{i\theta}\in\mathcal A\}$. The radii for which
$S_t$ has normalized measure less than $9/10$ have total length
at most $10/T_0$ since $M\le2\pi$. This leaves a set of radii of
length at least $T_0/2$. Fix such a radius for which the circle
identities hold and $Dg=Dw$ almost everywhere on $S=S_t$.
For almost every $\theta\in S$, with $x=p+t e^{i\theta}$,
\[
 X^2-|v_{\rm tan}|^2
 =(X^2-Y^2)\frac{(p\cdot i e^{i\theta})^2}{|x|^2}.
\]
This follows by resolving the tangent into the polar frame about
zero. Since $X-Y\ge3/4$, $|z|^2\le\Lip(g)$ and $m$ stays bounded
away from zero, $Q(t)\ge c|p|^2/t^2$. Indeed the full average of the
squared projection is $|p|^2/2$, and the deleted part costs at most
$|p|^2/10$.

To detect $b$, write $z=\sum_{k\in\mathbb Z}z_k e^{ik\theta}$.
By the circle identities,
\[
 U-F=\sum_k k(k-1)|z_k|^2
 \ge 2\mean{|z-z_0-z_1 e^{i\theta}|^2}.
\]
On $S$, Lipschitz continuity of $w$ gives
\[
 z^2=\frac{w(p+t e^{i\theta})-b}{t}
 =a_R(t)e^{2i\theta}-b/t+O(|p|/t).
\]
As $z,z_0,z_1$ are uniformly bounded, the polynomial
\[
 (z_0^2+b/t)+2z_0z_1 e^{i\theta}+
 (z_1^2-a_R(t))e^{2i\theta}
\]
has integral of its squared modulus over $S$, with respect to $\mathrm d\theta/(2\pi)$, at most $C Q(t)$. This integral is at least $7/10$ of the
sum of the squared moduli of its coefficients, since the squared modulus
is at most three times that sum. Writing $a_*=a_R(t)\ge7/8$,
we obtain $|b|^2/t^2\le C Q(t)$ from
\[
 a_* b/t=a_*(z_0^2+b/t)+z_0^2(z_1^2-a_*)-(z_0z_1)^2 .
\]
Thus $Q(t)\ge c\Delta^2/t^2$ for almost every such radius. Integration proves
\eqref{angular}, with a constant depending on the fixed $T_0$.

\emph{The radial term inside the unit disk.}
Write $w_*=\eta^q=d(1)$. For $1/R\le r\le1$ we have
$\sigma\ge\eta$ and
\[
 d(r)=\sigma^q-\kappa(\sigma-\eta)\ge\eta^q,
\]
by convexity and $\kappa\le q\eta^{q-1}$ for small $\epsilon$.
As $a_R\ge7/8$, \eqref{weights} implies
$W\ge w_*(r+C\Delta)^{\kappa-2}$ on the inner agreement set.
Any loss below $w_*$ occurs only when $r>1-C\Delta$ and is at most
$Cw_*\Delta$ pointwise. It follows that
\begin{equation}\label{inside}
 \int_{\mathcal A\cap B_1}W\dx
 \ge w_*\big(|\mathcal A\cap B_1|-C\Delta^2\big).
\end{equation}

\emph{The radial term outside the unit disk.}
For $r\ge1$, $\sigma\le\eta$, so $d\ge\sigma^q$ and
\[
 r d'(r)=(\kappa-q\sigma^{q-1})\sigma^q\le\kappa d(r).
\]
Thus $r W_0'/W_0\le 2\kappa-2\le-1$ for small $\epsilon$, and
$W_0(r)\le w_*/r$. In particular, by filling the annulus nearest
to the unit circle first,
\begin{equation}\label{annular}
 \int_{\mathcal D\setminus B_1} W_0\dx
 \le 2\pi w_*\big(\sqrt{1+M_o/\pi}-1\big)
 \le w_*(M_o-c M_o^2),
\end{equation}
where we used $M_o\le2\pi$.

It is important to estimate the integral of $W-W_0$ to second
order in the displacements. On the exterior agreement set the
formula for $W/W_0$ gives
\[
 \frac{W-W_0}{W_0}
 \ge \underbrace{(1-\kappa)\frac{p\cdot e^{i\theta}}r+
       \frac{b\cdot e^{2i\theta}}{r a_R}}_{\ell(r,\theta)}
       -C\frac{\Delta^2}{r^2}.
\]
For small $\Delta/r$ this is Taylor's inequality with uniform
remainder. For larger $\Delta/r$ the right-hand side is at most $-1$
after increasing $C$, so the bound remains valid. The angular
average of $\ell$ on each full circle is zero. Since
$\ell W_0=O(r^{\kappa-3})$ at infinity, we obtain
\[
 \int_{\mathcal A\setminus B_1}\ell W_0\dx
 =-\int_{\mathcal D\setminus B_1}\ell W_0\dx
 \ge-Cw_*\Delta M_o .
\]
Also $\int_{r>1}W_0 r^{-2}\dx\le C w_*$. By \eqref{annular} and
Young's inequality,
\begin{equation}\label{outer}
 \int_{\mathcal A\setminus B_1}(W-W_0)\dx
 -\int_{\mathcal D\setminus B_1}W_0\dx
 \ge w_*\big(-M_o+c M_o^2-C\Delta^2\big).
\end{equation}

\emph{Conclusion and uniqueness.}
Since $|\mathcal A\cap B_1|-M_o=\pi-M$, we infer from
\eqref{compareweighted}, \eqref{angular}, \eqref{inside} and
\eqref{outer} that
\[
 0\ge w_*\big(\pi-M+c M_o^2-C\Delta^2\big)+c\Delta^2 .
\]
Since $w_*=\eta^q\to0$, for small $\epsilon$ we obtain
$M-\pi\ge c M_o^2+c\Delta^2/\eta^q$. Scaling back gives
\eqref{stabilityarea}. In particular the proposed map is optimal.

If $M=\pi$, then $p=b=0$ and $M_o=0$. By continuity $g=w$ on and
outside the unit circle. Hence $|g|=A$ on that circle and
$\phi(B_1)$ is the centered disk of radius $\sqrt A$. Thus $F(1)=A$.
The equality argument in Lemma~\ref{branch} forces the inner cone,
and the trace fixes its rotation. This proves uniqueness.
Finally \eqref{limit} follows from \eqref{sharp} and
$\eta\sim(2\sqrt5\,\epsilon)^{1/q}$.
\end{proof}

\begin{proof}[Proof of Theorem~\ref{main}\,(ii)]
A positive infimum for the unit disk would imply \eqref{assumption}
on every disk, by translation and dilation, with
$\tau(\delta)=\min(c_0,1)\delta^p$. The first part of
Proposition~\ref{iteration}, applied to \eqref{model}, would then
contradict \eqref{sharp}. This proves the assertion.
\end{proof}

\begin{cor}\label{ellsharp}
For every $1<\ell<\infty$, Theorem~\ref{main}\,(ii) holds with $E_{s,\ell}$ and $\Gamma_\ell$ in place of $E_s$ and $\Gamma$, for every polynomial threshold $c_0\delta^p$, $p>0$.
\end{cor}
\begin{proof}
The defect of the map in \eqref{model} is bounded and vanishes outside $B_1$, so it belongs to $\mathrm L^\ell$. Put $p'=\max(p,\ell)$. A positive lower bound for the quotient would hold also with threshold $\min(c_0,1)\delta^{p'}$ for $\delta\le1$. The extension of Proposition~\ref{iteration} to other powers would give \eqref{poly} with $p'$ in place of $p$. This contradicts \eqref{sharp} since the minimum area is independent of the power of the distance.
\end{proof}

\begin{cor}\label{stronger}
For $K(q)$, even the threshold $\tau(\delta)=\exp(-L\delta^{-b})$
with $L>0$, $b>0$ cannot give \eqref{assumption} if
\begin{equation}\label{range}
 \alpha+\frac{2q-1}{q-1}\,b<1 .
\end{equation}
\end{cor}
\begin{proof}
Condition \eqref{range} implies $\alpha+b<1$ and
$b/(1-\alpha-b)<(q-1)/q$. Compare \eqref{stretched} with \eqref{sharp}.
\end{proof}

For the quadratic condition $q=2$, \eqref{range} reads
$\alpha+3b<1$. In particular a fixed fractional improvement fails
for $0<b<1/3$. The borderline is not decided by this argument.

\section{Failure at the initial target}\label{sec:initial}

The proof of Theorem~\ref{main}\,(ii) uses a comparison uniform over
successive neighborhoods of $K(q)$. Does the comparison hold at
$s=0$ alone? We give a single compact polyconvex set for which it
fails, using two extra components of the maps to distinguish a
sequence of planar constraints.

\begin{thm}\label{initial}
There exists a compact polyconvex set $\mathcal K\subset\R^{4\times2}$
such that for every $p\ge2$ and $c_0>0$ the supremum of
$m_\delta(u;B)/E_0(u;B)$ subject to \eqref{stop} with $s=0$ is one,
even with $B=B_1\subset\R^2$ and $\delta$ restricted to any interval
$(0,\delta_0)$ with $\delta_0>0$. Here the energies refer to $\mathcal K$.
\end{thm}

\subsection{Two preliminary estimates}
We first record a Lipschitz truncation estimate which allows us
to keep the extra energy arbitrarily small. Suppose that $F\in \mathrm W^{1,2}_{\loc}(\R^2,\R^m)$ satisfies
$|DF|\le L+h$ with $L>0$, $h\ge0$ and $h\in \mathrm L^2(\R^2)$. Given
$0<\eta<1$, there exist $\lambda\in[L,C_\eta L]$ and a map $\widetilde F$
such that
\begin{equation}\label{cut}
 \Lip(\widetilde F)\le C\lambda,\qquad
 \lambda^2|\{\widetilde F\ne F\}|\le\eta\|h\|_2^2.
\end{equation}
If $F$ is the zero extension of a $\mathrm W^{1,2}_0(B_1)$ map, we can
require $\widetilde F=0$ outside $B_1$.

Indeed, the $\mathrm L^2$ maximal inequality and integration in $d\lambda/\lambda$
show that some $\lambda$ in the stated interval satisfies
$\lambda^2|\{\mathcal M h>\lambda\}|\le\eta\|h\|_2^2$ provided
$\log C_\eta$ is large enough. On the Lebesgue points with
$\mathcal M h\le\lambda$, the map $F$ is $C\lambda$-Lipschitz by
Poincar\'e's inequality applied on dyadic families of concentric balls
about the two points and a common ball of comparable radius.
In the zero extension case, at each such interior point $x$ we also have
$|F(x)|\le C\lambda\dist(x,\partial B_1)$. For this estimate start the
dyadic comparison on the ball of twice that distance, where a fixed
fraction of the ball is outside $B_1$. Thus we can prescribe zero
on the whole exterior. Lipschitz extension proves \eqref{cut}.

We shall need polyconvex enlargements of $K(2)$. For $t\ge0$
sufficiently small put
\[
 L_t=\{A\in\R^{2\times2}:1-t\le J\le2+t,\quad
      \opn A^2+|2-J|^2/16\le 2J+t,\quad J=\det A\}.
\]
These are uniformly bounded compact polyconvex sets, $L_0=K(2)$,
and, for $t+\delta$ sufficiently small, $(L_t)_\delta\subset L_{t+C_*\delta}$ for a fixed $C_*\ge1$
by Lipschitz continuity of the defining functions on bounded sets.
We also have $L_t\subset (K(2))_{Ct}$ for small $t$. To see this,
take the ordered singular values $X\ge Y$ of a matrix in $L_t$.
Project $J=XY$ onto $[1,2]$ to obtain $j$, and project $X$ onto
\[
 [\sqrt j,\sqrt{2j-(2-j)^2/16}]
\]
to obtain $X'$. Both changes are $O(t)$ by the defining inequalities
and the positive lower bound on $J$. Then $Y'=j/X'$ differs from
$Y$ by $O(t)$ as well. Keeping the same singular frames gives a
matrix in $K(2)$, proving the inclusion.

Write $E_L,m_L$ for the integral and infimum in \eqref{energy}
with target $L$ and no enlargement. The following lemma gives
Lipschitz maps for which very little energy can be saved at the
next enlargement. The lower bound on $E$ will be useful when the
constraints are combined.

\begin{lemma}\label{witness}
For each $p\ge2$ and $0<\gamma<1/2$ there exists $M<\infty$ such
that for arbitrarily small $t+\delta$, $t\ge0$, $\delta>0$, some
$M$-Lipschitz map $u$ on $B=B_1$ satisfies, with $E=E_{L_t}(u;B)$,
\begin{equation}\label{witnesses}
 \tfrac14\delta^p |B|\le E\le\delta^p |B|,\qquad
 E_{L_t}(u;\tfrac12 B)\ge E/4,\qquad
 m_{(L_t)_\delta}(u;B)>(1-\gamma)E .
\end{equation}
\end{lemma}
\begin{proof}
Suppose the assertion fails for some $p,\gamma$. Then for each $M$
and all $t+\delta$ sufficiently small in terms of $M$, every
$M$-Lipschitz map satisfying the first two conditions in \eqref{witnesses}
satisfies $m_{(L_t)_\delta}(u;B)\le(1-\gamma)E$. Rescaling gives the
same implication on every disk. In the proof of Proposition~\ref{iteration}
with $\tau(\delta)=\delta^p$, each selected disk $B$ has energy at
most $\delta^p|B|$ and the energy on $\tfrac12 B$ is exactly
$\delta^p|B|/4$. Thus both conditions hold.
One step starting from an $M$-Lipschitz map on the plane
with energy $H<\infty$ at $L_t$ gives a map $v$ satisfying
\[
 \int_{\R^2}d_{L_{t+C_*\delta}}^2(Dv)\dx\le (1-c\gamma)H .
\]
Here we used $(L_t)_\delta\subset L_{t+C_*\delta}$. The change set
has measure at most $CH/\delta^p$.

Apply \eqref{cut} to $v$ with $L$ a fixed bound, at least one, on
the target matrices and $h=d_{L_{t+C_*\delta}}(Dv)$. On the additional
change set the squared distance of the new derivative is at most
$C\lambda^2$, and elsewhere the derivative is unchanged almost
everywhere. Thus the extra energy is at most $C\eta H$. Take
$\eta$ small in terms of $\gamma$, then fix $M$ larger than both
$C C_\eta L$ and the Lipschitz constant of \eqref{model} for $q=2$.
Only now choose the upper bound on $t+\delta$. Each step retains
the Lipschitz bound $M$, decreases the energy by a fixed fraction
and changes a set of measure at most $CH/\delta^p$.

Start with $t=0$ and the map \eqref{model} for $q=2$. At each step
increase $t$ by $C_*\delta$, choosing the increments $\delta$ as in
Proposition~\ref{iteration}\,(i) with $\alpha=0$ and total sum at
most $\epsilon/C_*$. The total area changed is $O(\epsilon^{-p})$.
The maps and their gradients stabilize almost everywhere by
summability of the areas and locality of weak derivatives. The
common Lipschitz bound gives local uniform convergence. Dominated
convergence on compact sets identifies the stabilized field with
the derivative of the limit. Since $L_t\subset L_\epsilon$ throughout,
the energy decay puts this derivative in $L_\epsilon$ almost
everywhere. But $L_\epsilon\subset(K(2))_{C\epsilon}$. For the map
$u$ in \eqref{model} we would thus have
$\cost_{K(2)}(u,C\epsilon)\le C\epsilon^{-p}$, contrary to
Theorem~\ref{modelcost}.
\end{proof}

\subsection{Combining the planar constraints}
For $j\ge3$ let $p_j=j$, $\gamma_j=1/j$ and take $M_j\ge1$ as in
Lemma~\ref{witness}. Put $a_j=2^{-j}$. We shall choose $0<r_j\le a_j$
sufficiently small in terms of $j,M_j$, then take $t_j,\delta_j,u_j$
as in the lemma with $t_j+\delta_j<r_j$. Define
\begin{equation}\label{combined}
 \mathcal K=\{0\}\cup\bigcup_{j\ge3}
 \left\{\begin{pmatrix}r_j A\\ a_j I\end{pmatrix}: A\in L_{t_j}\right\}.
\end{equation}
The set is compact. It is also polyconvex. Indeed, consider any
convex combination of its elements whose two-row minors average
to the corresponding minors of the barycenter. The determinant of
the bottom block gives $\sum\lambda_k a_k^2=(\sum\lambda_k a_k)^2$,
where zero is assigned the parameter zero. Thus the parameters
coincide on the support. Polyconvexity of that component proves
membership of the barycenter, as required by the convex hull
characterization in the space of matrices and minors.

\begin{proof}[Proof of Theorem~\ref{initial}]
Write $B=B_1$, $E_j=E_{L_{t_j}}(u_j;B)$, and set
\[
 U_j(x)=(r_j u_j(x),a_j x),\qquad \epsilon_j=r_j\delta_j,\qquad
 D_j=\frac{a_j}{2r_j}.
\]
Every other bottom block is at distance at least $r_jD_j$ from
$a_j I$. Taking $D_j>C(M_j+1)$ ensures that the closest component
to $DU_j$ is the $j$th one everywhere the derivative exists. Hence
$E_0(U_j;B)=r_j^2 E_j$ and the half-ball condition is inherited.
We shall show
\begin{equation}\label{biggain}
 m_{\epsilon_j}(U_j;B)\ge (1-C/j)r_j^2 E_j .
\end{equation}

The difficulty is that a competitor can use any of the components
of $\mathcal K$. Consider a competitor $(r_j f,a_j x+r_j w)$ with
$f-u_j,w\in\mathrm W^{1,2}_0(B,\R^2)$ whose energy at
$\mathcal K_{\epsilon_j}$ is at most $r_j^2 E_j$. Choose measurably
a nearest matrix in $\mathcal K$ to its gradient. Write the two
blocks of this matrix as $r_k A$ and $a_k I$, where $k=k(x)$ and
$A=A(x)\in L_{t_k}$. For the zero matrix use instead $k=0$,
$a_0=r_0=0$ and $A=0$. Put
\[
 d=(a_k-a_j)/r_j,\qquad P=(r_k/r_j)A,\qquad
 h=\left(\sqrt{|Df-P|^2+|Dw-dI|^2}-\delta_j\right)_+ .
\]
By \eqref{neigh} the energy of the competitor is
$r_j^2\int_B h^2\dx$, so $\int_B h^2\dx\le E_j$. On $V=\{k\ne j\}$
we have $|d|\ge D_j$. We claim the uniform bound
\begin{equation}\label{wrong}
 \int_V |d|^2\dx\le C E_j,\qquad |V|\le C D_j^{-2} E_j .
\end{equation}

To prove it, extend $w$ by zero and identify its two components with
a complex function. Since the anticonformal part of $dI$ vanishes, $|\bar\partial w|
\le C(h+\delta_j)$ on $B$. Split $\bar\partial w$ into a term
bounded by $Ch$ and one bounded by $C\delta_j$, both supported on $B$.
As in Section~\ref{sec:beltrami}, $\partial w$ is the Beurling
transform of $\bar\partial w$. Its $\mathrm L^2$ and $\mathrm L^{p_j}$ bounds
\cite{AIM} give a splitting $Dw=X+Y$ with
\[
 \int_{\R^2}|X|^2\dx\le C E_j,\qquad
 \int_{\R^2}|Y|^{p_j}\dx\le C_j\delta_j^{p_j}.
\]
On $V$, $|d|\le C(|X|+h+|Y|+\delta_j)$.
For $D_j$ sufficiently large the last constant term is absorbed.
On the subset where $|Y|\ge cD_j$ use its $p_j$-moment, and on the
remainder absorb $C|Y|$ into $|d|$ by choosing $c$ small. Thus
\[
 \int_V |d|^2\dx\le C E_j+C_j D_j^{2-p_j}\delta_j^{p_j}.
\]
Choose $D_j$ so large that $C_jD_j^{2-p_j}\le1$.
The lower bound in \eqref{witnesses} proves \eqref{wrong}.

On $B\setminus V$ the field $P$ is uniformly bounded, and on $V$
we have $|P|\le C |d|$ since $r_k\le a_k$ and the $a_k$ are dyadic.
Extending $h$ and $d$ by zero, we see that the zero extension of $f-u_j$ satisfies
\[
 |D(f-u_j)|\le C(1+M_j)+h+C|d|\boldsymbol1_V
\]
with the last two terms having squared $\mathrm L^2$ norm at most $C E_j$.
Apply \eqref{cut} with $\eta=1/j$ to this extension and add $u_j$
back on $B$. The resulting $f_*$ has the same trace as $u_j$,
$|Df_*|\le C\lambda\le B_j$ and
$\lambda^2|\{f_*\ne f\}|\le C E_j/j$, where $B_j$ depends only on
$j,M_j$ and fixed constants. Off $V$ and the change set,
$d_{(L_{t_j})_{\delta_j}}(Df_*)\le h$ almost everywhere. We conclude
\[
 (1-1/j)E_j
 \le E_{(L_{t_j})_{\delta_j}}(f_*;B)
 \le \int_B h^2\dx+C E_j/j+C(1+B_j)^2D_j^{-2}E_j .
\]
Require also $(1+B_j)^2D_j^{-2}\le1/j$. All lower bounds on $D_j$
are independent of $t_j,\delta_j$ and of the other scales $r_k$.
They can therefore be met before applying Lemma~\ref{witness}. This proves
\eqref{biggain}. Finally, for every fixed $p\ge2$ and $j>2p$,
\[
 \frac{E_0(U_j;B)}{|B|\epsilon_j^p}
 \le r_j^{2-p}\delta_j^{j-p}\le r_j^{j+2-2p}\longrightarrow0 .
\]
The same compact set thus works for every polynomial threshold.
\end{proof}

\section{Consequences for the residuals and for truncation}
\label{sec:end}

\subsection{Concentration in the interior}
We return to the two terms in \eqref{reselect}. What can prevent a
fixed fractional gain when we may change both the map and its
nearest matrices? Theorem~\ref{main}\,(ii) gives examples in which
the normalized residuals converge weakly to zero while retaining
a fixed proportion of their squared mass in the half-ball.

\begin{cor}\label{sequence}
Fix $K=K(q)$, $p\ge2$ and $0\le\alpha<1$. On the unit disk there
exist $s_i\ge0$, $\delta_i>0$ with $s_i+\delta_i\to0$, maps $u_i$
satisfying \eqref{stop} with $c_0=1$, and fields as in \eqref{correct} with the following properties. In the notation of \eqref{gain} we have
\[
 \Gamma_i=o(\delta_i^\alpha E_i),\qquad
 \Div S_i=0,\quad Dz_i=P_i+S_i,\quad
 [Dz_i]_{\BMO(B_{3/4})}\le C .
\]
For every measurable choice $Q_i$ nearest to $Dz_i$ in $K_{s_i}$ or
in $K_{s_i+\delta_i}$,
\begin{equation}\label{stability}
 \|Dz_i-Du_i\|_2^2+\|Q_i-P_i\|_2^2
       =o(\delta_i^\alpha E_i),\qquad
 E_{s_i}(z_i;B_1)=(1+o(1))E_i .
\end{equation}
Moreover $S_i/\sqrt{E_i}\rightharpoonup0$ in $\mathrm L^2$, and, for all
sufficiently large fixed $T$,
\begin{equation}\label{band}
 \liminf_i\frac1{E_i}
 \int_{B_{1/2}\cap\{A\delta_i^{1-\alpha}<|S_i|\le T\}}
 |S_i|^2\dx>0
 \qquad\text{for every fixed }A\ge1 .
\end{equation}
\end{cor}
\begin{proof}
Take $s_0=1/i$ in Theorem~\ref{main}\,(ii) and choose a quotient
less than $1/i$. Proposition~\ref{identity}, Lemma~\ref{unique}
and Lemma~\ref{tails} give the first assertions. The energy of
$z_i$ lies between $E_i-\Gamma_i$ and $E_i$ since it has the same
trace as $u_i$. On $0\le h\le A\delta_i^{1-\alpha}$ we have
$h^2-(h-\delta_i)_+^2\ge A^{-1}\delta_i^\alpha h^2$.
By \eqref{basicgain} the contribution of this range is $o(E_i)$.
Also $\|S_i-R_i\|_2^2\le\Gamma_i$ and the half-ball contains at
least a quarter of the squared mass of $R_i$. Thus the lower limit in
\eqref{band} is at least $1/4-Ce^{-cT}$ by \eqref{tail}. Moreover
\[
 \frac1{\sqrt{E_i}}\int_{\{|S_i|>A\delta_i^{1-\alpha}\}}|S_i|\dx
 \le\frac{\sqrt{E_i}}{A\delta_i^{1-\alpha}}
 \le \frac{C}{A}
\]
by \eqref{stop} and $p\ge2$. On the complementary set use
Cauchy--Schwarz and the preceding $o(E_i)$ estimate. Letting
$i\to\infty$ and then $A\to\infty$ gives convergence of
$S_i/\sqrt{E_i}$ to zero in $\mathrm L^1$. The $\mathrm L^2$ bound
then gives the asserted weak convergence.
\end{proof}

In particular the supremum in \eqref{reselect} is itself
$o(\delta_i^\alpha E_i)$ on these examples. The obstruction persists
when arbitrary changes of the nearest matrices are allowed.
The divergence-free fields $S_i$ are exactly the residuals against
$P_i$. Even with the nearest matrices $Q_i$ the residuals are
asymptotically divergence-free after normalization. Indeed
\[
 \frac{\|\Div(Dz_i-Q_i)\|_{\mathrm H^{-1}}}{\sqrt{E_i}}
 \le\frac{\|P_i-Q_i\|_2}{\sqrt{E_i}}=o(\delta_i^{\alpha/2})
\]
by \eqref{stability}.

\subsection{Small BMO seminorms and quasiconvex relaxation}
For the maps $U_j$ in Theorem~\ref{initial} take $s=0$ and
$\delta=\epsilon_j$ in \eqref{correct} and \eqref{gain}, with target
$\mathcal K$. We draw two further conclusions.
First, $r_jM_j\le C a_j$ and the nearest matrices for $DU_j$ belong
to the $j$th component. Consequently
\[
 \|DU_j\|_\infty+\|P_j\|_\infty\le C a_j\longrightarrow0 .
\]
Also $\|S_j\|_2\le\|DU_j-P_j\|_2\le C a_j$ by orthogonal projection.
After division by $a_j$ the proof of Lemma~\ref{tails} uses only the
uniform bounds on $\|P_j/a_j\|_\infty$ and $\|S_j/a_j\|_2$ in
\eqref{correct}. Scaling back gives
\[
 [Dz_j]_{\BMO(B_{3/4})}+[S_j]_{\BMO(B_{3/4})}\le C a_j
 \longrightarrow0 .
\]
Yet by \eqref{biggain} the relative gain from either term in
\eqref{reselect} tends to zero.

Second, put $f_\epsilon=d_{\mathcal K_\epsilon}^2$ and let
$f_\epsilon^{\qc}$ denote its quasiconvex envelope. Then
\begin{equation}\label{qcbound}
 \frac{\displaystyle\int_B f_{\epsilon_j}^{\qc}(DU_j)\dx}
      {\displaystyle\int_B f_0(DU_j)\dx}
 \longrightarrow1 .
\end{equation}
In fact the integral in the numerator lies between
$m_{\epsilon_j}(U_j;B)$ and the denominator. To see the first
inequality directly, let $Q=(0,1)^2$ and write
\[
 g(A)=\inf_{\varphi\in \mathrm W^{1,2}_0(Q,\R^4)}
 \int_Q f_\epsilon(A+D\varphi)\dx .
\]
The function $\sqrt g$ is $1$-Lipschitz by the triangle inequality
in $\mathrm L^2$. For any $v\in \mathrm W^{1,2}(B,\R^4)$ take disjoint grid squares
compactly contained in $B$ of side length $h$. On each such square let $A$ be the mean of $Dv$. Choose a test map on $Q$ with energy at most $g(A)+h$, rescale it to the square and add it to $v$.
The resulting map $v_h$ has the trace of $v$. With $A_h$ denoting
the piecewise averages, equal to $Dv$ on the uncovered set $V_h$,
the triangle inequality gives
\[
 E_{\mathcal K_\epsilon}(v_h;B)^{1/2}
 \le \left(\int_{B\setminus V_h}(g(A_h)+h)\dx
             +\int_{V_h}f_\epsilon(Dv)\dx\right)^{1/2}
      +\|Dv-A_h\|_2 .
\]
Since $A_h\to Dv$ in $\mathrm L^2$ and $|V_h|\to0$, we obtain
$m_\epsilon(v;B)\le\int_B g(Dv)\dx$. On $Q$, take $v(x)=Ax+\varphi(x)$
with a test map $\varphi$ of zero trace. The left side of the corresponding
inequality is then $g(A)$, so $g$ is quasiconvex. Every
quasiconvex minorant of $f_\epsilon$ is bounded above by $g$,
as we see by testing with smooth perturbations and then using
density and the quadratic growth of $f_\epsilon$. Thus
$g=f_\epsilon^{\qc}$, proving \eqref{qcbound} by \eqref{biggain}.
In particular the small gain persists even when oscillations
are introduced independently at every point.

\subsection{Qualitative truncation and the critical rate}\label{fixedtol}
For a fixed nonempty compact $K\subset\M$ the implication from \eqref{mean} to \eqref{desired} is equivalent to the following estimate. For each $\epsilon>0$ there is $C_\epsilon<\infty$ such that
\begin{equation}\label{fixed-cost}
 \cost_K(u,\epsilon)\le C_\epsilon I_K(u),\qquad
 I_K(u)=\int_{\R^n}d_K(Du)\dx
\end{equation}
for every $u\in\mathrm W^{1,1}_{\loc}(\R^n,\R^N)$ with $I_K(u)<\infty$. Indeed \eqref{fixed-cost} gives \eqref{desired} by a diagonal choice of tolerances and approximate minimizers. For the converse put $u_\rho(x)=\rho u(x/\rho)$. Scaling competitors in both directions gives
\[
 \cost_K(u_\rho,\epsilon)=\rho^n\cost_K(u,\epsilon),\qquad
 I_K(u_\rho)=\rho^n I_K(u).
\]
If \eqref{fixed-cost} fails, take $\epsilon>0$ and maps $w_j$ with finite defect and $\cost_K(w_j,\epsilon)>jI_K(w_j)$. Then $I_K(w_j)>0$ since a map of zero defect has a Lipschitz representative. Taking $\rho_j=(jI_K(w_j))^{-1/n}$ and $u_j(x)=\rho_j w_j(x/\rho_j)$ gives \eqref{mean} with $\cost_K(u_j,\epsilon)>1$, contradicting \eqref{desired}. The stronger estimate with $d_{K_s}$ in place of $d_K$ for some $s>0$ is useful when we modify test maps with affine part close to $K$.

Return to $K=K(q)$ and the map $u$ in \eqref{model}. Write
$\beta=(q-1)/q$. We have $I_K(u_\rho)\to0$ as $\rho\downarrow0$.
By \eqref{sharp}, for $\epsilon_\rho\downarrow0$, one can achieve
$\|d_K(Dv_\rho)\|_\infty\le\epsilon_\rho$ and
$|\{v_\rho\ne u_\rho\}|\to0$ simultaneously if and only if
\[
 \log(1/\rho)-\frac{(1-A_{\epsilon_\rho})^{1-q}}{q-1}\to+\infty .
\]
For instance, take $\epsilon_\rho=(L/\log(1/\rho))^{1/\beta}$, with $L>0$.
By \eqref{limit} both estimates hold for suitable $v_\rho$ if
$L>(2\sqrt5)^{-\beta}/(q-1)$ and are incompatible if
$L<(2\sqrt5)^{-\beta}/(q-1)$.

\smallskip
\noindent\emph{The critical value.}
At $L=(2\sqrt5)^{-\beta}/(q-1)$ the two estimates are compatible
exactly when $q>2$. To check this, return to the supporting line
construction with $h=1-\xi/2$ and $t=2-G(\xi^2)$. We have
\[
 t+\tfrac12(t/4)^q=4h-2h^2,\qquad
 \frac{t}{4h}=1-\frac h2-\frac{h^{q-1}}8+o(h^{q-1}).
\]
Since $f(\xi)-\xi/2=(t/4)^q/(2\xi)$, we have
$\eta=h-md/2=h-h^q/20+o(h^q)$ and
\[
 \frac{2\sqrt5\,\epsilon}{\eta^q}
 =\frac{\sqrt5}2\frac{\sqrt{1+m^2}}{1+m/2}
   \frac1{1-h}\left(\frac{t}{4h}\frac h\eta\right)^q .
\]
The first two factors have product $1+O(h^{2(q-1)})$ since
$\sqrt{1+m^2}/(1+m/2)$ has vanishing derivative at $m=1/2$ and
$m-1/2=O(h^{q-1})$. Substitution gives
\[
 \frac{2\sqrt5\,\epsilon}{\eta^q}
 =1+(1-q/2)\eta-\frac{3q}{40}\eta^{q-1}
       +o(\eta+\eta^{q-1}).
\]
At the critical value of $L$ take $\epsilon=\epsilon_\rho$ and
$\eta=1-A_{\epsilon_\rho}$. Raising the last expansion to the power $-\beta$ gives
\[
 \log(1/\rho)-\frac{\eta^{1-q}}{q-1}
 =\frac{(2\sqrt5\,\epsilon_\rho)^{-\beta}-\eta^{1-q}}{q-1}
 =\left(\frac12-\frac1q\right)\eta^{2-q}+\frac3{40}
     +o(1+\eta^{2-q}).
\]
This tends to $3/40$ for $1<q\le2$ and to $+\infty$ for $q>2$.

For $1<q\le2$ the minimum areas at the critical value therefore converge to $\pi\exp(-3/20-2\cdot8^{q-1}/(q-1))$, by \eqref{sharp}.

Thus for the dilates of \eqref{model} we can achieve \eqref{desired},
provided the tolerance tends to zero sufficiently slowly. Does
\eqref{mean} imply \eqref{desired} for \emph{arbitrary} data with
target $K(q)$?

For a fixed fractional gain, letting $q\to\infty$ in Corollary~\ref{stronger} excludes a common exponent $0<b<1/2$ in $\tau(\delta)=\exp(-L\delta^{-b})$, even with $L$ depending on $q$. Could one take $1/2\le b<1$ for this planar family? This would suffice by Proposition~\ref{iteration}\,(ii) and the passage to the first power of the distance in Section~\ref{summable}. Section~\ref{summable} rules out such an argument for general compact polyconvex sets.

\section{Averaging and local changes of variables in the plane}\label{patches}

We return to $K(q)$ in \eqref{K}. In the notation $J=\det X$, the distortion bound is $\opn X^2\le g(J)$ with
\[
 g(J)=2J-4^{-q}(2-J)^q,\qquad 1\le J\le2 .
\]
In Sections~\ref{sec:conform} and~\ref{sec:convexcomparison} the radius of averaging tends to zero as we approach the set where we retain the map. Could we make this transition in an annulus and use compactness to reduce the estimates there to maps $V$ satisfying $DV\in K(q)$ almost everywhere?

There is an obstruction even for exact solutions with gradients arbitrarily close to the identity. Ordinary convolution may take the gradient a fixed distance from $K(q)$, independently of the choice of kernel. A change of independent variables resolves the difficulty near any one matrix of $K(q)$. We then ask when a single choice of coordinates and averaging region works for an entire compact set.

\subsection{The same tolerance for all kernels}
For a probability density $\rho\in\mathrm C^\infty_c(B_1)$ let
\[
 \mathcal A_s V(x)=\int\rho(z)DV(x+sz)\dd z .
\]
Consider a compact $K\subset\R^{2\times2}$. Fix $\lambda>0$. For a Lipschitz map $V$ on $B_8$ with $DV\in K$ almost everywhere consider
\[
 \{(x,s): x\in B_4,\ 0<s\le h,\ d_K(\mathcal A_s V(x))>\lambda\},
 \qquad 0<h<1.
\]
Can we cover these pairs by countably many sets $B_{r_i}(x_i)\times(0,r_i]$ with $\sum_i r_i\to0$ as $h\downarrow0$, uniformly in $V$? For small $h$ such a covering would allow us to choose a circle centered at zero of radius between one and two missing all the disks. Indeed each disk excludes an interval of radii of length at most $2r_i$. At every point of this circle the averages would stay within distance $\lambda$ of $K$ at all scales up to $h$. The next proposition precludes this approach even if $\rho$ is chosen after $\lambda$.

\begin{prop}\label{kernel}
Fix any neighborhood $U$ of the identity. There are $\lambda,s_0>0$ such that for every $\rho$ as above there is a Lipschitz map $V$, with $V-\mathrm{id}$ periodic in a lattice and $DV\in K(q)\cap U$ almost everywhere, with the following properties. Its gradient law on a period cell is a prelaminate with at most six atoms and barycenter $I$, obtained by finitely many rank-one splittings as in Section~\ref{laminates}. For the maps $V_j(x)=V(jx)/j$ the set of centers in $B_2$ with $d_{K(q)}(\mathcal A_{s_0/j} V_j)>\lambda$ has area bounded below independently of large $j$. The area bound may depend on $\rho$.
\end{prop}
\begin{proof}
Choose small positive $a,b$. Let $f$ be continuous, piecewise affine and of period one with successive slopes $1,0,-1,0$ on the four quarter periods, and let $g_0(t)=\dist(t,\mathbb Z)$. Use
\[
 V^0(x,y)=\big(x+a f(y),\ y+b g_0(x+a f(y))\big).
\]
Its gradients have the form
\[
 X_{\sigma,\tau}=
 \begin{pmatrix}1&a\sigma\\ b\tau&1+ab\sigma\tau\end{pmatrix},
 \qquad \sigma=f'(y),\quad\tau=g_0'(x+af(y)).
\]
Their determinants are one. The norm inequality is strict at $I$, so $a,b$ can be fixed small enough that even all simultaneous rotations $R^{\mathsf T}X_{\sigma,\tau}R$ belong to $K(q)\cap U$. On a period cell $\sigma$ and $\tau$ are independent, by integrating first in $x$, and both have mean zero. Two successive splittings along the line of matrices $X_{\sigma,0}$ give masses $1/4,1/2,1/4$ at $\sigma=-1,0,1$, respectively, with barycenter $I$. Split each mass equally between $X_{\sigma,1}$ and $X_{\sigma,-1}$, whose difference has rank one. These splittings are preserved by rotation.

Fix $0<s_0<1/(8(1+a))$. Let $Z$ have density $\rho$ and let $p$ minimize $\mathbb E|Z-p|$. Projection onto the closed unit ball gives $|p|\le1$. Since the law is absolutely continuous, $\mathbb E[(Z-p)/|Z-p|]=0$. By averaging over rotations choose $R\in\mathrm{SO}(2)$ such that $(X,Y)=R(Z-p)$ satisfies
\[
 \mathbb P(E)\ge c_a=\frac{\arctan a}{\pi},\qquad
 E=\{Y>0,\ |X|<aY\}.
\]
On $E$ the vertical component of $(X,Y)/|(X,Y)|$ is at least $1/\sqrt{1+a^2}$. Its expectation is zero and its negative part is bounded by $\boldsymbol1_{\{Y\le0\}}$. Thus
$\mathbb P(Y\le0)\ge c_a/\sqrt{1+a^2}$. Put $B=\boldsymbol1_{\{Y>0\}}$ and $T_\pm=\operatorname{sign}(X\pm aY_+)$. Then
\[
 \operatorname{Cov}(B,T_+)-\operatorname{Cov}(B,T_-)
 =2\mathbb P(Y\le0)\mathbb P(E).
\]
Choose the sign $\eta=\pm1$ for which $|\operatorname{Cov}(B,T_\eta)|\ge c_a^2/\sqrt{1+a^2}$.

At one of its corners $y_0$, the function $f$ has the form $f(y_0+t)=f(y_0)+\eta t_+$ locally. Choose a corner $z_0$ of $g_0$ with $g_0(z_0+t)=g_0(z_0)+\xi|t|$ locally, where $\xi=\pm1$ is still free. For $V(x)=R^{\mathsf T}V^0(Rx)$ choose a center $x_0$ by
\[
 R(x_0+s_0p)=(z_0-af(y_0),y_0).
\]
Both local formulas apply throughout the average since $s_0(|X|+a|Y|)<1/4$. Then $\sigma=\eta B$, $\tau=\xi T_\eta$ in the rotated coordinates. Consequently
\[
 \det\mathcal A_{s_0}V(x_0)
 =1+ab\eta\xi\operatorname{Cov}(B,T_\eta)
 \le1-ab c_a^2/\sqrt{1+a^2}
\]
by choosing $\xi$. Since $\det X\ge1$ on $K(q)$ and the determinant is Lipschitz on bounded sets, these averages have distance from $K(q)$ bounded below independently of $\rho$. Choose $\lambda$ smaller than half this distance. Continuity gives an open set of bad centers in a period cell. Dilation and periodicity give the area assertion. Adding constants to normalize at zero has no effect.
\end{proof}

Since the area covered by disks is at most $\pi(\sum_i r_i)^2$, the criterion fails even if the kernel is allowed to depend on the tolerance. For each fixed kernel this also obstructs slow changes of scale. Indeed the translates of $x_0/j$ by the scaled period lattice form a $C/j$-net of bad centers for the radius $s_0/j$. If a nonnegative Lipschitz radius $s$ takes the value $s_0/j$ at a point of $B_1$, then at the nearby bad center $|js-s_0|\le C\Lip(s)$. By periodicity and continuity of $\mathcal A_t V(z)$ near $(x_0,s_0)$ the gap persists on an open set if $\Lip(s)$ is sufficiently small, depending on $\rho$ but independently of $j$. The additional derivative from varying the radius in the average of $V_j$ is at most $\Lip(V)\Lip(s)$ almost everywhere there. Taking $\Lip(s)$ still smaller keeps the derivative outside $K(q)$ on a set of positive measure. The obstruction concerns this averaging procedure. The original maps themselves solve the inclusion.

\subsection{Local convexity after a change of variables}
The obstruction just described occurs even for gradients close to $I$. On a sufficiently small part of $K(q)$ we can average after interchanging an independent variable with one component of the map. For $X_{11}>0$ put
\[
 \mathcal H(X)=\frac{1}{X_{11}}
  \begin{pmatrix}1&-X_{12}\\ X_{21}&\det X\end{pmatrix}.
\]
It is an involution. If $X=Du$ it gives the gradient of $(x_1,u_2)$ in the variables $(u_1,x_2)$ whenever this is a bi-Lipschitz change of variables. Compare the partial change of variables in Harris, Kirchheim and Lin~\cite[Section~3]{HKL} and the references therein. Their convention interchanges the two independent variables.

\begin{prop}\label{chart}
For each $A\in K(q)$ there are positively oriented orthonormal coordinates in the two planes and $r>0$ such that the compact patch
\[
 E=\{X\in K(q):X_{11}>0,\quad
           |\mathcal H(X)-\mathcal H(A)|\le r\}
\]
contains a relative neighborhood of $A$ and $\mathcal H(E)$ is convex. This patch is polyconvex. For some $c,C>0$ and all sufficiently small $\epsilon>0$, every $u\in\mathrm W^{1,1}_{\loc}(\R^2,\R^2)$ admits a Lipschitz modification $v$ with
\begin{equation}\label{patch}
 Dv\in E_\epsilon\ \text{a.e.},\qquad
 |\{v\ne u\}|\le C\epsilon^{-3}\int_{\R^2} d_{E_{c\epsilon}}(Du)\dx .
\end{equation}
The modification can be confined to a bounded set when $u$ is affine at infinity and the integral is finite. The conclusion of Theorem~\ref{general-surg} holds with $K=E$.
\end{prop}
\begin{proof}
Take $A=\operatorname{diag}(x,y)$ with $x\ge y>0$ by singular value decomposition. Write
\[
 Y=\begin{pmatrix}a&b\\ c&d\end{pmatrix},\qquad
 Y_0=\mathcal H(A)=\operatorname{diag}(1/x,y),\qquad
 h(Y)=a\opn{\mathcal H(Y)}^2 .
\]
In the new variables $1\le J\le2$ means $a\le d\le2a$. If the norm inequality is strict at $A$ this proves the convexity assertion in a small ball. Otherwise $x>y$ since $g(J)>J$ on $[1,2]$. Thus $h$ is smooth near $Y_0$. As $g$ is concave, the other constraint is
\[
 h(Y)-md-la\le0
\]
for each tangent $mt+l$ to $g$ on $[1,2]$. The pairs $(m,l)$ form a compact family with $m\ge2$.

At $Y_0$, $h_d=0$ and the quadratic term of $h$ for an increment $(\alpha,\beta,\gamma,\delta)$ in $(a,b,c,d)$ is
\begin{equation}\label{hessian}
 x^3\alpha^2+x\left(\beta^2+
              \frac{(x\gamma-y\beta)^2}{x^2-y^2}\right).
\end{equation}
Indeed use $\mathcal H(Y)=\left(\begin{smallmatrix}1/a&-b/a\\c/a&d-bc/a\end{smallmatrix}\right)$ and expand the larger eigenvalue of $\mathcal H(Y)\mathcal H(Y)^{\mathsf T}$. The first diagonal entry gives $(1+b^2)/a$ after multiplication by $a$, and the linear part of the off-diagonal entry before multiplication is $x(x\gamma-y\beta)$. This gives \eqref{hessian}.

The only null direction in \eqref{hessian} is the $d$-axis, on which the derivative of $h-md-la$ is $-m$. Hence the Hessian is positive definite on the tangent space to each level, uniformly for the family in a sufficiently small closed ball. An interior maximum of $h-md-la$ along any nonconstant segment in this ball is impossible, since the first derivative would vanish and the second be strictly positive. Each sublevel in the ball is convex. Intersecting these sublevels with the ball and the two half-spaces $a\le d\le 2a$ proves the claim.

Compactness follows by inversion on a ball with $a$ bounded away from zero. The ball constraint in the original variables is a norm of an affine expression in $(X,\det X)$ bounded by $rX_{11}$, and $X_{11}$ is bounded below on the patch. This proves polyconvexity.

We recall an elementary bound for a nonempty compact convex set $D\subset\R^{2\times2}$. For $0<\tau<1$ one can arrange distance at most $\tau$ from $D$ by a Lipschitz modification on a set of measure at most
\[
 C\tau^{-3}\int d_{D_{\tau/2}}(Du)\dx .
\]
In this convex estimate the constant is uniform for $D$ in a fixed ball. We may suppose the integral finite. First retain $u$ where $\mathcal M d_{D_{\tau/2}}(Du)\le1$ at Lebesgue points and extend with a fixed Lipschitz bound by the pointwise Sobolev inequality. The weak type estimate and locality bound both the cost and the new defect integral by a constant times the original integral.

With $H=d_{D_{\tau/2}}(Du)$ for the new map, keep the map on $G=\{\mathcal M H\le c_1\tau^3\}$ and average on the complement at radius $s(x)=c_2\tau\dist(x,G)$ with a fixed smooth probability kernel in $B_1$. This is the variable radius argument of Gallenm\"uller~\cite{Gal}. Differentiating the radius contributes at most $C c_2\tau$. If $x\notin G$, set $t=\dist(x,G)$ and take $y\in G$ with $|x-y|=t$. Since $B_{s(x)}(x)\subset B_{2t}(y)$ for $0<c_2<1$, the kernel average of $H$ is bounded by $C(t/s(x))^2\mathcal M H(y)\le C c_1\tau/c_2^2$. The resulting map is Lipschitz since both the preliminary map and $s$ are Lipschitz. Use locality on $G$, convexity of $d_{D_{\tau/2}}$ on its complement and choose $c_2$ small and then $c_1$ small. The weak type estimate gives the assertion. Both exceptional sets are bounded for affine data at infinity with finite defect integral.

The constants in \eqref{patch} may depend on the patch $E$. Apply the convex bound first to $\co E$ at a fixed small tolerance to ensure a fixed Lipschitz bound and $\partial_1 u_1\ge c_*>0$. For small $c\epsilon$ the cost is bounded by the integral in \eqref{patch} up to a constant, and so is the new integral by locality. We assume this integral finite, the other case being immediate.

Continue to denote the modified map by $u$. For $t>0$ we have $u_1(x+te_1)-u_1(x)\ge c_*t$ on almost every horizontal line and hence on every such line by continuity. Together with the Lipschitz bound this makes $\Phi(x)=(u_1(x),x_2)$ bi-Lipschitz onto the plane. For $w=(x_1,u_2)\circ\Phi^{-1}$ and $D=\mathcal H(E)$ we have
\[
 Dw(\Phi(x))=\mathcal H(Du(x)),\qquad
 \int d_{D_{C_1 c\epsilon}}(Dw)\dx\le C\int d_{E_{c\epsilon}}(Du)\dx .
\]
Indeed $\mathcal H$ is Lipschitz on the relevant bounded sets away from $X_{11}=0$. Compare to a nearest point in $E_{c\epsilon}$ and change variables. Apply the convex bound to $D$ at tolerance $\tau=c_3\epsilon$ with $c_3$ sufficiently small for inversion and $C_1 c<c_3/2$. Write $\widetilde w$ for the resulting modification. Since $D$ is compact in $\{Y_{11}>0\}$, $\partial_1\widetilde w_1$ stays uniformly positive. Set
\[
 \widetilde\Psi(y)=(\widetilde w_1(y),y_2),\qquad
 v=(y_1,\widetilde w_2)\circ\widetilde\Psi^{-1}.
\]
The map $\widetilde\Psi$ is again bi-Lipschitz onto the plane and $Dv(\widetilde\Psi(y))=\mathcal H(D\widetilde w(y))\in E_\epsilon$ almost everywhere. Wherever $\widetilde w=w$ at $y=\Phi(x)$ we have $\widetilde\Psi(y)=x$ and recover the values of the preliminary modification at $x$. The bounded Jacobian of $\Phi^{-1}$ and the cost of the preliminary step give \eqref{patch}. For data affine at infinity, $w$ is affine at infinity as well and the inverse image under $\Phi$ of the bounded exceptional set is bounded.

Finally, given an open neighborhood $U$ of $E$, choose $\epsilon$ so small that $E_\epsilon\subset U$ and decrease $c$ below one if necessary. Estimate \eqref{patch} gives \eqref{rel-test} with $s=c\epsilon$ and $L=E_\epsilon$. Polyconvexity of $E$ and the argument of Section~\ref{sec:minorbarrier} give the extension.
\end{proof}

At $A=I$ the patch in Proposition~\ref{chart} contains all the rotated matrices in the proof of Proposition~\ref{kernel} for $a,b$ sufficiently small. Consequently a single connected compact polyconvex patch admitting both truncation and surgery can fail the preceding covering condition at a fixed tolerance for every kernel. The power in \eqref{patch} is only an elementary bound.

\subsection{Truncation for planar constraints}\label{planepos}
The proof of Proposition~\ref{chart} used convexity of the transformed constraint. We shall now dispense with this assumption. For each tolerance it will suffice to find one rectangle on which the average of every entire solution satisfies a prescribed bound.

\begin{thm}\label{thm:planepos}
Let $K=K^{\qc}$ be a nonempty compact subset of $\R^{2\times2}$. Suppose one of the following conditions holds, possibly after replacing $K$ by $P(K-A)Q$ for some $A\in\R^{2\times2}$ and invertible $P,Q\in\R^{2\times2}$.
\begin{enumerate}
\item Every $X\in K$ is upper triangular.
\item For some $\kappa>0$ every $X\in K$ satisfies $\det X=0$ and $X_{11}\ge\kappa|X|$.
\item Every $X\in K$ is symmetric positive semidefinite with $\det X=0$.
\item For some $\kappa>0$ we have $\det(X-Y)\ge\kappa|(X-Y)^{\mathsf T}e_1|^2$ for all $X,Y\in K$.
\end{enumerate}
For every $\epsilon>0$ there are $0<s<\epsilon$ and $C_\epsilon<\infty$ such that each $u\in\mathrm W^{1,1}_{\loc}(\R^2,\R^2)$ admits a Lipschitz modification $v$ with
\begin{equation}\label{eq:planepos}
 \|d_K(Dv)\|_\infty\le\epsilon,\qquad
 |\{v\ne u\}|\le C_\epsilon\int_{\R^2}d_{K_s}(Du)\dx ,
\end{equation}
provided the integral is finite. If $u$ is affine outside a bounded set, we can take $v=u$ outside a bounded set. The conclusion of Theorem~\ref{general-surg} holds for each such $K$.
\end{thm}

In (i) we can equivalently require that $K$ lie in an affine hyperplane with rank-one normal. In (ii) we allow $0\in K$. Thus the partial change of variables used in Proposition~\ref{chart} may be singular, even for an exact solution of the inclusion. In (iv) the determinant controls just one row of the difference. Under \eqref{chords} it controls both rows and Theorem~\ref{relative} gives the sharp exponent over the class with $k$ fixed.

\begin{cor}\label{dimtwo}
If $K=K^{\qc}\subset\R^{2\times2}$ is nonempty, compact and of affine dimension at most two, then \eqref{eq:planepos} and the conclusion of Theorem~\ref{general-surg} hold.
\end{cor}
\begin{proof}
Put $L=\operatorname{span}(K-K)$. If $L^\perp$ contains a rank-one matrix use (i). Otherwise $L$ contains no rank-one matrix either. Indeed if $a\otimes b\in L$ has rank one, the map $X\mapsto Xb$ sends $L^\perp$ into $a^\perp$ and so has a nonzero kernel there since $\dim L^\perp\ge2$. Any nonzero element of the kernel has rank one. Thus in the remaining case the determinant is definite on $L$. After a row reflection if necessary we have $\det X\ge\kappa|X|^2$ on $L$ for some $\kappa>0$, and (iv) applies.
\end{proof}

\subsection{A criterion in terms of entire solutions}
Let $S$ be the identity or, with $E_{ij}=e_i\otimes e_j$, let
\begin{equation}\label{eq:plh}
 S(X)=S_\delta(X)=\mathcal H(X+\delta E_{11}),\qquad
 S_\delta^{-1}(Y)=\mathcal H(Y)-\delta E_{11},
\end{equation}
where $\delta\ge0$ and $X_{11}+\delta>0$ on $K$. In the latter case the inverse is defined on $\{Y_{11}>0\}$, which contains $\co S(K)$.

\begin{lemma}\label{rect}
Let $K=K^{\qc}$ be a nonempty compact subset of $\R^{2\times2}$ and fix $\epsilon>0$. Suppose there are $S$ as above and a bounded rectangle $B$ of positive area centered at zero such that
\begin{equation}\label{eq:plcrit}
 d_K\left(S^{-1}\left(\fint_B Dw\dx\right)\right)\le\epsilon/2
\end{equation}
for every Lipschitz map $w\colon\R^2\to\R^2$ with $Dw\in S(K)$ almost everywhere. Then \eqref{eq:planepos} holds at this tolerance, with the stated support property.
\end{lemma}

\begin{proof}
Write $E=S(K)$ and fix $0<\gamma<1$ so small that $D=(\co K)_\gamma$ is in the domain of $S$. Choose a bounded open set $O$ containing
\[
 \{Y\in\co E:d_K(S^{-1}(Y))\le\epsilon/2\}
\]
whose closure is contained in the domain of $S^{-1}$ and on which $d_K(S^{-1}(Y))<\epsilon$.

\smallskip\noindent\emph{Compactness.}
First consider Lipschitz maps $w$ with $Dw\in S(D)$ almost everywhere on the plane. With $B_R$ denoting the disk of radius $R$, we claim that for some $R,\tau>0$,
\begin{equation}\label{eq:box-test}
 \fint_{B_R}d_E(Dw)\dx\le\tau
 \quad\Longrightarrow\quad
 \dist\left(\fint_B Dw\dx,\R^{2\times2}\setminus O\right)>2\tau .
\end{equation}
If this fails, take $R=j$, $\tau=j^{-4}$ and corresponding maps $w_j$ normalized at zero. They have a common Lipschitz bound and $\int_{B_j}d_E(Dw_j)\dx\le\pi j^{-2}$. Pass to a locally uniform limit $w$.

For $S$ the identity we have $Dw\in K$ almost everywhere. Indeed at a point of differentiability of $w$ rescale on shrinking cubes about the point to a fixed unit cube, subtracting constants. By local uniform convergence and $\mathrm L^1_{\loc}$ convergence of the defects we can select a subsequence along which the rescaled maps converge uniformly to the tangent map and the mean defect tends to zero. Cut off to the tangent map in a boundary strip of width tending to zero more slowly than the uniform error. The gradients remain bounded and the mean defect still tends to zero. Testing with any quasiconvex $f$ shows that $f(Dw)$ at the given point is at most $\max_K f$. Hence $Dw\in K^{\qc}=K$ there.

For $S=S_\delta$ use the inverse change of variables
\[
 \Psi_j(z)=(w_{j,1}(z),z_2),\qquad
 u_j(\Psi_j(z))=(z_1-\delta w_{j,1}(z),w_{j,2}(z)).
\]
As in Proposition~\ref{chart}, the maps $\Psi_j$ are uniformly bi-Lipschitz onto the plane since $Y_{11}$ has a positive lower bound on $S(D)$. We have $Du_j\circ\Psi_j=S^{-1}(Dw_j)$ and $d_K(Du_j)\to0$ in $\mathrm L^1_{\loc}$ by change of variables. Indeed $S^{-1}$ is Lipschitz on $\co S(D)$, and the uniform bi-Lipschitz bound together with $\Psi_j(0)=0$ puts the inverse images of a fixed disk in a common bounded disk. Both $\Psi_j$ and their inverses converge locally uniformly to the corresponding maps for $w$. Thus $u_j$ converge locally uniformly to $u$ given by the same formulas. By the preceding argument $Du\in K$ almost everywhere. Transforming back gives $Dw\in E$ almost everywhere.

In either case the gradients $Dw_j$ converge weakly star to $Dw$ on bounded sets. In particular the averages over $B$ converge. By \eqref{eq:plcrit} their limit belongs to $O$, whereas their distances to its complement are at most $2j^{-4}$. This proves \eqref{eq:box-test}.

\smallskip\noindent\emph{Averaging.}
Put $s'=\tau/2$. Suppose $Dw\in S(D)$ and $H=d_{E_{s'}}(Dw)$ is integrable. With the centered maximal operator $\mathcal M$ set
\[
 G=\{\mathcal M H\le c\},\qquad h(z)=\eta\dist(z,G),\qquad
 \widetilde w(z)=\fint_B w(z+h(z)\xi)\dd\xi .
\]
We use Gallenm\"uller's variable radius construction~\cite{Gal} as in Proposition~\ref{chart}, now with a rectangular average. Choose $\eta>0$ so that $\eta\sup_B|\xi|<1/2$ and $M\eta\sup_B|\xi|<\tau$, where $M=\max_{Y\in S(D)}|Y|$. Then $\widetilde w$ is Lipschitz. Off $G$ its gradient differs from the average of $Dw$ over $z+h(z)B$ by at most $\tau$ almost everywhere. Indeed the chain rule and Fubini's theorem apply since $z\mapsto z+h(z)\xi$ is bi-Lipschitz for each $\xi\in B$. A ball about a nearest point of $G$ gives
\[
 \fint_{B_{Rh(z)}(z)}d_E(Dw)\dx
 \le\tau/2+c\big(1+1/(R\eta)\big)^2 .
\]
Choose $c>0$ so small that the right side is at most $\tau$. By translation and dilation \eqref{eq:box-test} now gives $D\widetilde w\in O$ almost everywhere off $G$. On $G$ locality and differentiation give $D\widetilde w=Dw$ and $d_E(Dw)\le s'+c\le\tau$ almost everywhere. At each such point apply \eqref{eq:box-test} to the affine map with this gradient. Thus $D\widetilde w\in O$ almost everywhere on the plane and
\[
 |\{\widetilde w\ne w\}|\le |G^c|\le C\int_{\R^2}d_{E_{s'}}(Dw)\dx .
\]

\smallskip\noindent\emph{The cost in the original variables.}
Let $L\ge1$ be a Lipschitz constant for $S$ on $D$ and take $0<s<\min\{\epsilon,\gamma/2,s'/L\}$. Apply the convex estimate in the proof of Proposition~\ref{chart} to $\co K$ at tolerance $\gamma$. We obtain a Lipschitz map $u^0$ with $Du^0\in D$ almost everywhere and
\[
 |\{u^0\ne u\}|+\int_{\R^2}d_{K_s}(Du^0)\dx
 \le C\int_{\R^2}d_{K_s}(Du)\dx .
\]
Indeed $K_s\subset(\co K)_{\gamma/2}$, and on the exceptional set the new defect is bounded. For $S=S_\delta$ put
\[
 z=\Phi(x)=(u^0_1(x)+\delta x_1,x_2),\qquad w(\Phi(x))=(x_1,u^0_2(x)).
\]
For $S$ the identity put $\Phi=\mathrm{id}$ and $w=u^0$. In either case $Dw\circ\Phi=S(Du^0)$, and
\[
 d_{E_{s'}}(S(X))\le Ld_{K_s}(X)\qquad(X\in D).
\]
Indeed $d_E(S(X))\le Ld_K(X)$ and $Ls\le s'$. Since $\Phi$ is bi-Lipschitz, the averaging step applies. Invert the change of variables for $\widetilde w$ to obtain $v$, taking $v=\widetilde w$ in the identity case. The inverse change is again bi-Lipschitz by the choice of $O$, and $Dv\in K_\epsilon$ almost everywhere. Wherever $\widetilde w(\Phi(x))=w(\Phi(x))$ the two inverse changes agree at $\Phi(x)$ and $v(x)=u^0(x)$. Consequently
\[
 |\{v\ne u\}|\le|\{u^0\ne u\}|+
      \Lip(\Phi^{-1})^2|\{\widetilde w\ne w\}| ,
\]
which gives \eqref{eq:planepos} by change of variables. For data affine at infinity the preliminary modification is confined to a bounded set, $w$ is affine at infinity and $H$ vanishes outside a bounded set. Hence $G^c$ and its inverse image under $\Phi$ are bounded as well.
\end{proof}

\subsection{Averages in the original coordinates}
In cases (i), (iii) and (iv) of Theorem~\ref{thm:planepos} we apply Lemma~\ref{rect} with $S$ the identity. In all four cases we may assume that $K$ is already in the indicated coordinates. Indeed the change $u(x)\mapsto P(u(Qx)-AQx)$ preserves \eqref{eq:planepos} up to changes of the constants and tolerances, by equivalence of norms and change of variables. Applied to test maps it also gives invariance of quasiconvexity of the set. We use repeatedly that $K$ contains the segment between any two of its matrices whose difference has rank one, since quasiconvex integrands are rank-one convex.

\smallskip\noindent\emph{Triangular matrices.}
Let $Dw\in K$ almost everywhere. In (i) the second component of $w$ depends only on the second variable. Thus for almost every $y$,
\[
 A(y)=\fint_{-1}^1 Dw(x,y)\dd x\in K .
\]
Indeed all matrices in this average have the same second row, and the corresponding slice of $K$ is convex. Further,
\[
 A(y)e_1=\tfrac12\big(w_1(1,y)-w_1(-1,y),0\big)^{\mathsf T}.
\]
The oscillation of this column on $(-h,h)$ is at most $2h\max_{X\in K}|X|$. Hence the distance of $\fint_{-h}^h A(y)\dd y$ from $K$ tends to zero uniformly in $w$ as $h\downarrow0$. Otherwise, taking a sequence of such maps and $h\downarrow0$, we could pass to a weak limit of the distributions of $A$ for normalized measure on $(-h,h)$. This limit is supported on a slice of $K$ with fixed first column. That slice too is convex, giving a contradiction. Lemma~\ref{rect} applies with $B=(-1,1)\times(-h,h)$.

\smallskip\noindent\emph{Positive semidefinite matrices.}
In (iii) symmetry and positivity give $w=Dh$ for a convex $\mathrm C^{1,1}$ function $h$ on the plane. The image of $w$ has area zero by the area formula. Every interior point $a$ of the convex hull of this image belongs to the image. Indeed choose finitely many supporting planes of $h$ whose slopes contain $a$ in the interior of their convex hull. They show that $h(x)-a\cdot x$ tends to infinity as $|x|\to\infty$ and hence attains a minimum. The convex hull therefore has empty interior, so the image lies in an affine line of direction $e$. By symmetry $Dw$ takes values in $\R(e\otimes e)$ almost everywhere. Its average on every rectangle belongs to $K$.

\smallskip\noindent\emph{A determinant bound for one row.}
In (iv) fix $h\in\R^2$ and put $z=w(\cdot+h)-w$. Then $z$ is bounded. For a smooth compactly supported cutoff $\chi$ integration by parts in the second row gives
\[
 \kappa\int_{\R^2}\chi^2|Dz_1|^2\dx
 \le\int_{\R^2}\chi^2\det Dz\dx
 \le 2\|z_2\|_\infty\|\chi Dz_1\|_2\|D\chi\|_2 .
\]
Use logarithmic cutoffs equal to one on a given disk with Dirichlet integral tending to zero. Thus $Dz_1=0$ for every translation, so the first row of $Dw$ is constant almost everywhere. The slice of $K$ with this row is convex. This proves \eqref{eq:plcrit} for any rectangle in (iv) as well.

\subsection{Averages near the vertex of the rank-one cone}
If $X_{11}$ were bounded away from zero in case (ii), $\mathcal H$ would take $K$ into the hyperplane $Y_{22}=0$. Interchanging columns would then put the matrices in upper triangular form. To allow for $0\in K$ we use $S_\delta$ with $0<\delta<1$. For any entire solution with $Dw\in S_\delta(K)$ write
\[
 Dw=\begin{pmatrix}a&b\\ c&d\end{pmatrix}=S_\delta(X),\qquad X\in K .
\]
Since $\det X=0$ we have
\[
 a=\frac1{X_{11}+\delta},\qquad b=-aX_{12},\qquad
 c=aX_{21},\qquad d=\delta aX_{22}.
\]
In particular $a\ge a_*=(1+\max_{X\in K}|X|)^{-1}$, $|b|+|c|\le 2/\kappa$ and $|d|\le\delta/\kappa$. Put
\begin{equation}\label{eq:rankpar}
 L(b,c)=\begin{pmatrix}1&-b\\ c&-bc\end{pmatrix},\qquad
 \frac{L(b,c)}a=X+\delta E_{11}-dE_{22}.
\end{equation}
We claim that \eqref{eq:plcrit} holds for sufficiently small $\delta$ with
\[
 B=(-\sqrt\delta,\sqrt\delta)\times(-1,1).
\]
The regularization gives $d=O(\delta)$, whereas $a$ can be as large as $1/\delta$. We shall see that either the mean of $a$ is large and inversion brings us close to zero, or a rescaling of the rectangle reduces the question to one about diagonal matrices.

Take any sequence $\delta\downarrow0$ and corresponding maps, suppressing the sequence index. Denote averages on $B$ by bars. After passage to a subsequence either $\bar a\to\infty$ or
\[
 (\bar a,\bar b,\bar c)\longrightarrow(a_0,b_0,c_0),\qquad a_*\le a_0<\infty .
\]
In the first case $S_\delta^{-1}(\overline{Dw})$ tends to zero. Necessarily $0\in K$, since otherwise $X_{11}\ge\kappa|X|$ would bound $a$ uniformly from above. In the second case the limiting inverse is $L(b_0,c_0)/a_0$. We show that this matrix belongs to $K$.

\smallskip\noindent\emph{Jensen's inequality for the off-diagonal entries.}
For every finite separately convex function $g$ on $\R^2$ we have
\begin{equation}\label{eq:pljensen}
 g(b_0,c_0)\le\liminf_{\delta\downarrow0}\fint_B g(b,c)\dx .
\end{equation}
Indeed, put $\lambda=\sqrt{\delta}$ and consider on the fixed square $Q=(-1,1)^2$ the maps
\[
 (\xi,y)\longmapsto
     \left(w_2(\lambda\xi,y)/\lambda,w_1(\lambda\xi,y)\right).
\]
Their gradients are
\[
 \begin{pmatrix}c&d/\lambda\\ \lambda a&b\end{pmatrix}(\lambda\xi,y).
\]
The diagonal entries are uniformly bounded. The mean of the sum of the absolute values of the other entries is at most $\lambda(\kappa^{-1}+\bar a)$ and hence tends to zero. We can therefore make the maps uniformly Lipschitz on $Q$ by changing them on sets of measure tending to zero. Indeed extend by even reflections to a fixed larger square and use the pointwise Sobolev inequality on $Q$, retaining the Lebesgue points where the local maximal function of the sum of the absolute values of the off-diagonal entries is at most one. The weak type estimate and Lipschitz extension give the assertion.

Take a subsequence attaining the lower limit in \eqref{eq:pljensen}. After a further extraction the modified gradients generate a Young measure supported on diagonal matrices almost everywhere. By localization and M\"uller's theorem~\cite{Mdiag}, in the form recalled in~\cite[Theorem~2.3 and Appendix~A]{HKL}, these pointwise measures are laminates. They satisfy Jensen's inequality for $g(Y_{22},Y_{11})$ on the diagonal. To see the latter assertion, mollify $g$ to obtain smooth separately convex functions $g_j$. On a ball about zero containing all the modified gradients in its interior, the function
\[
 Y\longmapsto g_j(Y_{22},Y_{11})+C_j(Y_{12}^2+Y_{21}^2)
\]
is rank-one convex for $C_j$ sufficiently large. Indeed $H_{11}H_{22}=H_{12}H_{21}$ for every rank-one direction $H$, so the mixed derivative is absorbed by the added term. On a smaller concentric ball containing the supports and barycenters this function agrees with a globally rank-one convex function. Take the maximum with $D(|Y|^2-r^2)$, where $r$ lies strictly between the two radii and $D$ is sufficiently large, and continue by the latter function outside the larger ball. Letting $j\to\infty$ gives the assertion by local uniform convergence.

After subtraction of constants the modified maps have a uniformly convergent subsequence on $Q$. The gradient of the limit is the barycenter field. Being diagonal, it has the form $\operatorname{diag}(C(\xi),B_0(y))$. The diagonal entries were uniformly bounded before and after the modification. Thus the modification does not affect the limits of the averages of $b,c$ or $g(b,c)$. In particular $C$ and $B_0$ have means $c_0$ and $b_0$, respectively. Applying ordinary Jensen's inequality twice and then integrating the pointwise laminate inequalities gives
\[
 g(b_0,c_0)\le\fint_Q g(B_0(y),C(\xi))\dd\xi\dd y
 \le\liminf_{\delta\downarrow0}\fint_B g(b,c)\dx .
\]

\smallskip\noindent\emph{Recovering the first entry.}
Suppose $L(b_0,c_0)/a_0\notin K$. Choose a quasiconvex $f$ nonpositive on $K$ and strictly positive at this point. Set
\[
 F(a,b,c)=a f(L(b,c)/a),\qquad a>0.
\]
At fixed $b$ the matrices $L(b,c)$ have a common row direction and at fixed $c$ they have a common column direction. On the span of each such family $f$ is convex, since differences there have rank at most one. Taking the perspective gives joint convexity of $F$ in $(a,c)$ at fixed $b$ and in $(a,b)$ at fixed $c$. Let $m$ be a supporting slope in $a$ at $(a_0,b_0,c_0)$. Since $F(a,b_0,c_0)/a\to f(0)$ as $a\to\infty$, we have $m\le f(0)$. Put
\[
 g(b,c)=\inf_{a\ge a_*}\{F(a,b,c)-ma\}.
\]
Partial minimization gives separate convexity in $b,c$. The infimum is finite. Indeed for fixed $b,c$ and large $a$, local Lipschitz continuity of $f$ at zero gives
\[
 F(a,b,c)-ma\ge a(f(0)-m)-C|L(b,c)|\ge-C|L(b,c)|,
\]
and on the remaining compact interval we use continuity. At $(b_0,c_0)$ the infimum is attained at $a_0$. By \eqref{eq:rankpar} and local Lipschitz continuity we have $f(L(b,c)/a)\le C\delta$ uniformly. Thus \eqref{eq:pljensen} yields
\[
 \begin{aligned}
 0<F(a_0,b_0,c_0)&=ma_0+g(b_0,c_0)\\
 &\le ma_0+\liminf_{\delta\downarrow0}\fint_B g(b,c)\dx\\
 &\le ma_0+\liminf_{\delta\downarrow0}(C\delta-m)\bar a=0 .
 \end{aligned}
\]
This contradiction proves the claim and completes the proof of \eqref{eq:planepos} by Lemma~\ref{rect}.

\smallskip\noindent\emph{Quasiconvex surgery.}
Given an open neighborhood $U$ of $K$, take $\epsilon>0$ with $K_\epsilon\subset U$. The support assertion and \eqref{eq:planepos} give \eqref{rel-test} with $L=K_\epsilon$. Since $K=K^{\qc}$ we have the smooth quasiconvex separator of Section~\ref{sec:minorbarrier}. Lemma~\ref{glue} gives agreement near $K$ and Theorem~\ref{radial} gives the prescribed growth. This completes the proof of Theorem~\ref{thm:planepos}.\hfill$\square$

The order of the choices in (ii) is important. For each $\epsilon$ we choose $\delta$ and the rectangle before applying Lemma~\ref{rect}. No uniformity of the constants in that lemma as $\delta\downarrow0$ is needed. For $K(q)$, by contrast, the coordinates of Proposition~\ref{chart} depend on the matrix about which the patch is taken. We do not know how to pass from the estimates on the patches to one for $K(q)$.

\section{Failure of truncation in six by two matrices}\label{torus}

We prove Theorem~\ref{failure} first for $N=6$, $n=2$. In Proposition~\ref{kernel} we saw how averaging could move the gradient of an exact solution away from the constraint. Can a different choice of modification always give \eqref{desired}? We shall consider maps whose gradients approach a compact polyconvex set uniformly and, for each map, tend in the mean to a constant at infinity. For our choice of the set, only affine maps can arise as limits after rescaling. Agreement with our sequence off sets of vanishing measure will force a nonaffine limit.

\subsection{The torus and its waves}

Identify $\R^6$ with $\C^3$, writing each pair of successive real rows as one complex row. Put
\[
 M(a,b,c)=\begin{pmatrix}a&0\\0&b\\c&c\end{pmatrix},
 \qquad L=\{M(a,b,c):a,b,c\in\C\}.
\]
We use the torus of \v Sver\'ak recorded by M\"uller~\cite[formula (4.25)]{ML}. It is given by
\[
 \tor=\{M(a,b,ab): |a|=|b|=1\}.
\]
It is the gradient range of the periodic map
\begin{equation}\label{wave}
 W(x)=-i\big(e^{ix_1},e^{ix_2},e^{i(x_1+x_2)}\big).
\end{equation}
Indeed $DW=M(a,b,ab)$ with $a=e^{ix_1}$, $b=e^{ix_2}$. Using $W$ as a periodic test map gives $0\in\tor^{\qc}$. On $L$ the expressions $ab$, $\bar b c$ and $\bar a c$ are linear combinations with complex coefficients of real two by two minors. For example, writing $X_j$ for the complex rows, $\bar b c=-\det(\bar X_2,X_3)$ and $\bar a c=\det(\bar X_1,X_3)$ on $L$. Consequently the three equations
\[
 ab=c,\qquad \bar b c=a,\qquad \bar a c=b
\]
together with membership in $L$ define a polyconvex set. Substitution of the first equation in the other two gives $a(1-|b|^2)=b(1-|a|^2)=0$. Thus the set is $H=\tor\cup\{0\}$, proving the familiar identity $\tor^{\qc}=\tor^{\pc}=H$.

For the connected example retain the first equation and the difference of the last two. More precisely let
\begin{equation}\label{defK}
 K=\{M(a,b,c): |a|,|b|\le1,\quad c=ab,\quad
 a-b+(\bar a-\bar b)c=0\}.
\end{equation}
This set is compact and polyconvex. If $|c|<1$ the last equation gives $a=b$. Hence
\[
 K=\tor\ \cup\ \{M(z,z,z^2):|z|\le1\}.
\]
The two sets meet along a circle. In particular $K$ is path connected.

\begin{lemma}\label{classification}
Let $v\colon\R^2\to\C^3$ be Lipschitz with $Dv\in K$ almost everywhere. Then $Dv$ is constant or
\begin{equation}\label{exacts}
 Dv=M(a,b,ab),\qquad
 a(x)=a_0 e^{ikx_1},\quad b(x)=b_0 e^{ikx_2},\qquad
 |a_0|=|b_0|=1,\quad k\in\R\setminus\{0\}.
\end{equation}
\end{lemma}
\begin{proof}
The row-wise curl equations give $a=a(x_1)$, $b=b(x_2)$, $c=c(x_1+x_2)$. The equality $|a(x_1)|=|b(x_2)|$ gives a common constant modulus by Fubini's theorem. For modulus less than one, $a=b$ gives constancy. Otherwise apply $\partial_1-\partial_2$ to $a(x_1)b(x_2)=c(x_1+x_2)$. In distributions $a'\otimes b=a\otimes b'$. Testing in the second variable against a function pairing nontrivially with $b$ gives $a'=\lambda a$ and then $b'=\lambda b$. The constant modulus gives $\Re\lambda=0$. The case $\lambda=0$ gives a constant gradient.
\end{proof}

We record a compactness observation for all the constructions below. Let $K$ for the moment be any nonempty compact quasiconvex subset of $\R^{N\times2}$. Suppose $v_j\colon\R^2\to\R^N$ are Lipschitz and $\|d_K(Dv_j)\|_\infty\to0$. For arbitrary $p_j\in\R^2$, $r_j>0$, the maps
\begin{equation}\label{normalize}
 z\longmapsto\frac{v_j(p_j+r_jz)-v_j(p_j)}{r_j}
\end{equation}
have a common Lipschitz bound and, along a subsequence, converge locally uniformly. Their gradients converge weakly star to the gradient of the limit, which lies in $K$ almost everywhere. For this last assertion it suffices that the rescaled maps $V_j$ have a common Lipschitz bound and that
\[
 \int_{B_R}d_K(DV_j)\dx\longrightarrow0\qquad\text{for each }R>0.
\]
We shall use this observation in Section~\ref{fr:exacthull}. For polyconvex $K$, as in \eqref{defK}, we pass to the limit in the minors. They converge in distributions by integration by parts and hence weakly star by boundedness. Since $T$ is Lipschitz on bounded sets, the distances of $T(DV_j)$ from $\co T(K)$ tend to zero in $\mathrm L^1_{\loc}$. The limit belongs to this closed convex set almost everywhere.

For general $K=K^{\qc}$ take a point of differentiability of the limit with derivative $A$. Rescale once more on shrinking squares about this point, subtracting the values at the center. On the $i$th square choose $j=j(i)$ so large that the mean distance of $DV_j$ from $K$ is at most $1/i$ and the uniform distance from $V_j$ to the limit map is at most $1/i$ times the side length. This gives maps on a fixed square tending uniformly to $y\mapsto Ay$, with uniformly bounded gradients approaching $K$ in measure. If the uniform error on this square is at most $\delta\downarrow0$, cut off the difference from $Ay$ in a boundary strip of width $\sqrt\delta$. The gradients remain bounded and still approach $K$ in measure. Applying the quasiconvexity inequality at $A$ and using uniform continuity on bounded sets gives $F(A)\le\max_K F$ for every quasiconvex $F$. Thus $A\in K$.

After convolution with a Gaussian the gradients converge locally smoothly in position and positive scale. Indeed the translated and dilated kernels and each of their derivatives form compact families in $\mathrm L^1$ when the positions and positive scales range over compact sets. Weak star convergence against each $\mathrm L^1$ function is uniform on these families, as one sees by taking a finite $\epsilon$-net and using the common gradient bound.

\subsection{Continuation of the inverse coordinates}\label{inverse}

How can we exclude a transition from a wave to an affine map? For an exact wave we can recover the absolute value of its frequency from the scale at which Gaussian averaging reduces its amplitude by a fixed factor. At that scale the arguments of the first two complex entries give local coordinates. For an approximate solution there may be several such scales at the same point. We therefore keep track of the point and the scale as we continue the inverse of the coordinate map.

We give the continuation argument in the form used for all three constructions. Write $\T=\R/(2\pi\mathbb Z)$. Derivatives of maps into $\T^2$ are computed in local lifts, so they give single-valued matrices. On a graph we write $D_x\Theta$ for the derivative of $x\mapsto\Theta(x,r(x))$.

\begin{lemma}\label{inverselemma}
Suppose $\Sigma\subset\R^2\times(0,\infty)$ is relatively closed and is locally a smooth graph $r=r(x)$ over an open set in $\R^2$, with $|Dr|\le C$ in all such charts. Suppose that $\Sigma$ carries a smooth map $\Theta\colon\Sigma\to\T^2$ with
\begin{equation}\label{phasebound}
 \opn{rD_x\Theta-\sigma\lambda I}\le\lambda/4
\end{equation}
in the graph charts, where $\lambda>0$ is fixed and $\sigma\in\{-1,1\}$ is constant on each connected component. Then every connected component of $\Sigma$ is a graph over the whole $x$-plane.
\end{lemma}
\begin{proof}
Take $p_0\in\Sigma$. For $y\in\R^2$ solve on $\Sigma$
\[
 p'(t)=(d\Theta_{p(t)})^{-1}y,\qquad p(0)=p_0.
\]
In graph coordinates $p=(x,r)$ this gives $|x'|+|r'|\le C' r|y|$. In particular $|\frac{d}{dt}\log r|\le C'|y|$. On a bounded time interval $r$ stays between positive finite bounds and $x$ is bounded. By relative closedness the path remains in a compact subset of $\Sigma$. The continuation theorem for smooth vector fields gives existence up to $t=1$.

By smooth dependence on $y$ the endpoint is a smooth map $p_y(1)=(G(y),R(y))$ and
\[
 \Theta(p_y(1))=\Theta(p_0)+y\pmod{2\pi\mathbb Z^2}.
\]
It follows in each chart that $DG(y)=(D_x\Theta)^{-1}$ at $p_y(1)$. Here we use the chart through $p_y(1)$ even if several points of $\Sigma$ project to $G(y)$. By \eqref{phasebound},
\[
 \opn{\frac{\sigma\lambda}{R(y)}DG(y)-I}\le \frac13 .
\]
Indeed the error in inverting $I+E$ is bounded by $\opn E/(1-\opn E)$ for $\opn E<1$. It follows that the symmetric part of $\sigma DG$ is positive definite and $|DG|^2\le C''\det DG$. The sign is fixed because all lifted paths start at $p_0$. Put $G_0=\sigma G$. Integration on line segments gives
\[
 (G_0(y)-G_0(z))\cdot(y-z)>0\qquad (y\ne z).
\]
In particular $G_0$ is injective and, being a local diffeomorphism, has open image.

Suppose that the image is proper. Choose a boundary point $b$ and a sequence $G_0(y_j)\to b$. Necessarily $|y_j|\to\infty$ and, passing to a subsequence, $y_j/|y_j|\to e$ for a unit vector $e$. Dividing the preceding inequality with $y=y_j$ by $|y_j|$ gives
\[
 (G_0(z)-b)\cdot e\le0\qquad(z\in\R^2).
\]
Identifying the plane with $\C$, the map $H=1/(G_0-b-e)$ is therefore bounded by one. The conformal change of variables preserves $|DH|^2\le C''\det DH$. For a compactly supported Lipschitz cutoff $\chi$, integration by parts in the first row gives
\[
 \|\chi DH\|_2^2\le C''\int_{\R^2}\chi^2\det DH\dd y
 \le 2C''\|H\|_\infty\|\chi DH\|_2\|D\chi\|_2 .
\]
Choose $\chi$ equal to one on a fixed disk about zero and decreasing linearly in $\log|y|$ to zero at radius $R$. As $R\to\infty$ we have $\|D\chi\|_2\to0$, contradicting invertibility of $DH$. Thus $G$ is a diffeomorphism of the plane onto itself.

The endpoints $p_y(1)$ form the graph $r=R(G^{-1}(x))$. This graph is relatively closed in $\Sigma$ by continuity and relatively open by the local graph property. Since each endpoint is joined to $p_0$ by the lifted path, the graph is precisely the component of $p_0$.
\end{proof}

\subsection{Gaussian averages at all scales}
Return to the six-row set $K$ in \eqref{defK}. Let $\gamma_r(z)=(2\pi r^2)^{-1}\exp(-|z|^2/(2r^2))$ and write $B(x,r)=(\gamma_r*Dv)(x)$. For a Lipschitz map $v\colon\R^2\to\C^3$ we assume that for some constant matrix $A$
\begin{equation}\label{finite}
 \|d_K(Dv)\|_\infty\le\delta,\qquad
 \lim_{R\to\infty}\fint_{B_R}|Dv-A|\dx=0 .
\end{equation}
The second condition holds in particular if $Dv-A\in\mathrm L^1(\R^2)$. Put $h=|Dv-A|$. For each $a>0$ the centered maximal operator satisfies
\begin{equation}\label{sparse}
 |B_R\cap\{\mathcal Mh>a\}|=o(R^2).
\end{equation}
Indeed, for centers in $B_R$, averages over balls of radii $t\ge R$ are bounded by $4\sup_{s\ge 2R}\fint_{B_s}h\dx=o(1)$. For smaller radii apply the weak $(1,1)$ estimate to $h\boldsymbol1_{B_{2R}}$. Also $B(x,r)\to A$ and $rD_xB(x,r)\to0$ as $r\to\infty$ at fixed $x$. To see this, integrate $Dv(x+r\,\cdot\,)-A$ against the unit Gaussian and its derivatives, using \eqref{finite} on fixed balls and boundedness on the tails.

Denote the first entry of the first complex row of $B$ by $f_1$ and the second entry of its second complex row by $f_2$. We use the scalar quantity
\[
 m(x,r)=r|\partial_1 f_1(x,r)|.
\]
The factor $r$ makes $m$ invariant under the simultaneous rescaling of position and radius in \eqref{normalize}. For an affine map $m=0$. For \eqref{exacts} we have
\begin{equation}\label{gaussian}
 (f_1,f_2)= e^{-k^2r^2/2}(a,b),\qquad
 m(x,r)=|k|r e^{-k^2r^2/2}.
\end{equation}

\begin{prop}\label{small}
For each $\eta>0$ there is a $\delta>0$ such that every Lipschitz map satisfying \eqref{finite} obeys
\begin{equation}\label{smallest}
 \sup_{x\in\R^2,\ r>0}
 \big\{d_K(B(x,r))+r|D_x B(x,r)|\big\}<\eta .
\end{equation}
\end{prop}
\begin{proof}
For a wave we can recognize the scale $|k|r=2$ by the value of $m$ and the sign of its derivative in $r$. Accordingly put $\alpha=2e^{-2}$ and consider
\[
 \Sigma=\{(x,r):m(x,r)=\alpha,\ \partial_r m(x,r)\le0\}.
\]
The set is relatively closed since $m$ is smooth near its positive level $\alpha$. In the next two displays the spatial derivatives are taken at \emph{fixed} $r$. As $\delta\downarrow0$, uniformly over the maps in \eqref{finite} and the points of $\Sigma$, we have for some sign $\sigma=\sigma(x,r)$
\begin{align}
 r\partial_r m&=-3\alpha+o(1),& rD_xm&=o(1),&
 |f_1|,|f_2|&=e^{-2}+o(1),\label{cross}\\
 rD_x(\arg f_1,\arg f_2)&=2\sigma I+o(1),&
 r\partial_r(\arg f_1,\arg f_2)&=o(1) .\label{cross2}
\end{align}
Indeed, otherwise choose a sequence with $\delta_j\downarrow0$ and normalize at the exceptional pairs $(p_j,r_j)$ by \eqref{normalize}. The Gaussian average for the normalized map is $B_j(p_j+r_jz,r_j s)$ at position $z$ and scale $s$, and its scalar quantity is $m_j(p_j+r_jz,r_j s)$. At $(0,1)$ the limiting map must satisfy the two defining conditions of $\Sigma$. By Lemma~\ref{classification} and \eqref{gaussian} it is a wave of frequency $2$ or $-2$, since $s e^{-s^2/2}$ is strictly decreasing for $s>1$. Differentiation gives \eqref{cross}--\eqref{cross2}. This also proves uniformity without making any assumption on $r$.

For small $\delta$ the implicit function theorem gives smooth graph charts with $|Dr|=o(1)$. Restrict $(\arg f_1,\arg f_2)$ to these graphs. Write $\theta=(\arg f_1,\arg f_2)$ locally and $\Theta(x)=\theta(x,r(x))$. Then
\[
 r D_x\Theta=rD_x\theta+(r\partial_r\theta)\otimes Dr=2\sigma I+o(1).
\]
This gives \eqref{phasebound} with $\lambda=2$. The two alternatives are separated, so the sign is locally constant. The projection of $\Sigma$ omits points of the plane. Indeed
\[
 m(x,r)\le C\mathcal M(|Dv-A|)(x)
\]
by the zero integral of $\partial_1\gamma_r$ and the integrable radial majorant for $r|D\gamma_r|$. By \eqref{sparse} the projected set has density zero at infinity. Lemma~\ref{inverselemma} implies $\Sigma=\varnothing$.

For each $x$, $m(x,r)\to0$ as $r\to\infty$ by \eqref{finite}. Thus $m<\alpha$ everywhere, since a value at least $\alpha$ would give a last point of equality with nonpositive derivative. For any sequence in \eqref{finite} with $\delta\downarrow0$, every limit of \eqref{normalize} satisfies $m\le\alpha$ at every positive radius. A nonconstant wave is impossible since its maximum in \eqref{gaussian} is $e^{-1/2}>\alpha$. All such limits are affine with gradient in $K$. If \eqref{smallest} failed along this sequence, we could normalize at pairs where the expression in braces is at least $\eta/2$. For the limiting affine map this expression vanishes at $(0,1)$, a contradiction.
\end{proof}

\subsection{The counterexample in six rows}
Take $Q=(0,1)^2$ and $\chi_j\in\mathrm C^\infty_c(Q)$ between zero and one, equal to one on $\{x\in Q:\dist(x,\partial Q)>2j^{-1/2}\}$, with $|D\chi_j|\le C\sqrt j$. Set
\begin{equation}\label{example}
 u_j(x)=j^{-1}\chi_j(x)W(jx).
\end{equation}
Since $W$ and $DW$ are bounded, $u_j\to0$ uniformly and the cutoff term $j^{-1}W(jx)\otimes D\chi_j$ is $O(j^{-1/2})$ in supremum norm. The gradients are uniformly bounded and belong to $H\subset K$ except in a set of area $O(j^{-1/2})$, proving \eqref{mean} for both targets.

We shall need a lower bound for the measure of the set where the gradient changes inside $Q$, even if the competitor is allowed to change freely outside $Q$ subject to the condition at infinity. There exist $\epsilon_0,c_0>0$ such that, for all large $j$ and all Lipschitz maps $v$,
\begin{equation}\label{cellchange}
 \|d_K(Dv)\|_\infty\le\epsilon_0,\qquad
 \lim_{R\to\infty}\fint_{B_R}|Dv|\dx=0
 \quad\Longrightarrow\quad
 |Q\cap\{Dv\ne Du_j\}|\ge c_0 .
\end{equation}
Otherwise, along a subsequence there are such maps $v_j$ with the mean at infinity zero, $\|d_K(Dv_j)\|_\infty\to0$ and $|E_j|\to0$ for $E_j=Q\cap\{Dv_j\ne Du_j\}$. In the middle half of $Q$ we can choose $p_j$ so that
\begin{equation}\label{average}
 \int_{\R^2} e^{-|z|}\boldsymbol1_{E_j}(p_j+z/j)\dd z\longrightarrow0 .
\end{equation}
Indeed integration over the centers gives an upper bound $C|E_j|$. For every fixed $R>0$ the measure of $\{z\in B_R:p_j+z/j\in E_j\}$ tends to zero, and $p_j+B_R/j$ lies where $\chi_j=1$ for large $j$. At scale $1/j$ the gradients of the normalized maps \eqref{normalize} therefore differ in $\mathrm L^1_{\loc}$ from $DW(jp_j+\,\cdot\,)$ by a quantity tending to zero. A subsequence of the phases converges on the torus. This gives a nonconstant wave as a limit in \eqref{normalize}, contrary to Proposition~\ref{small}. This proves \eqref{cellchange}. If $|\{v\ne u_j\}|<\infty$, then $Dv$ vanishes almost everywhere off $Q\cup\{v\ne u_j\}$ by locality of weak derivatives. Hence the mean condition holds and \eqref{cellchange} implies Theorem~\ref{failure} for six rows.

For the disconnected target $H$ one can say more. Under \eqref{finite} with $A=0$ and $H$ in place of $K$, $B(x,r)$ stays uniformly close to $H$ as $\delta\downarrow0$, by the same proof since all affine limits have gradient in $H$. For fixed $x$, $B(x,r)$ tends to zero as $r\to\infty$. Continuity in $r$ prevents it from entering a small neighborhood of $\tor$. Letting $r\downarrow0$ at Lebesgue points places $Dv$ in the component near zero. Since $d_H(Dv)\le\delta$ and $|X|=2$ on $\tor$, this gives $|Dv|\le\delta$ almost everywhere for all sufficiently small $\delta$. In particular no bounded annulus can join even one disk carrying the wave to a constant exterior while keeping the gradient in $H_\delta$.

For the connected set $K$ it is important to specify what is excluded. A small disk carrying part of a wave is possible at positive tolerance. For example, take $A=DW(0)$ and a smooth cutoff $\chi$ supported in $B_2$ and equal to one on $B_1$. For $h>0$ and $L_0>1$ let $s=1$ on $B_{2h}$ and $s(x)=(1-L_0^{-1}\log(|x|/(2h)))_+$ outside. Then
\[
 v(x)=M(s(x),s(x),s(x)^2)x+
 \chi(x/h)\big(W(x)-W(0)-Ax\big)
\]
is compactly supported, $Dv=DW$ on $B_h$ and $\|d_K(Dv)\|_\infty\le C(h+L_0^{-1})$. Indeed on $B_{2h}$ use Taylor's formula and outside use $|x||Ds|\le L_0^{-1}$. The normalized gradient on the shrinking disk tends to a constant. Proposition~\ref{small} excludes a \emph{nonconstant} limiting wave at any choice of scales as the tolerance tends to zero.

\section{The heat flow and failure of quasiconvex surgery}\label{heat}

To prove Theorem~\ref{surgery} in six rows we shall use both estimates in \eqref{smallest}. The first keeps the averaged gradient in a region where the Hessian is positive on rank-one matrices. The second allows us to freeze this Hessian on balls of radius comparable to the averaging scale.

In their proof of quasiconvexity for the Dacorogna--Marcellini integrand, Bruno and Pasqualotto~\cite[Section~2, Lemma~3]{BP} evolve the test map by the componentwise heat flow and show that the relative energy is nonincreasing. We use their differentiation formula in the integrated form \eqref{flow} below. It suffices here to obtain a lower bound for the second variation after integration in time.

\begin{lemma}\label{heatlemma}
Let $P$ be $\mathrm C^2$ on matrix space and let $v(x)=Ax+\varphi(x)$, where $\varphi$ is a compactly supported Lipschitz map on $\R^n$. Set $w_t=e^{t\Delta}D\varphi$ and $H_t(x)=D^2P(A+w_t(x))$. Suppose $|A|+\|D\varphi\|_\infty\le M$ and, for all $x\in\R^n$ and $t>0$,
\begin{equation}\label{lh}
 H_t(x)[a\otimes b,a\otimes b]\ge\lambda |a|^2|b|^2
 \qquad(a\in\R^N,\ b\in\R^n)
\end{equation}
with $\lambda>0$. There is $\eta>0$ depending only on $P,M,\lambda,n,N$ such that
\begin{equation}\label{heatbound}
 \sup_{t>0}\sqrt t\,\|Dw_t\|_\infty\le\eta
 \quad\Longrightarrow\quad
 \int_{\R^n}\big[P(Dv)-P(A)\big]\dx
 \ge \tfrac{\lambda}{4}\int_{\R^n}|D\varphi|^2\dx .
\end{equation}
\end{lemma}
\begin{proof}
Put $E=\|D\varphi\|_2^2$. The heat equation gives
\begin{align}
 \int_{\R^n}\big[P(Dv)-P(A)\big]\dx
 &=\int_0^\infty\int_{\R^n}\sum_{j=1}^n
 H_t[\partial_j w_t,\partial_j w_t]\dx\dt,\label{flow}\\
 \int_0^\infty\|Dw_t\|_2^2\dt&=\tfrac12 E .\label{heat-energy}
\end{align}
For the first identity differentiate the integral of $P(A+w_t)-P(A)-DP(A):w_t$ and integrate by parts. Indeed $w_t\to D\varphi$ in $\mathrm L^2$ as $t\downarrow0$ and $w_t\to0$ in $\mathrm L^2$ as $t\to\infty$. The difference of the remainders at $w$ and $\widetilde w$ is bounded by $C(|w|+|\widetilde w|)|w-\widetilde w|$ in the range considered. This justifies both endpoints. The linear term integrates to zero. The same energy identity for the squared norm gives \eqref{heat-energy}.

Localizing at radius $R\sqrt t$ will introduce a term proportional to $t^{-1}\|w_t\|_2^2$, which need not be integrable at zero. We therefore subtract a more diffuse average. For $L>1$ let $z_t=w_t-w_{Lt}$. We have
\begin{equation}\label{low}
 \int_0^\infty\|Dw_{Lt}\|_2^2\dt=\frac{E}{2L},\qquad
 \int_0^\infty\|z_t\|_2^2\frac{\dt}{t}
 =E\int_0^\infty(e^{-s}-e^{-Ls})^2\frac{\dd s}{s}=C_L E .
\end{equation}
For the second formula use Plancherel and set $s=t|\xi|^2$ for $\xi\ne0$, using the Fourier symbol $-|\xi|^2$ of $\Delta$. The integral defining $C_L$ is finite. We keep $H_t$ evaluated at $A+w_t$. Replacing only the two arguments $\partial_j w_t$ by $\partial_j z_t$ in \eqref{flow} costs at most
\[
 C\int_0^\infty\|Dw_{Lt}\|_2\big(\|Dw_t\|_2+\|Dz_t\|_2\big)\dt
 \le C L^{-1/2} E
\]
by \eqref{heat-energy}, \eqref{low} and Cauchy--Schwarz. Here $C$ is independent of $L,R,\eta$. Also $\int_0^\infty\|Dz_t\|_2^2\dt\ge (1-L^{-1/2})^2E/2$.

For fixed $t$ take a smooth, locally finite partition $\sum_i\chi_i^2=1$ subordinate to balls of radii $R\sqrt t$ with $\sum_i|D\chi_i|^2\le C/(R^2t)$. Such a partition is obtained by translation and dilation of a fixed partition on a lattice. On each ball $H_t$ differs from its value at the center by at most $\omega(2R\eta)$, with $\omega$ a modulus of continuity of $D^2P$ on the closed ball of radius $M$. By Plancherel the constant form at the center is bounded below on gradients, after integration, by $\lambda$ times their squared $\mathrm L^2$ norm. Here we use \eqref{lh} on each Fourier mode. For $u=z_te_j$ we have $Du=\partial_j z_t$ since $z_t$ is the gradient of $(e^{t\Delta}-e^{Lt\Delta})\varphi$. The pointwise identity
\begin{equation}\label{partition-id}
 \sum_i H_t[D(\chi_i u),D(\chi_i u)]
 = H_t[Du,Du]+\sum_i H_t[u\otimes D\chi_i,u\otimes D\chi_i]
\end{equation}
follows from $\sum_i\chi_i D\chi_i=0$. Freezing on each ball as above and using the identity also for the squared norm gives, when $\omega(2R\eta)<\lambda$,
\[
 \int H_t[Du,Du]\dx
 \ge(\lambda-\omega(2R\eta))\|Du\|_2^2-\frac{C}{R^2t}\|u\|_2^2 .
\]
Summing in $j$ and integrating in $t$, the right side of \eqref{flow} is bounded below by
\[
 \left(\tfrac12(\lambda-\omega(2R\eta))(1-L^{-1/2})^2
       -CL^{-1/2}-CC_L/R^2\right)E .
\]
Choose $L$ large, then $R$ large and finally $\eta$ small to make the coefficient at least $\lambda/4$.
\end{proof}

We record a consequence of the localization argument for use in Section~\ref{corner-surgery}. The identities \eqref{flow}--\eqref{low} hold without either the rank-one bound or the smallness condition. Suppose that for some $\mu>0$ and every $t>0$ one has on each ball of radius $R\sqrt t$
\[
 \int H_t[Dq,Dq]\dx\ge\mu\|Dq\|_2^2
\]
for all $\mathrm W^{1,2}$ maps $q$ supported there. Then \eqref{partition-id} gives, for unrestricted $q\in\mathrm W^{1,2}(\R^n,\R^N)$,
\begin{equation}\label{local-heat}
 \int H_t[Dq,Dq]\dx\ge\mu\|Dq\|_2^2-\frac{C}{R^2t}\|q\|_2^2 .
\end{equation}
Consequently for any $\ell>1$, using $L=\ell$ in \eqref{low}, we have
\begin{equation}\label{heat-final}
 \int_{\R^n}[P(Dv)-P(A)]\dx\ge
 \left(\tfrac{\mu}{2}(1-\ell^{-1/2})^2-C\ell^{-1/2}-CC_\ell/R^2\right)E .
\end{equation}
For fixed $\mu$ and a fixed bound on $H_t$, the constant $C$ is independent of $R\ge1$ and $\ell$. Thus one can fix $\ell$ and $R$ before verifying the ball estimate.

\begin{proof}[Proof of Theorem~\ref{surgery} in six rows]
Write $X_i$ for the complex rows of $X\in\R^{6\times2}$ and set $a=X_{11}$, $b=X_{22}$, $c=X_{31}$ in this notation. Take
\begin{equation}\label{poly-wave}
 P(X)=\dist(X,L)^2+|\det(X_1,X_2)-c|^2+
 |a-b+\det(\bar X_1,X_3)+\det(\bar X_2,X_3)|^2 .
\end{equation}
Thus $P$ is polyconvex and vanishes on $K$. Its Hessian is strictly positive on nonzero rank-one matrices at every point of $K$. Indeed, at a zero of a sum of squares its Hessian evaluates to twice the sum of squares of the linearizations. The first term detects all directions outside $L$. A real rank-one matrix in $L$ has at most one nonzero entry among its three parameters $(\dot a,\dot b,\dot c)$, since the three row directions are pairwise independent. When $a,b$ are nonzero, $b\dot a+a\dot b-\dot c$ then detects every nonzero such matrix. At the origin one has the two linearizations $-\dot c$ and $\dot a-\dot b$. Compactness of $K$ and of the set of rank-one matrices of norm one gives a uniform lower bound $\lambda>0$ as in \eqref{lh} throughout some $K_\rho$, $\rho>0$.

Let $U=\{d_K<\delta\}$. For a test map $\varphi$ as in \eqref{local-qc}, extend $\varphi$ by zero and apply Proposition~\ref{small} to $v=Ax+\varphi$. We may take $M=3(1+\max_K|X|)$ for $\delta\le1$. Fix $\eta$ as in Lemma~\ref{heatlemma} for this $M$ and $\lambda$. In Proposition~\ref{small} use $\min(\rho,\eta)$ as tolerance and take $\delta$ correspondingly small. Since
\[
 A+w_t=B(\cdot,\sqrt{2t}),\qquad
 \sqrt t\,Dw_t=\frac{r}{\sqrt2}D_x B(\cdot,r)\quad(r=\sqrt{2t}),
\]
both hypotheses of Lemma~\ref{heatlemma} hold uniformly in the test map. We have proved
\[
 \int_Q [P(A+D\varphi)-P(A)]\dx\ge\tfrac{\lambda}{4}\int_Q|D\varphi|^2\dx.
\]
Take $\F(X)=P(X)-\lambda|X|^2/8$ and $c=\lambda/8$. Since $\int_Q (|A+D\varphi|^2-|A|^2)\dx=\int_Q|D\varphi|^2\dx$, the integrand $\F-c|\cdot|^2$ is quasiconvex in $U$. This neighborhood is connected since $K$ is connected. Now $\F(0)=0$ and $\F=-\lambda/2$ on $\tor$, since $|X|^2=4$ there. Every finite global quasiconvex integrand $\G$ satisfies
\[
 \G(0)\le\fint_{(0,2\pi)^2}\G(DW)\dx .
\]
Indeed cut off the periodic perturbation in a boundary strip of fixed width on successively larger squares. The gradients remain bounded and $\G$ is locally bounded by rank-one convexity. If $d=\sup_K|\G-\F|$, the displayed inequality gives $-d\le-\lambda/2+d$, hence $d\ge\lambda/4$.
\end{proof}

\subsection{Affine traces and the choice of generating sequence}\label{generation}
The estimate in the six-row proof of Theorem~\ref{surgery} gives a rigidity statement. Here $K$ is the six-row set \eqref{defK} and $P$ is the polynomial in \eqref{poly-wave}.

\begin{cor}\label{trace-rigidity}
There exist $s,C>0$ such that if $v$ is Lipschitz on a cube $Q$ with trace $Ax+b$ and $Dv\in K_s$ almost everywhere, then
\begin{equation}\label{trace-estimate}
 \int_Q |Dv-A|^2\dx\le C\int_Q d_K(Dv)^2\dx .
\end{equation}
\end{cor}
\begin{proof}
Choose $s>0$ so small that $E=(K_s)^{\pc}\subset U$. Indeed the decreasing compact hulls have intersection $K$ by separation. The identities $\fint_Q T(Dv)\dx=T(A)$ for the minors imply $A\in E$. Extend $v-Ax-b$ by zero to a larger cube and apply the estimate for $P$ at $A$. As $P\ge0$ and $P=DP=0$ on $K$, we have
\[
 \frac{\lambda}{4}\int_Q|Dv-A|^2\dx
 \le\int_Q[P(Dv)-P(A)]\dx
 \le C\int_Q d_K(Dv)^2\dx ,
\]
where the last inequality follows by Taylor's formula at a nearest point of $K$.
\end{proof}

Thus a homogeneous gradient Young measure generated with affine traces and uniformly vanishing distance to $K$ must be a point mass. Indeed the linear parts of the traces converge to the barycenter by averaging the gradients, and \eqref{trace-estimate} gives strong convergence in $\mathrm L^2$.

Let $\nu$ be the law of $DW$ on one period with normalized area measure. Its barycenter is zero. Periodic averaging and the vanishing area of the boundary strips show that the maps $u_j$ in \eqref{example} generate $\nu$ homogeneously on $Q=(0,1)^2$. In other words, $f(Du_j)$ converges weakly star in $\mathrm L^\infty(Q)$ to the constant $\int f\dd\nu$ for every continuous $f$.

The $u_j$ have zero trace and satisfy \eqref{mean}. Since $\nu$ is not a point mass, no sequence generating $\nu$ with affine traces can satisfy $\|d_K(Dv_j)\|_\infty\to0$. Yet $W(2\pi jx)/(2\pi j)$ gives periodic generators with gradients exactly in $\tor$. The cutoff that relates periodic test maps and test maps with zero trace on the whole matrix space need not preserve a prescribed neighborhood of $K$.

There is also a consequence for extended-valued integrands. Take $E=(K_s)^{\pc}\subset U$ as in the proof of Corollary~\ref{trace-rigidity}. The lower semicontinuous function equal to $\F$ on $E$ and $+\infty$ off $E$ satisfies the quasiconvexity inequality for all Lipschitz perturbations with zero trace. Indeed if the integral on the right of the quasiconvexity inequality is finite, $A+D\varphi\in E$ almost everywhere. The identities $\fint_Q T(A+D\varphi)\dx=T(A)$ for the minors and polyconvexity of $E$ put $A$ in $E$. Hence \eqref{local-qc} applies by zero extension to a larger cube. Yet this function fails Jensen's inequality for $\nu$, so it cannot be the increasing limit of finite quasiconvex functions, by monotone convergence on $K$ after subtraction of the first function.

\section{Reduction to five rows}\label{five}

We now project the six-row torus onto five rows. To repeat the continuation argument it suffices to recognize the waves among exact solutions sufficiently close to them. We shall do this using just the real parts of the three complex entries.

\subsection{The projected set}\label{projected}
Write $a=u+i\alpha$, $b=v+i\beta$, $c=w+i\gamma$. Apply the real linear map $(a,b,c)\mapsto(u,v,w,\alpha-\gamma,\beta-\gamma)$ to the columns of $M(a,b,c)$. This gives the linear parametrization
\[
 X=\begin{pmatrix}
 u&0\\0&v\\w&w\\\alpha-\gamma&-\gamma\\-\gamma&\beta-\gamma
 \end{pmatrix},\qquad
 S(u,v,w)=\begin{pmatrix}1&u&w\\u&1&v\\w&v&1\end{pmatrix}.
\]
It is injective on the space $L$. Put $\Phi=\det S=1-u^2-v^2-w^2+2uvw$ and $R=uv+uw+vw-u-v-w$. Define $\widehat K$ by the displayed form of $X$, $|a|,|b|,|c|\le1$, $S\ge0$ in the sense of quadratic forms, and
\begin{equation}\label{fiveeq}
 u\beta+v\alpha=\gamma,\quad u\gamma-w\alpha=\beta,\quad
 v\gamma-w\beta=\alpha,\quad R=\alpha\beta-\alpha\gamma-\beta\gamma .
\end{equation}
This set contains zero and the projected torus. Indeed the first three identities come from the imaginary parts of $ab=c$, $\bar a c=b$, $\bar b c=a$, and the fourth from adding the real parts. For $a=e^{is}$, $b=e^{it}$ and $c=ab$, $S$ is the Gram matrix of three unit vectors of arguments $0,s,s+t$.

The set is compact and polyconvex. To check this let $m_{ij}$ denote the minor of rows $i,j$ of $X$. The left sides of the first three equations in \eqref{fiveeq} are respectively
\[
 m_{15}-m_{14}-m_{24}+m_{25},\qquad -m_{14}+m_{34},\qquad m_{25}-m_{35},
\]
and the last equation is $m_{12}+m_{13}-m_{23}-m_{45}=u+v+w$. Thus all four equations are affine in the minors. We next eliminate the imaginary parts. The first three equations form a homogeneous linear system for $(\alpha,\beta,\gamma)$ with coefficient matrix
\[
 \begin{pmatrix} v&u&-1\\-w&-1&u\\-1&-w&v\end{pmatrix}
 \quad\text{of determinant }\Phi.
\]
If $\Phi\ne0$, all three imaginary parts vanish and the last equation gives $R=0$. Thus
\begin{equation}\label{product}
 \Phi(u,v,w) R(u,v,w)=0 .
\end{equation}

We check path connectedness. When $\Phi=0$, the matrix $S$ has rank at most two and a planar Gram representation gives $(u,v,w)=(\cos s,\cos t,\cos(s+t))$. In the rank-one case all three moduli of these real entries equal one and the imaginary entries vanish. In the rank-two case the system in \eqref{fiveeq} has rank two, since rank less than two would imply $u^2=v^2=1$ by its minors and then $w=uv$. Its kernel is spanned by $(\sin s,\sin t,\sin(s+t))$. The imaginary triple is therefore this vector times a number $\theta$ with $|\theta|\le1$. The last equation becomes $R=\theta^2 R$. If $R=0$ we can move $\theta$ to one. Otherwise $\theta=\pm1$ and both choices lie on the projected torus, the negative sign corresponding to simultaneous conjugation.

For $\Phi>0$ the imaginary entries vanish. Consider the real locus $R=0$ with $S\ge0$. If $s=u+v+w$, $h=(u,v,w)$ and $\mathbf1=(1,1,1)$, then
\[
 |h-s\mathbf1/3|^2=2s^2/3-2s .
\]
Thus $s=3$, giving a point on the torus, or $s\le0$. For $s=-p<0$ move $p$ to zero while keeping the direction of $h-s\mathbf1/3$ fixed. At $0\le p'\le p$ the new triple is
\[
 h'=\lambda h+b_0\mathbf1,\qquad
 \lambda=\frac{\sqrt{p'(p'+3)}}{\sqrt{p(p+3)}},\qquad b_0=(\lambda p-p')/3 .
\]
Squaring gives $\lambda p\ge p'$ and $\lambda(p+3)\le p'+3$. Hence $b_0\ge0$ and $\lambda+b_0\le1$. Thus $h'$ is a convex combination of $h,\mathbf1,0$, so $S(h')\ge0$. At $s=0$ necessarily $h=0$. Thus the part with $s\le0$ is path connected and meets the projected torus at $(-1,-1,1)$.

\subsection{Isolation of the real parts}
For an exact entire gradient with values in $\widehat K$, the first three rows give $u=u(x_1)$, $v=v(x_2)$, $w=w(x_1+x_2)$. We call
\begin{equation}\label{cosine}
 (\cos(kx_1+s),\cos(kx_2+t),\cos(k(x_1+x_2)+s+t))
\end{equation}
a cosine triple of frequency $k>0$.

\begin{lemma}\label{isolation}
Suppose the real triples of entire $\widehat K$-gradients converge weakly star locally to \eqref{cosine}. For all sufficiently large indices they are cosine triples on the whole plane, up to null sets, with frequencies tending to $k$.
\end{lemma}
\begin{proof}
Write $(u_j,v_j,w_j)$ for the triples and $S_j=S(u_j,v_j,w_j)$. We first show strong convergence in $\mathrm L^2_{\loc}$. With $A=kx_1+s$ and $B=kx_2+t$ the limiting Gram matrix $S$ has rank two almost everywhere. A unit kernel vector $\zeta$ is obtained by normalizing
\[
 (\sin B,-\sin(A+B),\sin A).
\]
Its three components are nonzero almost everywhere. On every bounded ball $\Omega$ weak star convergence gives $\int_\Omega \zeta^{\mathsf T} S_j\zeta\dx\to0$. Since $0\le S_j\le3I$, we obtain $S_j\zeta\to0$ in $\mathrm L^2(\Omega)$. A symmetric matrix with zero diagonal annihilating such a $\zeta$ is zero, as the determinant of the system for its three entries has modulus $2|\zeta_1\zeta_2\zeta_3|$. From every subsequence we may therefore extract a further subsequence on which $S_j\to S$ almost everywhere. Indeed, where $S_j\zeta\to0$ each cluster point is uniquely determined by the kernel condition and the fixed diagonal. Boundedness gives the strong convergence. Integrating on rectangles in the corresponding coordinates gives strong $\mathrm L^2$ convergence of the one-variable functions on bounded intervals.

We use the following uniqueness observation. If for some $U,s$ one has
\[
 (\Phi R)(U,\cos t,\cos(t+s))=0
\]
for almost every $t$ in a nonempty interval, where $\Phi R$ denotes the product in \eqref{product}, then $U=\cos s$. The coefficient of $\cos(2t+s)$ in $R$ is $1/2$, whereas
\[
 \Phi=-(U-\cos s)(U-\cos(2t+s))
\]
on this triple. The two factors of the product in \eqref{product} are trigonometric polynomials, so one must vanish identically, necessarily $\Phi$. The assertion is symmetric in the entries and one may use $\cos(s-t)$ in place of $\cos(t+s)$ by changing $t$ to $-t$.

We claim that the convergence is strong in $\mathrm L^\infty_{\loc}$. Otherwise take, for example, points $x_j\to x$ in a fixed bounded interval with $u_j(x_j)\to U\ne\cos(kx+s)$, chosen where \eqref{product} holds for almost every second variable. Then $w_j(x_j+\,\cdot\,)$ converges strongly on bounded intervals to $w(x+\,\cdot\,)$ by translation continuity. Passing to the limit in \eqref{product} contradicts the observation. The argument for $v_j$ is identical, and for $w_j$ fix the sum of the variables.

Choose bounded open intervals $I,J$ so small that on the closed rectangle all three limiting sines are nonzero and $R$ is bounded away from zero. Such a choice is possible by the second harmonic just computed. For large $j$, $\Phi=0$ almost everywhere there. Choose continuous inverse branches of cosine on neighborhoods of the three limiting ranges, with values near the respective limiting angles on $I,J,I+J$. Denote their compositions with $u_j,v_j,w_j$ by $s_j,t_j,q_j$. The identity $\Phi=0$ then reads
\[
 s_j(x)+t_j(y)=q_j(x+y)
 \quad\text{for a.e. }(x,y)\in I\times J.
\]
Indeed the two choices for the last cosine are the cosine of the sum and of the difference, separated by twice the product of the first two sines in modulus. The branches fix the sign and the multiple of $2\pi$. Applying $\partial_x-\partial_y$ in distributions gives $s'_j(x)=t'_j(y)$ on the product, so both sides are constant, say $k_j$. The identity gives the same slope for $q_j$ and fixes its intercept as the sum of the other two. Convergence of the phases in $\mathrm L^\infty$ gives $k_j\to k$, in particular $k_j>0$ for large $j$.

It remains to show that the same frequency and phases work on the whole plane. We use \eqref{product}, which is available even where $R=0$. For almost every $x\in I+J-J$ we may vary $y$ on the nonempty interval $J\cap(I+J-x)$ to determine $u_j(x)$. Likewise one extends $v_j$ to $I+J-I$. For almost every $z$ in the sum of the enlarged intervals, vary $x$ with $y=z-x$. The two known angles have fixed sum, so the version with $\cos(s-t)$ determines $w_j(z)$. Each application is justified by Fubini's theorem. The centers of $I,J$ are unchanged and their lengths go from $(a,b)$ to $(a+2b,b+2a)$. Iteration exhausts the line.
\end{proof}

\subsection{Continuation at the isolated profiles}
We use the first derivative to recover a phase from its cosine, and the second derivative to select the scale independently of the phases. For a Lipschitz map $V$ with $\|d_{\widehat K}(DV)\|_\infty\le\delta\le1$ put $U_1=\gamma_r*(DV)_{11}$, $U_2=\gamma_r*(DV)_{22}$, and set
\[
 m=r^2\big((\partial_1 U_1)^2-U_1\partial_{11}U_1\big),\qquad
 Z_\ell=U_\ell-\tfrac{ir}{2}\partial_\ell U_\ell\quad(\ell=1,2).
\]
For \eqref{cosine}, writing $A_1=kx_1+s$ and $A_2=kx_2+t$, we have
\[
 m=(kr)^2 e^{-(kr)^2},\qquad
 Z_\ell=e^{-(kr)^2/2}\big(\cos A_\ell+i(kr/2)\sin A_\ell\big).
\]
Thus at $kr=2$, with $\alpha=4e^{-4}$,
\begin{equation}\label{fivecross}
 m=\alpha,\quad r\partial_r m=-6\alpha,\quad D_xm=0,\qquad
 rD_x(\arg Z_1,\arg Z_2)=2I .
\end{equation}

We must distinguish crossings close to \eqref{cosine} from those due to other solutions of the inclusion. Use a metric for weak star convergence of triples in a fixed bounded ball of $\mathrm L^\infty(\R^2,\R^3)$, for instance the sum of $2^{-l}$ times absolute differences of pairings with a countable dense set in the unit ball of $\mathrm L^1(\R^2,\R^3)$. Let $d(x,r)$ be the distance to the compact family of cosine triples of frequency two, for the three observed entries of $DV(x+r\,\cdot\,)$, namely entries $11,22,31$. This distance is continuous in $(x,r)$ by continuity of translations and dilations in $\mathrm L^1$. For the map normalized at $(x,r)$ as in \eqref{normalize}, the values of $d$ and $m$ at $(0,1)$ are precisely $d(x,r)$ and $m(x,r)$. For exact entire $\widehat K$-gradients with $m(0,1)=\alpha$, there is a number $b>0$ such that
\[
 d(0,1)\le 2b\quad\Longrightarrow\quad d(0,1)=0 .
\]
Otherwise a sequence of positive distances tending to zero would, by compactness of the phases and Lemma~\ref{isolation}, give exact cosine triples of frequencies converging to two. The equality $k^2e^{-k^2}=\alpha$ then forces $k=2$.

Suppose now that $\fint_{B_R}|DV|\dx\to0$ as $R\to\infty$, and set $\Sigma=\{m=\alpha,\ d\le b\}$. Uniformly on $\Sigma$ we have $d=o(1)$ as $\delta\downarrow0$. Indeed by \eqref{normalize} any limit at these points and scales is an exact entire solution with $m(0,1)=\alpha$ and $d(0,1)\le b$, hence $d(0,1)=0$. The mean condition at infinity is not required of the limit.

At each limiting profile \eqref{fivecross} holds in normalized coordinates. Smooth convergence of the averages therefore gives, uniformly on $\Sigma$ for small $\delta$,
\[
 d<b/2,\qquad r\partial_r m\le-3\alpha,\qquad
 r|D_xm|=o(1),\qquad |Z_\ell|\ge e^{-2}/2 .
\]
Thus $d\le b$ is inactive and the relatively closed set $\Sigma$ is locally a smooth graph with $|Dr|=o(1)$ by the implicit function theorem. The phases of $Z_\ell$ are defined there and satisfy \eqref{phasebound} with $\sigma=1$, $\lambda=2$. Indeed $r\partial_r\arg Z_\ell$ equals $\sin A_\ell\cos A_\ell$ at the limiting crossing and remains uniformly bounded, so its contribution after multiplication by $Dr$ is $o(1)$. The Gaussian bounds give $|m|\le C(\mathcal M(|DV|))^2$, so the projection omits points by \eqref{sparse} with $A=0$. Lemma~\ref{inverselemma} again gives $\Sigma=\varnothing$.

Let $\widehat W$ be the image of $W$ under the real linear map of Section~\ref{projected}. Use $\widehat W$ in place of $W$ in \eqref{example}. The gradients lie in $\widehat K$ off the cutoff layer and \eqref{mean} follows as before. If \eqref{cellchange} failed for this datum and $\widehat K$, we could choose $v_j$ and centers $p_j$ as in \eqref{average}. At scales $2/j$ the observed triples converge along a further subsequence to a cosine triple of frequency two. The functions $s\mapsto m_j(p_j,2s/j)$ computed from $v_j$ converge smoothly near $s=1$ to $4s^2 e^{-4s^2}$. By \eqref{fivecross} the limit crosses $\alpha$ strictly downwards at one. Thus there are $s_j\to1$ and $r_j=2s_j/j$ with $m_j(p_j,r_j)=\alpha$. Since the dilations by $s_j$ converge strongly to the identity on $\mathrm L^1$, the normalized profiles at $r_j$ converge weakly star to the same triple. Thus $d_j(p_j,r_j)<b$ for large $j$, contradicting emptiness of $\Sigma_j$.

This proves \eqref{cellchange} and hence the polyconvex assertion of Theorem~\ref{failure} for five rows. For $N\ge5$ and $n\ge2$ pad $\widehat K$ with zero rows and columns. This preserves polyconvexity and connectedness. For $n>2$ multiply the planar maps by cutoffs on the remaining unit cube, again with layer width $2j^{-1/2}$ and gradient bounded by $C\sqrt j$. This preserves \eqref{mean}. It suffices to consider competitors differing from the datum on a set of finite measure. For almost every choice of the remaining variables in the middle half-cube the planar datum is unchanged, apart from the zero rows, and the modification set on the slice has finite area. The first five components of the competitor satisfy the planar gradient bound. Their gradient vanishes almost everywhere off the union of the unit square and the modification set, so the mean condition in \eqref{cellchange} holds. By locality the modification set on the slice has area at least $c_0$. Integration over the middle half-cube gives the lower bound $2^{2-n}c_0$.

\section{Failure of truncation in four by two matrices}\label{four}

If we simply delete one of the last two rows of the preceding example, the projected waves admit a cutoff, as we show below. For the fourth component we take a wave in the direction $(1,-1)$. In the polyconvex hull of the new gradient range we can decrease the amplitudes continuously to zero. By requiring agreement with the range near just one corner we obtain a quasiconvex constraint for which the cutoff is impossible. We use this fact to prove Theorem~\ref{failure}. We determine the full quasiconvex hull in Section~\ref{fr:exacthull}.

\subsection{The four waves}
In Sections~\ref{four}--\ref{fr:quartic} we use $W,L,\tor,H,K$ for the four-row construction. We take $Q=(0,1)^2$ as the domain of the test maps and $Q_0=(-\pi,\pi)^2$ as the period cell.
Put
\begin{equation}\label{fr:waves}
 W(x)=(\sin x_1,\sin x_2,\sin(x_1+x_2),\sin(x_1-x_2)),\qquad
 X(u,v,w,z)=\begin{pmatrix}u&0\\0&v\\w&w\\z&-z\end{pmatrix}.
\end{equation}
Write $L$ for the range of $X$ and $\tor$ for the range of $DW$. The four row directions are pairwise independent. Thus each product of two distinct parameters is a nonzero constant multiple of a minor on $L$. In the box $|u|,|v|,|w|,|z|\le1$ the set $\tor$ is given by
\begin{equation}\label{fr:trig}
 w+z=2uv,\qquad S=1+wz-u^2-v^2=0 .
\end{equation}
Indeed $w,z$ are $uv\pm\sqrt{(1-u^2)(1-v^2)}$ in either order. These are precisely the two cosines of the sum and difference of angles with cosines $u,v$.

Let $H$ be the subset of this box in $L$ given by $w+z=2uv$ and $S\ge0$. For a fixed $\kappa\in(0,1)$ sufficiently close to one define
\begin{equation}\label{fr:K}
 K=\{X(u,v,w,z)\in H:u\le\kappa\ \text{or}\ v\le\kappa\ \text{or}\ S=0\}.
\end{equation}
Thus we require $S=0$ only when both $u$ and $v$ exceed $\kappa$. Clearly $K$ is compact and contains $\tor$ and zero. To check path connectedness, observe that
\begin{equation}\label{fr:damp}
 X_\lambda=X(\lambda u,\lambda v,\lambda^2w,\lambda^2z),\qquad 0\le\lambda\le1,
\end{equation}
belongs to $H$ for $X\in H$, since
\[
 S(X_\lambda)=\lambda^4S(X)+(1-\lambda^2)\big[1+\lambda^2-\lambda^2(u^2+v^2)\big]\ge0 .
\]
This path joins every point outside the open corner $u,v>\kappa$ to zero in $K$. The remaining points lie on the path connected set $\tor$, which meets the first part.

\subsection{Quasiconvexity at the corner}

We first prove a rigidity statement for measures on the larger set $H$. Write $\E$ and $\Var$ for expectation and variance with respect to the measure under consideration.

\begin{lemma}\label{fr:corner}
There is a $\kappa\in(0,1)$ such that every homogeneous gradient Young measure supported on $H$ with $U=\E u>\kappa$ and $V=\E v>\kappa$ is a point mass.
\end{lemma}
\begin{proof}
Any two distinct parameters have zero covariance, by applying Jensen's inequality to both signs of their minor. Projection onto the first two rows preserves the gradient Young measure property, since composition with that projection preserves quasiconvexity. This projection is supported on diagonal matrices. By M\"uller's theorem~\cite{Mdiag}, in the form recalled in~\cite[Theorem~2.3 and Appendix~A]{HKL}, it is a laminate.

Write $h=u-U$, $k=v-V$ and $d=1/8$. The one additional inequality we need is
\begin{equation}\label{fr:hinge}
 \E f(h,k)\ge0,\qquad
 f(h,k)=(h+d)_+(k+d)_+-d^2-d(h+k).
\end{equation}
To see this directly from the laminate property, approximate the positive part by smooth nonnegative convex functions $p$ with $0\le p'\le1$. On $\R^{2\times2}$ the function
\[
 Y\longmapsto p(Y_{11}-U+d)p(Y_{22}-V+d)+\tfrac12(Y_{12}^2+Y_{21}^2)
\]
is rank-one convex. In a rank-one direction $B$ the mixed term in its second derivative is bounded below by $-2|B_{11}B_{22}|=-2|B_{12}B_{21}|$. Passing to the limit in Jensen's inequality gives \eqref{fr:hinge}.

Consider now
\[
 q=(h+k)(w+z-2UV)+hk-2f(h,k).
\]
By the covariance identities and \eqref{fr:hinge}, $\E q\le0$. We claim that for $U,V$ sufficiently close to one,
\begin{equation}\label{fr:gap}
 q=2(h+k)(Vh+Uk+hk)+hk-2f(h,k)\ge c(h^2+k^2)
\end{equation}
throughout $-1\le U+h,V+k\le1$, with an absolute constant $c>0$.

First let $U=V=1$. Put $s=-h-k$ and $p_0=hk$, so $0\le s\le4$ and $0\le p_0\le s^2/4$. We have
\[
 q=2s^2+(1-2s)p_0-2f .
\]
If $h,k\ge-d$ then $f=p_0$. Otherwise $f=d(s-d)$. In both cases $f\le s^2/4$. Hence for $s\le3$ we have $q\ge3s^2/2-5p_0\ge s^2/4$. For $3\le s\le4$ we use $f\le s/8$ to get
\[
 q\ge(9-2s)s^2/4-s/4\ge s^2/6 .
\]
Near $h=k=0$ we have $f=hk$ for either sign of $h,k$. The quadratic part at $U=V=1$ is $2(h+k)^2-hk=\tfrac12(h^2+k^2)+\tfrac32(h+k)^2$, positive definite on the whole plane. Thus \eqref{fr:gap} holds uniformly in a neighborhood of the origin when $U,V$ are sufficiently close to one. Away from the origin it follows by compactness from the preceding bounds.

Consequently $u=U$ and $v=V$ almost surely. Now $w+z$ is constant and $w,z$ have zero covariance. This gives $\Var w=\Var z=0$.
\end{proof}

\begin{prop}\label{fr:hulls}
For $\kappa$ as in Lemma~\ref{fr:corner} we have
\[
 K=K^{\qc}\subsetneq K^{\pc}=\tor^{\pc}=H .
\]
\end{prop}
\begin{proof}
For $A\in K^{\qc}$ there is a homogeneous gradient Young measure on $K$ with barycenter $A$. Indeed, given finitely many quasiconvex $F_i$, the convex hull of the vectors $(F_i(Y)-F_i(A))_i$, $Y\in K$, meets the closed positive orthant. Otherwise strict separation gives a nonnegative linear combination of the $F_i$ contradicting $A\in K^{\qc}$. Compactness of the probabilities on $K$ gives a single probability satisfying all the Jensen inequalities. Affine functions determine its barycenter and the characterization of Kinderlehrer and Pedregal recalled in the introduction gives the assertion.

Any probability on $H$ preserving the minors has barycenter in $H$. Indeed the first equation in \eqref{fr:trig} is preserved and
\[
 S(\E X)=\E S(X)+\Var u+\Var v .
\]
If $A$ lies in the open corner $u,v>\kappa$, Lemma~\ref{fr:corner} shows that the measure on $K$ must be a point mass. Elsewhere $H$ already agrees with $K$. This proves quasiconvexity and also gives $K^{\pc}\subset H$ by the characterization of the polyconvex hull using convex combinations of the vectors of all minors, including the entries.

For the converse fix $w,z$. At these values the points of $\tor$ are the four choices, allowing coincidences,
\[
 u'+v'=\pm\sqrt{(1+w)(1+z)},\qquad
 u'-v'=\pm\sqrt{(1-w)(1-z)} .
\]
Indeed the two signs are independent and $|u'|,|v'|\le1$ by Cauchy--Schwarz. For $X(u,v,w,z)\in H$ we have $(u\pm v)^2=(1\pm w)(1\pm z)-S$. Thus $(u,v)$ lies in the rectangle spanned by these choices. Any convex combination giving $(u,v)$ preserves all the minors since $w,z$ are fixed and $u'v'=(w+z)/2=uv$ at every vertex. Finally $X(\lambda,\lambda,\lambda^2,\lambda^2)\in H\setminus K$ for $\kappa<\lambda<1$.
\end{proof}

\subsection{Entire solutions}

\begin{lemma}\label{fr:ode}
Let $V\colon\R^2\to\R^4$ be Lipschitz with $DV=X(u,v,w,z)\in K$ almost everywhere. Then $DV$ is constant, one of $u,v$ vanishes identically, or, for some $\omega>0$, $0<a,b\le1$ and $s,t,c\in\R$,
\begin{align}
 A&=\omega x_1+s,\qquad B=\omega x_2+t,\notag\\
 u&=a\cos A,\quad v=b\cos B,\quad
 w=ab\cos(A+B)+c,\quad z=ab\cos(A-B)-c .\label{fr:profile}
\end{align}
In the last case either $\min(a,b)\le\kappa$ (hence $ab\le\kappa$) or $a=b=1$ and $c=0$.
\end{lemma}
\begin{proof}
The curl equations give $u=u(x_1)$, $v=v(x_2)$, $w=w(x_1+x_2)$ and $z=z(x_1-x_2)$. Applying $\partial_{11}-\partial_{22}$ to $w+z=2uv$ gives
\[
 u''\otimes v=u\otimes v''
\]
in distributions. If neither factor vanishes identically, pairing in the second variable with a smooth compactly supported function having nonzero pairing with $v$ gives $u''=\lambda u$ and then $v''=\lambda v$ for the same real $\lambda$. Bounded solutions are constant or have the indicated cosine form. The expressions for $w,z$ follow from the independence of the variables $x_1+x_2,x_1-x_2$, which also gives constancy of $w,z$ in the constant case.

If $a,b>\kappa$, the phases with $u,v>\kappa$ contain an open rectangle. There $S=0$ almost everywhere and hence $S=0$ for all phases, by analyticity. Subtracting the identities at $(A,B)$ and $(A,-B)$ gives $4abc\sin A\sin B=0$. Thus $c=0$, and $A=B=\pi/2$ gives $1-a^2b^2=0$.
\end{proof}

We call \eqref{fr:profile} with $a=b=1$ and $c=0$ a \emph{unit wave}. The scalar quantity $m$ in Section~\ref{five} depends only on the first row. Here it would take the same values for a unit wave and for the solution $X(\cos A,0,0,0)$. We shall therefore use both of the first two rows.

\smallskip\noindent\emph{Compactness.}
Let $V_j\colon\R^2\to\R^4$ be Lipschitz with $\|d_K(DV_j)\|_\infty\to0$. Since $K=K^{\qc}$ by Proposition~\ref{fr:hulls}, the compactness observation following \eqref{normalize} applies. Thus every sequence of rescalings as in \eqref{normalize} has a subsequence converging locally uniformly to a solution of the inclusion in Lemma~\ref{fr:ode}. With $B_V(x,r)=(\gamma_r*DV)(x)$ as in Section~\ref{torus}, the Gaussian averages of the rescaled gradients converge locally smoothly in position and positive scale.

\subsection{A level at which both phases can be recovered}
Set $U_i=(B_V)_{ii}$ for $i=1,2$ and put
\begin{equation}\label{fr:quantity}
 m_i=r^2\big[(\partial_i U_i)^2-U_i\partial_{ii}U_i\big],\qquad m=m_1m_2 .
\end{equation}
Here $\partial_i$ denotes spatial differentiation. For the rescaling \eqref{normalize} the quantity $m$ transforms by $(x,r)\mapsto(p_j+r_jx,r_jr)$. On \eqref{fr:profile} the phase dependence cancels and
\begin{equation}\label{fr:level}
 m=(ab)^2 f(\omega r),\qquad f(s)=s^4e^{-2s^2}.
\end{equation}
In the other cases of Lemma~\ref{fr:ode} we have $m=0$. Fix $\tau>1$ sufficiently close to one that
\[
 \kappa^2e^{-2}<\alpha=f(\tau)<e^{-2}=\max_{s\ge0}f(s).
\]

\begin{prop}\label{fr:exclude}
For some $\delta>0$, every Lipschitz $V$ satisfying
\begin{equation}\label{fr:affine}
 \|d_K(DV)\|_\infty\le\delta,\qquad
 \lim_{R\to\infty}\fint_{B_R}|DV-A_0|\dx=0
 \quad\text{for some }A_0\in\R^{4\times2}
\end{equation}
has $m(x,r)<\alpha$ for every $x$ and $r>0$. In particular no limit of the gradients in \eqref{normalize} can be a unit wave for such maps with defects tending to zero.
\end{prop}
\begin{proof}
Consider the relatively closed set
\[
 \Sigma=\{(x,r)\in\R^2\times(0,\infty):m(x,r)=\alpha,\ \partial_r m(x,r)\le0\}.
\]
For an exact entire solution, a point in $\Sigma$ implies a unit wave and $\omega r=\tau$, by \eqref{fr:level}. There
\[
 r\partial_r m=4(1-\tau^2)\alpha<0,\qquad rD_xm=0 .
\]
For $i=1,2$ form the complex numbers
\[
 Z_i=U_i-\mathrm i(r/\tau)\partial_i U_i .
\]
For the unit wave these are $e^{-(\omega r)^2/2}(\cos A_i+\mathrm i(\omega r/\tau)\sin A_i)$ with $A_1=A$, $A_2=B$. At $\omega r=\tau$ their arguments are the two phases. At this scale the arguments $\Theta=(\arg Z_1,\arg Z_2)$ satisfy $r\partial_x\Theta=\tau I$ at fixed $r$, and $r\partial_r\arg Z_i=\sin A_i\cos A_i$.

For approximate solutions, uniformly on $\Sigma$ as the defect tends to zero, we have
\[
 r\partial_r m=4(1-\tau^2)\alpha+o(1),\qquad rD_xm=o(1),\qquad
 |Z_i|=e^{-\tau^2/2}+o(1).
\]
Also $r\partial_x\Theta=\tau I+o(1)$ and $r\partial_r\Theta$ is bounded. Otherwise normalize at offending points and scales as in \eqref{normalize}. The smooth convergence of the averages puts the limiting solution at $(0,1)$ on its descending level, where all the estimates follow from the calculation above. No condition at infinity is used in this step.

Thus for small enough $\delta$ the set $\Sigma$ is locally a smooth graph $r=r(x)$ with $Dr=-D_xm/\partial_r m=o(1)$. The phases give a smooth map $\Sigma\to(\R/2\pi\mathbb Z)^2$. In local lifts put $\Theta_*(x)=\Theta(x,r(x))$. Differentiation \emph{along the graph} gives $rD\Theta_*=r\partial_x\Theta+r\partial_r\Theta\otimes Dr$, whence
\begin{equation}\label{fr:inverse}
 \opn{rD\Theta_*-\tau I}\le\tau/4 .
\end{equation}
By Lemma~\ref{inverselemma}, every nonempty component of $\Sigma$ projects onto the plane. On the other hand, with $h=|DV-A_0|$ the cancellation and decay of the Gaussian derivatives give
\[
 r|\partial_i U_i|+r^2|\partial_{ii}U_i|\le C\mathcal M h(x),\qquad
 |m(x,r)|\le C\mathcal M h(x),
\]
using the uniform bounds on $DV,A_0$. By \eqref{sparse} the projection has density zero at infinity. Thus $\Sigma$ is empty. At each fixed $x$, $m(x,r)\to0$ as $r\to\infty$ by \eqref{fr:affine} and Gaussian decay. A value at least $\alpha$ would give a last point of equality with nonpositive derivative. Thus $m<\alpha$. The bound $m\le\alpha$ passes to every limit of rescaled gradients, whereas a unit wave gives $m=e^{-2}>\alpha$ at $\omega r=1$.
\end{proof}

\begin{proof}[Conclusion of the proof of Theorem~\ref{failure}]
Use \eqref{example} with the four-component map $W$ in \eqref{fr:waves}. The gradients lie in $\tor\cup\{0\}$ outside the boundary strip of area $O(j^{-1/2})$. Thus the maps are smooth, uniformly Lipschitz, supported in $Q$ and converge uniformly to zero, with \eqref{mean}. If \eqref{cellchange} failed for this sequence, the choice of centers in \eqref{average} would give maps $V_j$ satisfying the mean condition in \eqref{fr:affine} with $A_0=0$ and $\|d_K(DV_j)\|_\infty\to0$ such that
\[
 DV_j(p_j+\,\cdot\,/j)-DW(jp_j+\,\cdot\,)\longrightarrow0
 \quad\text{in }\mathrm L^1_{\loc} .
\]
Passing to a subsequence of the phases $jp_j$ modulo $2\pi\mathbb Z^2$ gives a unit wave, contrary to Proposition~\ref{fr:exclude}. It follows that \eqref{cellchange} holds for this four-row construction. If $|\{v\ne u_j\}|$ is finite, then $Dv$ vanishes almost everywhere off $Q\cup\{v\ne u_j\}$. Thus the condition at infinity in \eqref{cellchange} holds, giving $|\{v\ne u_j\}|\ge c_0$ by locality.

Padding the constraint with zero rows and columns preserves quasiconvexity. Indeed the zero entries are linear constraints and a quasiconvex function of the upper left block is quasiconvex by slicing. In higher dimensions we insert the cutoffs in the remaining variables and apply Fubini's theorem as at the end of Section~\ref{five}.
\end{proof}

\subsection{The distinction from the five-row construction}
For the present waves a polyconvex constraint containing $\tor$ necessarily contains $H$. In that case the maps
\[
 j^{-1}\big(\chi_j W_1(jx),\chi_j W_2(jx),
             \chi_j^2 W_3(jx),\chi_j^2 W_4(jx)\big)
\]
differ from $u_j$ only in the boundary strip and their gradients have distance $O(j^{-1/2})$ from $H$ by \eqref{fr:damp}. Thus these data do admit the modification in \eqref{desired} for every polyconvex constraint containing $\tor$.

There is also a reason for changing the waves. Suppose we keep the three cosine rows of Section~\ref{five} and just one linear combination of the two remaining rows. Simultaneous reversal of the phases preserves the cosine rows and reverses the fourth row. A segment in a rank-one direction therefore permits the fourth row to be reduced to zero. With this row zero the rank-one convex hull contains all triples $(u,v,w)$ satisfying
\[
 \begin{pmatrix}1&u&w\\u&1&v\\w&v&1\end{pmatrix}\ge0 .
\]
Indeed at fixed $v,w\in[-1,1]$ the endpoints $u=vw\pm\sqrt{(1-v^2)(1-w^2)}$ are cosine triples, and varying $u$ changes only the first row. The displayed condition is convex and contains the zero triple. Moving towards the boundary, one may therefore first cut off the fourth component of the periodic map and then the first three, in successive strips of width $j^{-1/2}$. The derivatives of the cutoffs again cost $O(j^{-1/2})$ for maps scaled by $1/j$. These maps therefore satisfy \eqref{desired} for the projected data and any compact quasiconvex set containing the projected gradient range.

\subsection{A single datum with infinite cost}
For each map in Theorem~\ref{failure} we can always take $v=0$ at finite cost. To obtain infinite cost we place a sequence of these maps on disjoint translates of the unit cube. By \eqref{cellchange} a modification on a set of finite measure would have to change a fixed positive fraction of each cube.

\begin{cor}\label{infinite-cost}
For the sets of Theorem~\ref{failure} there exists $\epsilon_*>0$ such that for every $\eta>0$ there is a smooth bounded Lipschitz map $u$ on $\R^n$, tending to zero at infinity, with
\[
 \int_{\R^n}d_K(Du)\dx<\eta,\qquad \cost_K(u,\epsilon_*)=+\infty .
\]
\end{cor}
\begin{proof}
First take $n=2$ and any of the constructions in Sections~\ref{torus}, \ref{five} and~\ref{four}. Let $\epsilon_*=\epsilon_0$ in \eqref{cellchange}. Choose $j_l\to\infty$ large enough that \eqref{cellchange} applies for every $j_l$ and the sum of the defect integrals is less than $\eta$. Put $x_l=3l e_1$ and
\[
 u(x)=\sum_{l\ge1} u_{j_l}(x-x_l).
\]
The supports lie in disjoint translates of $Q$. The asserted regularity and decay follow from the common gradient bound and uniform convergence of $u_j$ to zero. Since $0\in K$, the defect integrals add.

If an admissible $v$ changed $u$ on a set of finite measure, $Dv$ would vanish almost everywhere off this set and the translated squares. Only $O(1+R)$ squares meet $B_R$. Hence $\fint_{B_R}|Dv|\dx\to0$, also after any fixed translation. Applying \eqref{cellchange} on each translated square and using locality, we obtain $|\{v\ne u\}\cap(x_l+Q)|\ge c_0$ for every $l$, a contradiction.

For larger $N$ pad with zeros and project competitors onto the original rows. For $n>2$ use the cutoffs in the remaining variables as above, choosing $j_l$ so the full defect integrals are summable with sum less than $\eta$. On almost every slice in the middle half-cube a modification on a set of finite measure would give such a modification of the same sum of translated planar maps. This is impossible.
\end{proof}

\subsection{Solenoidal fields in two independent variables}
Let $K$ be any of the three planar targets just constructed. If $|\{Dv_j\ne Du_j\}|\to0$ and the distance bound in \eqref{cellchange} holds, then $Dv_j$ vanishes off a set of finite measure, up to a null set. Hence the mean condition holds as well, contradicting \eqref{cellchange}. This also excludes the corresponding truncation of divergence-free fields. Indeed take
\[
 J=\begin{pmatrix}0&-1\\1&0\end{pmatrix},\qquad S_j(x)=Du_j(J^{\mathsf T}x).
\]
These fields have zero row-wise divergence. If bounded solenoidal fields $T_j$ agreeing with $S_j$ off sets of measure tending to zero had $\|d_K(T_j)\|_\infty\to0$, then $T_j(J\,\cdot\,)$ would be row-wise curl-free and hence the gradient of a Lipschitz map on the plane. This contradicts the preceding argument.

The same change of independent variables gives the equivalence of divergence-quasiconvexity and Morrey quasiconvexity in $\R^{N\times2}$, as observed by Palombaro~\cite[after Theorem~1.3]{Pal}. In fact, for a smooth periodic field $S$ of mean zero and zero row-wise divergence, $S(J\,\cdot\,)$ is the gradient of a smooth periodic test map by Fourier series. Indeed each nonzero Fourier coefficient of a row of $S$ is perpendicular to its frequency $\xi$, hence parallel to the rotated frequency $J^{\mathsf T}\xi$. The converse follows by the inverse rotation. The square torus and its area measure are preserved, so the infimum over periodic solenoidal fields equals the infimum over gradients of periodic test maps for the same integrand at each matrix. For finite continuous integrands the inequality for periodic test maps is equivalent to \eqref{local-qc} on the whole space by cutoff and rescaling. No rotation of the constraint or the integrand is required.

\section{Quasiconvex surgery near the four waves}\label{corner-surgery}

We keep the constraint $K$ of \eqref{fr:K}. For the six-row example we could control the oscillation of the averaged gradient at every point and scale. Here we have such control only when the first two diagonal entries of the average are both close to one. We therefore perturb an integrand vanishing on $K$ by a polynomial which is small away from this corner. The same argument will then show how the affine boundary condition restricts the support of a limiting gradient distribution. For $Y\in\R^{4\times2}$ set
\begin{align*}
 g(Y)&=Y_{31}+Y_{41}-2(Y_{11}Y_{22}-Y_{12}Y_{21}),\\
 P(Y)&=\dist(Y,L)^2+g(Y)^2,\qquad
 b(Y)=\frac{(1+Y_{11})(1+Y_{22})}{4}.
\end{align*}

\begin{thm}\label{fr:surgery}
For every sufficiently large integer $p$, the polynomial
\begin{equation}\label{fr:polynomial}
 F(Y)=P(Y)-p^{-3}b(Y)^p+p^{-5}|Y|^2
\end{equation}
is strongly quasiconvex in some connected neighborhood $U=\{d_K<\delta\}$ of $K$. More precisely, for some $\beta>0$,
\begin{equation}\label{fr:strong}
 \int_Q [F(A+D\varphi)-F(A)]\dx\ge\beta\int_Q|D\varphi|^2\dx
\end{equation}
whenever $A\in U$ and $\varphi$ is a compactly supported Lipschitz map in $Q$ with $A+D\varphi\in U$ almost everywhere. Nevertheless $F|_K$ is not a uniform limit of restrictions of finite continuous globally quasiconvex functions.
\end{thm}
\begin{proof}
On the period cell $Q_0$ we have $P(DW)=0$, $\fint_{Q_0}|DW|^2\dx=3$ and
\[
 b(DW)=\cos^2(x_1/2)\cos^2(x_2/2),\qquad \fint_{Q_0} b(DW)^p\dx\ge c/p .
\]
For the last bound integrate on the square $|x_1|,|x_2|\le p^{-1/2}$, where $b(DW)^p$ has a positive lower bound independent of $p$. Hence for large $p$,
\[
 \fint_{Q_0}F(DW)\dx\le -cp^{-4}+3p^{-5}<-p^{-3}4^{-p}=F(0).
\]
The reverse inequality holds for every globally quasiconvex integrand, by cutting off $W$ in a strip of fixed width on expanding squares and passing to the limit. Since $\{0\}\cup\tor\subset K$, this proves the last assertion.

For \eqref{fr:strong} we use the differentiation formula of Bruno and Pasqualotto~\cite[Section~2, Lemma~3]{BP} in the integrated form \eqref{flow}. Here the averaged gradient may oscillate at the scale of averaging. We need to control this oscillation only where the first two diagonal entries are both close to one.

Extend $\varphi$ by zero and put $V(x)=Ax+\varphi(x)$,
\[
 w_t=e^{t\Delta}D\varphi,\qquad Y_t=A+w_t=B_V(\cdot,\sqrt{2t}),\qquad H_t=D^2F(Y_t).
\]
Fix $\kappa'=(1+\kappa)/2$. As $\delta\downarrow0$, uniformly in the test map $\varphi$, in $x$ and in $t>0$, we have
\begin{align}
 &\dist(Y_t(x),L)+|g(Y_t(x))|=o(1),\label{fr:gauss}\\
 &\sup_{|y-x|\le 2R\sqrt t}|Y_t(y)-Y_t(x)|=o_R(1)
 \quad\text{if }\min((Y_t(x))_{11},(Y_t(x))_{22})\ge\kappa' .\label{fr:osc}
\end{align}
Here $R$ is arbitrary and fixed. To prove \eqref{fr:gauss}, normalize at a putative violating sequence of points and scales $\sqrt{2t}$. The limit is an entire $K$-gradient. Its Gaussian averages lie in $L$ and satisfy $g=0$, since the Gaussian is a product and the first two parameters depend on separate variables. This proves \eqref{fr:gauss}. For \eqref{fr:osc} the same limit has both first diagonal averages at least $\kappa'$. A nonconstant solution in Lemma~\ref{fr:ode} with these averages must be a unit wave, since $a,b\ge\kappa'>\kappa$. Proposition~\ref{fr:exclude} rules this out as $DV=A$ off a compact set. Thus the limit is constant, and smooth convergence of the averages proves \eqref{fr:osc}.

Put $\nu=p^{-5}$ and take $\delta\le1/p$. On the range of $Y_t$ we have $|Y_t|\le4$ and both diagonal entries have modulus at most $1+1/p$. Consequently
\[
 |D^2(b^p)|\le Cp^2,\qquad
 |D^2(b^p)|\le Cp^2\rho^{p-2}\quad\text{if }\min(Y_{11},Y_{22})\le\kappa',
 \qquad \rho=(1+\kappa')/2<1 .
\]
Indeed $|D^2(b^p)|\le Cp^2|b|^{p-2}$ on the bounded range. There $|b|\le(1+1/(2p))^2$ and in the second case $|b|\le\rho(1+1/(2p))$. For any direction $B$,
\[
 D^2P(Y)[B,B]=2\dist(B,L)^2+2(Dg(Y)B)^2+2g(Y)D^2g(Y)[B,B] .
\]
The last term vanishes on rank-one directions. When both diagonal entries are at least $\kappa'$, the sum of the first two terms has a uniform positive lower bound on unit rank-one directions in the indicated bounded range of $Y$. Indeed a rank-one $B$ in $L$ has only one active row, and on $L$ the coefficients of $Dg(Y)$ are $-2Y_{22},-2Y_{11},1,1$. Use compactness.

It follows, choosing $p$ large and then $\delta$ small by \eqref{fr:gauss}, that $H_t[B,B]\ge\nu |B|^2$ for all rank-one $B$ everywhere, and for \emph{all} $B$ where the smaller diagonal entry is at most $\kappa'$. Here we used $C|g(Y_t)|+Cp^{-1}\rho^{p-2}\le\nu$ in the latter region. On any ball of radius $R\sqrt t$ meeting the region where both entries exceed $\kappa'$, \eqref{fr:osc} allows us to freeze $H_t$ at such a point with error at most $\nu/2$, decreasing $\delta$ for fixed $p,R$. Plancherel gives the lower bound $\nu$ on gradients for the constant form, by applying the rank-one bound to real and imaginary parts of each Fourier mode. On the other balls the pointwise bound suffices. Thus on every such ball
\[
 \int H_t[Dq,Dq]\dx\ge(\nu/2)\|Dq\|_2^2
\]
for maps $q$ supported in the ball.

Apply \eqref{heat-final} with $\mu=\nu/2$. For the chosen $p$, first take $\ell$ and then $R$ sufficiently large. Finally take $\delta$ sufficiently small for the ball estimate with this $R$. This proves \eqref{fr:strong} with $\beta=\nu/8$. Translation, dilation and zero extension give the same inequality on every cube. Since the mean of $D\varphi$ vanishes, this implies \eqref{local-qc} for $F-\beta|\cdot|^2$. The neighborhood is connected by path connectedness of $K$.
\end{proof}

\subsection{Generation with affine boundary values}

Put $\mathcal O=\{Y\in\R^{4\times2}:Y_{11}>\kappa,\ Y_{22}>\kappa\}$. Lemma~\ref{fr:corner} excludes the barycenter of a nontrivial homogeneous gradient Young measure from $\mathcal O$ when the measure is supported on $K$. For a nontrivial limiting law generated with affine traces and a uniform constraint on the gradients we can exclude the whole open set from the support.

\begin{cor}\label{fr:law}
Let $V_j$ be Lipschitz maps on $Q$ with trace $Ax$ on $\partial Q$ and $\|d_K(DV_j)\|_{\mathrm L^\infty(Q)}\to0$. Suppose their gradient distributions converge weakly to a probability $\mu$, that is,
\[
 \fint_Q f(DV_j)\dx\longrightarrow\int f\,\mathrm d\mu
\]
for every continuous $f$ on matrix space. Then either $\mu=\delta_A$ or $\mu(\mathcal O)=0$.
\end{cor}
\begin{proof}
The quasiconvexity inequality for each globally quasiconvex integrand, applied to $V_j-Ax$ and followed by passage to the limit, shows that $\mu$ is a homogeneous gradient Young measure supported on $K$ with barycenter $A$. In particular $A\in K$. Assume $\mu\ne\delta_A$, so $A\notin\mathcal O$ by Lemma~\ref{fr:corner}.

Let $\psi\ge0$ be smooth with compact support in $(\kappa,\infty)^2$ and set $\Psi(Y)=\psi(Y_{11},Y_{22})$. The proof of Theorem~\ref{fr:surgery} gives quasiconvexity of
\[
 P-\lambda\Psi+\nu|\cdot|^2
\]
in a neighborhood of $K$ for every $\nu>0$, with a single $\lambda>0$ depending on $\psi$ and independent of $\nu$. The neighborhood may depend on $\nu$. Indeed choose $\kappa'\in(\kappa,1)$ below both coordinates on the support of $\psi$. The proof of \eqref{fr:osc} works for this choice because $\min(a,b)>\kappa$ suffices in Lemma~\ref{fr:ode}. Let $c_*>0$ be a lower bound for $D^2P(Y)[B,B]$ when $|Y|\le4$, both diagonal entries are at least $\kappa'$ and $B$ has rank one and norm one. Choose $\lambda$ so that $\lambda\|D^2\Psi\|_\infty\le c_*/2$. In this region the perturbed Hessian therefore has a rank-one lower bound of at least $2\nu$. Elsewhere $D^2\Psi=0$, so \eqref{fr:gauss} gives a lower bound $\nu$ in all directions once $\delta$ is small enough for this $\nu$. Now use \eqref{fr:osc} and \eqref{heat-final} as above.

Extend $V_j$ by $Ax$ to a larger square. For fixed $\nu>0$ the gradients of these extensions lie in a compact subset of the chosen neighborhood for all sufficiently large $j$. Apply the quasiconvexity inequality there and cancel the contribution from outside $Q$. Passing to the limit and using $P|_K=0$ and $\Psi(A)=0$ gives
\[
 \lambda\int\Psi\,\mathrm d\mu\le\nu\int|Y-A|^2\,\mathrm d\mu(Y).
\]
Letting $\nu\downarrow0$ and varying $\psi$ proves the assertion.
\end{proof}

In particular the distribution of $DW$ on $Q_0$ with normalized area measure is a homogeneous gradient Young measure of barycenter zero supported on $K$. It gives positive mass to $\mathcal O$, since both cosines are close to one near the origin. Hence even its distribution cannot be recovered with affine boundary values and uniformly vanishing distance of the gradients to $K$.

\section{The constructions of \v Sver\'ak and Milton}\label{fr:heritage}

There are two connections with \v Sver\'ak's examples, one through the subspace and one through the minors. We give the details to distinguish the properties of the periodic gradient distribution from those of its support.

\subsection{The three real waves}
The first three rows in \eqref{fr:waves} give the example of \v Sver\'ak~\cite{Sv}, with period $2\pi$ in place of one. See M\"uller~\cite[pp.~65--66, (4.23)--(4.24)]{ML}. Keeping rows $1,2,4$ gives another copy after reflection of $x_2$ and a change of sign in the second component. The two cubics on these subspaces give
\begin{equation}\label{fr:cubic}
 G(X)=-uvw-uvz=-uv(w+z),\qquad X=X(u,v,w,z)\in L .
\end{equation}
This function is affine on rank-one lines in $L$, since each such line varies only one parameter. On $\tor$ we have $G=-2u^2v^2$, so
\[
 \fint_{Q_0}G(DW)\dx=-\tfrac12<G(0).
\]
Indeed the terms involving $\sin x_1\sin x_2$ in $uvw$ and $uvz$ have mean zero, so both summands in \eqref{fr:cubic} have average $-1/4$. The same cubic enters the polynomial of Section~\ref{corner-surgery} through $g(X)^2=(w+z)^2+4G(X)+4u^2v^2$.

Let $Y'$ consist of the first three rows of $Y$, $Y_4$ be its fourth row, and $L_3$ be the projection of $L$ onto the first three rows. Write $a(Y)=Y_{11}$, $b_2(Y)=Y_{22}$ and $c(Y)=(Y_{31}+Y_{32})/2$. Consider
\begin{equation}\label{fr:svfour}
 F_{\epsilon,k}(Y)=-a(Y)b_2(Y)c(Y)+k\dist(Y',L_3)^2
                  +\epsilon\big(|Y|^2+|Y'|^4\big).
\end{equation}
This is the quartic in the three-row construction, with $\epsilon|Y_4|^2$ added. For $\epsilon>0$ and $k\ge2/\epsilon$ we have
\begin{equation}\label{fr:svlh}
 D^2F_{\epsilon,k}(Y)[B,B]\ge2\epsilon|B|^2\qquad\text{if }\operatorname{rank} B\le1 .
\end{equation}
Indeed, set aside the fourth row and normalize $|B'|=1$, the case $B'=0$ being immediate. Write $\rho=\dist(B',L_3)$. Vanishing of the three minors of $B'$ implies
\[
 |a(B)b_2(B)|\le\rho,\qquad
 |a(B)c(B)|,\ |b_2(B)c(B)|\le2\rho .
\]
For example $a(B)c(B)=B_{11}(B_{31}-B_{32})/2+B_{12}B_{31}$. By Cauchy--Schwarz, the absolute value of the second derivative of the cubic is at most
\[
 2\rho\big(2|a(Y)|+2|b_2(Y)|+|c(Y)|\big)
 \le 6\rho |Y'|\le 4\epsilon |Y'|^2+2k\rho^2 .
\]
The Hessians of the penalty and of $\epsilon|Y'|^4$ contribute at least $2k\rho^2+4\epsilon|Y'|^2$ in this direction. Restoring the factor $|B'|^2$ and using $\epsilon|Y|^2$ gives \eqref{fr:svlh}.

On $DW$ the three cosines $u,v,w$ are pairwise independent for normalized area on $Q_0$. With $|Y'|^2=u^2+v^2+2w^2$ this gives mean fourth power $19/4$. The mean of $|DW|^2$ is $3$, so
\begin{equation}\label{fr:explicitgap}
 \fint_{Q_0} F_{\epsilon,k}(DW)\dx=\frac{31\epsilon-1}{4}<0=F_{\epsilon,k}(0)
 \qquad(0<\epsilon<1/31).
\end{equation}
For example, $\epsilon=1/62$ and $k=124$ give mean $-1/8$. We return to this polynomial in Section~\ref{fr:quartic}.

The polynomial is inhomogeneous. In fact no \emph{even} rank-one convex integrand violates Jensen's inequality at zero on these waves. Let $\mu_W$ be the distribution of $DW$ on $Q_0$ with normalized area measure and symmetrize it under $X\mapsto-X$. The symmetrized measure is invariant under separate changes of sign of $u$ and $v$, as seen by combining overall sign reversal with translation of $x_2$ or $x_1$ by $\pi$. Rank-one convexity permits us to average out $u$ and $v$ successively. After these two averages only the marginal law of $(w,z)$ enters. Under $\mu_W$ these are independent centered cosine variables, since $(x_1,x_2)\mapsto(x_1+x_2,x_1-x_2)$ maps the uniform measure on the two-torus to itself. Their joint law is unchanged by simultaneous reversal. Two further one-dimensional Jensen inequalities therefore give the laminate inequality for the symmetrization. For an even integrand the integral is unchanged by symmetrization. Notice that the symmetrized measure is no longer supported on $H$, since $w+z=2uv$ is lost under overall sign reversal wherever $uv\ne0$.

\subsection{The complex example}
Return to the six-row torus in Section~\ref{torus}, with $a_0=e^{ix_1}$, $b_0=e^{ix_2}$ and $c_0=a_0b_0$. The rows of $M(a_0,b_0,c_0)$ are ordered in pairs, the real row followed by the imaginary row. Recall that its range has both quasiconvex and polyconvex hull equal to the union of the torus and the origin.
The four parameters of \eqref{fr:waves} are
\[
 u=\Re a_0,\quad v=\Re b_0,\quad w=\Re c_0,\quad
 z=\Re(a_0\bar b_0)=m_{13}+m_{24},
\]
where $m_{ij}$ denotes the minor of rows $i,j$ of the six-row matrix. The fourth frequency is absent from the original entries. Thus the passage to four rows is linear after adjoining the minors. It need not preserve the hulls, since the minors of the new matrix need not be linear in the original entries and minors. Indeed, $0$ already lies on the rank-one segment between $X(1,0,0,0)$ and $X(-1,0,0,0)$ in the four-row example.

\subsection{Milton's seven matrices}
In \cite[Section~31.8, pp.~686--690, (31.20)--(31.26)]{Milton}, Milton uses the same three directions as in the real example. Transposing his convention, the map is
\[
 (h(x_1),h(x_2),h(x_1+x_2+2)),
\]
where $h$ is continuous and $4$-periodic with slopes $3$ on $(0,1)$ and $-1$ on $(1,4)$. Its gradients are the seven vertices of $[-1,3]^3$ other than $(3,3,3)$, in the coordinates of the first three rows of \eqref{fr:waves}. Denote this set by $D$. The separately convex function $(1+u)^2(1+v)^2(1+w)^2$ vanishes there and is positive at zero. Extending a perturbation of this function to the ambient space, Milton obtains $0\in D^{\qc}\setminus D^{\rc}$, where the superscript $\rc$ denotes the hull defined by all finite rank-one convex functions. M\"uller also describes this example immediately before the complex example in~\cite[p.~68]{ML}.

All three hulls of $D$ are path connected. Each lies in the box and contains the three faces on which at least one coordinate equals $-1$, by successive rank-one interpolations. From any point of the hull one may move the first coordinate alone to $-1$, and then move in that face to the vertex $(-1,-1,-1)$. Thus the separation of hulls in Milton's construction differs from disconnectedness in the complex example.

For the seven matrices the rank-one convex hull is strictly smaller than the quasiconvex hull. For the four waves we shall see that the two hulls coincide. In this case the failure of Jensen's inequality in \eqref{fr:explicitgap} concerns the distribution of mass on the common hull.

\section{The quasiconvex hull of the four waves}\label{fr:exacthull}

\begin{thm}\label{fr:hullresult}
Let $\mu$ be a homogeneous gradient Young measure supported on $H$. If its barycenter $X(U,V,W_0,Z_0)$ satisfies $UV\ne0$, then $\mu$ is a point mass. In particular
\begin{equation}\label{fr:Kstar}
 \tor^{\rc}=\tor^{\qc}=K_*:=
 \tor\cup\{X\in H:uv=0\}.
\end{equation}
Every point of this hull belongs to $\tor$ or lies on a rank-one segment with both endpoints in $\tor$.
\end{thm}

The two disks in this description of the hull are $v=0$, $z=-w$, $u^2+w^2\le1$ and $u=0$, $z=-w$, $v^2+w^2\le1$ in the coordinates of $L$. At fixed $w$ their chords parallel to the $u$- or $v$-axis have endpoints in $\tor$. Conversely any point of $\tor^{\qc}$ is the barycenter of a homogeneous gradient Young measure supported on $\tor$, by the separation argument in Proposition~\ref{fr:hulls}. Thus the first assertion implies \eqref{fr:Kstar}.

The rank-one hull can also be found without using the rigidity assertion. Since $\tor^{\rc}\subset\tor^{\pc}=H$, consider $A=X(u,v,w,z)\in H\setminus K_*$. Then $uv\ne0$. The polynomial $P$ of Section~\ref{corner-surgery} is globally rank-one convex and has a strictly positive rank-one Hessian near $A$. Indeed $D^2g$ vanishes on rank-one directions and the four coefficients $-2v,-2u,1,1$ of $Dg(A)|_L$ are all nonzero, irrespective of the signs of $u$ and $v$. Add to $P$ a sufficiently small smooth bump, positive at $A$ and supported in this neighborhood away from $\tor$. The result remains rank-one convex and separates $A$ from $\tor$.

For quasiconvexity we must take account of the waves. We shall use the heat averages at points where the defect is small on average at every scale. For a solution with values in $H$, the classification in Lemma~\ref{fr:ode} up to and including \eqref{fr:profile} still holds. The restriction on the amplitudes in the last sentence of that lemma is lost. Two facts remain. The quantity $m$ in \eqref{fr:quantity} is spatially constant at each scale. Also, on a cosine profile, the heat equation moves each of the first two diagonal entries towards zero. We shall prove Jensen's inequality for a class of functions nondecreasing in each of these entries. Where $m$ is small and the entries are positive and bounded away from zero, we can estimate the heat energy by freezing a quadratic form. Where $m$ is large, an integration by parts will allow us to use the sign of the time derivatives of the entries. The spatial constancy of $m$ on the limiting profiles is what controls the error in separating the two regions.

\subsection{Heat estimates}
Let $V(x)=Ax+\varphi(x)$ with $\varphi$ Lipschitz and compactly supported. As in Section~\ref{corner-surgery} put $f=D\varphi$, $E=\|f\|_2^2$, $w_t=e^{t\Delta}f$, $Y_t=A+w_t$. In this section $|A|+\|f\|_\infty$ is bounded by a fixed constant. We use $D$ for spatial differentiation of fields and write
\[
 \mathcal D(Y,B)=\dist(B,L)^2+|Dg(Y)B|^2,\qquad
 I=\int_0^\infty\!\int\sum_{j=1}^2\mathcal D(Y_t,\partial_jY_t)\dx\dt .
\]
Here and below $Dg$ denotes differentiation in matrix space.

\begin{lemma}\label{fr:bad}
For every measurable set $B\subset\R^2$ of finite measure,
\[
 \int_0^\infty\!\int_B (|DY_t|^2+t|D^2Y_t|^2)\dx\dt
 \le C |B|^{1/2}\|f\|_\infty\|f\|_2 .
\]
The same integral over the whole plane is bounded by $CE$.
\end{lemma}
\begin{proof}
The global bound follows by Plancherel. Put $T_t=e^{t\Delta}$ and $J=\int_0^\infty|Dw_t|^2\dt$. By $|Dw_t|^2\le T_{t/2}|Dw_{t/2}|^2$ and symmetry of the heat kernel,
\[
 \int J^2\dx
 \le 2\int_0^\infty\!\int |Dw_{t/2}|^2
       \left(\int_0^t T_{t/2}|Dw_s|^2\,\mathrm ds\right)\dx\dt .
\]
For $s\le t$ the kernel at $t/2$ is bounded by a constant times that at $2t-s$. Since $\frac{\dd}{\dd s}T_{2t-s}|w_s|^2=-2T_{2t-s}|Dw_s|^2$ for $0<s<2t$, we have
\[
 2\int_0^{2t}T_{2t-s}|Dw_s|^2\,\mathrm ds
   =T_{2t}|f|^2-|w_{2t}|^2\le\|f\|_\infty^2 .
\]
Thus $\|J\|_2\le C\|f\|_\infty\|f\|_2$. Differentiating the kernel in $w_t=T_{t/2}w_{t/2}$ and applying Cauchy--Schwarz gives
$t|D^2w_t|^2\le C T_t|Dw_{t/2}|^2$. Integrating over $B$ and using $T_t\mathbf1_B\le C\mathcal M\mathbf1_B$ bounds the contribution by $C\int J\mathcal M\mathbf1_B\dx$. The $\mathrm L^2$ maximal inequality finishes the proof.
\end{proof}

The next lemma estimates the heat energy in regions where the first two entries stay positive and $Y_t$ varies little on the scale $\sqrt t$. It is important that the coefficient of $I$ remain bounded as the error tends to zero.

\begin{lemma}\label{fr:slow}
Fix $d>0$. For every $\xi>0$ there are $R>1$ and $\sigma>0$ such that
\begin{equation}\label{fr:slowenergy}
 \int_{\mathcal A}|DY_t(x)|^2\dx\dt\le C_d I+\xi E
\end{equation}
for any measurable set $\mathcal A$ of pairs $(x,t)$ satisfying
\[
 \min\big((Y_t(x))_{11},(Y_t(x))_{22}\big)\ge d,\qquad
 \sup_{|y-x|\le2R\sqrt t}|Y_t(y)-Y_t(x)|\le\sigma .
\]
Here $C_d$ can depend on the fixed bound on $|A|+\|f\|_\infty$, and is independent of $\xi$.
\end{lemma}
\begin{proof}
For $Y$ in the bounded range with both entries at least $d$ the form $\mathcal D(Y,\cdot)$ is bounded below on rank-one matrices by $c_d|\cdot|^2$, as in Section~\ref{corner-surgery}. On each ball of radius $R\sqrt t$ meeting the section $\mathcal A_t$ freeze at a point of intersection. The oscillation hypothesis and Plancherel give
\[
 (c_d/2)\|Dq\|_2^2\le\int\mathcal D(Y_t,Dq)\dx
\]
for $q$ supported in that ball, provided $\sigma$ is sufficiently small. Use the partition from \eqref{local-heat}, summing only over balls meeting $\mathcal A_t$. The left side controls the integral over $\mathcal A_t$ since all terms contributing there are included and $\sum_i|D(\chi_iq)|^2=|Dq|^2+|q|^2\sum_i|D\chi_i|^2$. The full sum on the right bounds the partial sum by nonnegativity. Expanding the squares gives
\[
 \int_{\mathcal A_t}|Dq|^2\dx\le C_d\int\mathcal D(Y_t,Dq)\dx
                         +\frac{C_d}{R^2t}\|q\|_2^2 .
\]
Apply this to $q=z_te_j$ with $z_t=w_t-w_{\ell t}$, $\ell>1$, as in \eqref{low}. Using $\partial_j z_t=D(z_te_j)$, summing and integrating gives
\[
 \int_{\mathcal A}|DY_t|^2\dx\dt
 \le C_d I+C_d(\ell^{-1}+C_\ell/R^2)E .
\]
Here the replacement of $Dz_t$ by $Dw_t$ on either side uses $|B+B'|^2\le2|B|^2+2|B'|^2$ and the same inequality for $\mathcal D(Y,\cdot)$. Choose $\ell$ and then $R$ large enough.
\end{proof}

\subsection{Rigidity of the barycenter}
\begin{proof}[Proof of Theorem~\ref{fr:hullresult}]
Let $\mu$ be the measure in the theorem, with barycenter $A$. We may take $U,V>0$, by multiplying the first two rows by their respective signs and the last two by the product of those signs. This preserves $H$. We may choose uniformly Lipschitz generators $V_j=Ax+\varphi_j$ on $Q$ with $\varphi_j$ of zero trace. Indeed, after subtraction of constants the original generators converge uniformly to $Ax$ by compactness and weak star convergence of their gradients to $A$. If the uniform error is $e_j$, cut off the difference from $Ax$ in a boundary strip of width $\sqrt{e_j}+1/j$. The gradients remain uniformly bounded and the generated measure is unchanged since the strip has vanishing area. Extend $\varphi_j$ by zero. We have $A\in H$ by the minor identities, and
\[
 h_j=d_H(DV_j),\qquad \int_{\R^2}h_j\dx\to0 .
\]
In the heat estimates above take $f=D\varphi_j$. We suppress the index $j$ on $f,E,I,Y_t$ and on $m_t(x)=m(x,\sqrt{2t})$ computed from $V_j$. In particular $E$ is uniformly bounded.

\smallskip\noindent\emph{Limits at good points.}
Choose $\delta_j\downarrow0$ so that $B_j=\{\mathcal M h_j>\delta_j\}$ has measure tending to zero. At any $x_j\notin B_j$ and scales $r_j>0$, the gradients rescaled as in \eqref{normalize} have mean distance at most $\delta_j$ from $H$ on each fixed ball about zero. Since $H=H^{\pc}$, the compactness observation following \eqref{normalize} applies with this local mean bound. Every subsequential weak star limit is an entire $H$-gradient and the corresponding Gaussian averages converge locally smoothly.

Write $u_t=(Y_t)_{11}$, $v_t=(Y_t)_{22}$. On every limiting solution the product kernel preserves the relation $w+z=2uv$, since $u$ and $v$ depend on separate variables. Moreover $m$ is spatially constant by \eqref{fr:level} on a wave and vanishes in the other cases. Thus, uniformly for $x\notin B_j$ and $t>0$,
\begin{equation}\label{fr:good}
 |g(Y_t)|+\sqrt t\,|Dm_t|=o_j(1) .
\end{equation}
Here space is rescaled by $\sqrt{2t}$ and all derivatives refer to the displayed variables. The same normalization proves two further assertions. First, for any smooth $\Psi(Y)=\psi(Y_{11},Y_{22})$ with $\psi$ nondecreasing in each variable and vanishing unless both exceed some $d>0$,
\begin{equation}\label{fr:monotone}
 -tD\Psi(Y_t):\Delta Y_t\ge-o_j(1)\qquad(x\notin B_j).
\end{equation}
Indeed, on a constant limit the Laplacian vanishes, and if one diagonal entry vanishes identically then $D\Psi$ vanishes. For a limiting cosine profile of frequency $\omega$ in the rescaled variables, denote the two diagonal averages at $(0,1)$ by $\bar u,\bar v$. The expression on the left converges to
\[
 \frac{\omega^2}{2}\big(\bar u\,\partial_1\psi(\bar u,\bar v)
                        +\bar v\,\partial_2\psi(\bar u,\bar v)\big)\ge0 .
\]
The factor $1/2$ comes from the spatial scale $\sqrt{2t}$. The sign follows from monotonicity and the support of the derivatives.

Second, for given $d,R,\sigma>0$ and all sufficiently small fixed $\theta>0$, the set
\begin{equation}\label{fr:setslow}
 \mathcal A=\{(x,t):x\notin B_j,\ \min(u_t,v_t)\ge d,\ m_t\le2\theta\}
\end{equation}
satisfies the oscillation hypothesis of Lemma~\ref{fr:slow} for all sufficiently large $j$. For otherwise normalize at violating pairs with scale $\sqrt{2t}$. A nonconstant limiting solution must be of the form \eqref{fr:profile}. At normalized scale one, its smoothed diagonal entries at the origin are at least $d$, so $a e^{-\omega^2/2}, b e^{-\omega^2/2}\ge d$. Consequently
\[
 2\theta\ge (ab)^2\omega^4e^{-2\omega^2}\ge d^4\omega^4 .
\]
Thus $\omega\le(2\theta)^{1/4}/d$. The oscillation of the averaged gradient in the normalized ball is at most $C R\omega$, which is less than $\sigma/2$ for small enough $\theta$. Constant limits give zero oscillation.

\smallskip\noindent\emph{The constraint along the heat flow.}
Apply the heat identity \eqref{flow} to $P$. The initial excess tends to zero since $P|_H=0$ and the maps generate $\mu$ on $Q$. The expression for $D^2P$ in Section~\ref{corner-surgery} gives
\[
 2I\le o_j(1)+C\int_0^\infty\!\int |g(Y_t)|\,|DY_t|^2\dx\dt=o_j(1).
\]
For the last equality use \eqref{fr:good} off $B_j$ and Lemma~\ref{fr:bad} on $B_j$. It follows that the integral of $|DY_t|^2$ over \eqref{fr:setslow} can be made arbitrarily small, first choosing $\xi$ in Lemma~\ref{fr:slow}, then $\theta$ for its $R,\sigma$, and finally taking $j$ sufficiently large.

\smallskip\noindent\emph{An inequality for nondecreasing functions.}
Take $\Psi$ as in \eqref{fr:monotone}, with bounded first and second derivatives on the range considered. We show that
\begin{equation}\label{fr:incjensen}
 \int\Psi\,\mathrm d\mu\ge\Psi(A).
\end{equation}
Apply \eqref{flow} to $\Psi$. Its left side tends to $\int\Psi\,\dd\mu-\Psi(A)$ since $|Q|=1$ and $DV_j=A$ off $Q$. Split the right side with a smooth cutoff $0\le\eta\le1$ which equals zero on $(-\infty,\theta]$ and one on $[2\theta,\infty)$. The contribution with factor $1-\eta(m_t)$ is bounded in absolute value by
\[
 C_\Psi\left(\int_{\mathcal A}|DY_t|^2\dx\dt+
             \int_0^\infty\!\int_{B_j}|DY_t|^2\dx\dt\right)
 \le C_\Psi\xi E+o_j(1).
\]
For the other contribution integrate by parts in space. At fixed $t$ the factor $\eta(m_t)$ has compact support since $f$ has compact support and $m_t(x)\to0$ at infinity. The contribution becomes
\begin{equation}\label{fr:hightest}
 -\int_0^\infty\!\int
 \left(\eta(m_t)D\Psi(Y_t):\Delta Y_t+
        \eta'(m_t)\sum_i\partial_i m_t\, D\Psi(Y_t):\partial_iY_t\right)\dx\dt .
\end{equation}
The region $m_t>\theta$ has uniformly bounded measure for $\dx\dt/t$. Indeed \eqref{fr:quantity} and the uniform bounds for scaled Gaussian derivatives give $|m_i(x,\sqrt{2t})|\le C(\sqrt t\,|DY_t|+t|D^2Y_t|)$ for $i=1,2$. Hence
\[
 \mathbf1_{\{m_t>\theta\}}\le C_\theta
       \big(t|DY_t|^2+t^2|D^2Y_t|^2\big).
\]
Its part over $B_j$ has measure $o_j(1)$ by Lemma~\ref{fr:bad}. The integrand in \eqref{fr:hightest} including its sign, multiplied by $t$, is bounded by $C_{\Psi,\theta}$ in modulus and is bounded below by $-o_j(1)$ off $B_j$ by \eqref{fr:good} and \eqref{fr:monotone}. Here $t|\Delta Y_t|+\sqrt t(|DY_t|+|Dm_t|)$ is bounded by the Gaussian derivative estimates. These bounds justify the integrations and give a lower bound $-o_j(1)$ for \eqref{fr:hightest}. Passing to the limit at fixed $\xi,\theta$ and then letting $\xi$ tend to zero proves \eqref{fr:incjensen}.

Choose $0<d<\min(U,V)$ and $\psi(u,v)=p_U(u)p_V(v)$, where $p_s$ is smooth, nondecreasing, zero up to $d$, strictly increasing on $(d,s)$ and one from $s$ onwards. Since $\Psi(A)=1$ and $0\le\Psi\le1$, we obtain $u\ge U$, $v\ge V$ almost surely. Equality follows from the means. Since $w+z=2UV$ almost surely and $\operatorname{Cov}(w,z)=0$ by the minor identity, $\Var w+\Var z=0$. Thus $\mu$ is a point mass. The chord argument following the statement now proves \eqref{fr:Kstar}.
\end{proof}

Theorem~\ref{fr:hullresult} gives the conclusion of Lemma~\ref{fr:corner} for every $\kappa\in(0,1)$. Thus Proposition~\ref{fr:hulls} and the subsequent arguments of Sections~\ref{four} and~\ref{corner-surgery} apply to \eqref{fr:K} for each such $\kappa$, with constants allowed to depend on $\kappa$. In particular we may use Corollary~\ref{fr:law} for every positive $\kappa<1$.

The set $K_*$ itself is a path connected compact quasiconvex target. The two disks meet $\tor$ and contain zero. Since $\{0\}\cup\tor\subset K_*\subset K$, the sequence and constants of Theorem~\ref{failure} in four rows work also for $K_*$. The mean defect still tends to zero by the boundary strip calculation, and the constraint on competitors is stronger. Corollary~\ref{infinite-cost} follows on choosing the subsequence using the defect for $K_*$. Thus even when $\tor^{\rc}=\tor^{\qc}$, the law $\mu_W$ need not admit generators with affine boundary values whose gradients approach this common hull uniformly in essential supremum. This follows also from Corollary~\ref{fr:law}.

\section{Quasiconvex surgery for the quartic of \v Sver\'ak}\label{fr:quartic}

Can we replace the polynomial of high degree in Theorem~\ref{fr:surgery} by the quartic \eqref{fr:svfour}? The answer depends on the constraint. We shall first prove the assertion for the common hull $K_*$ of the four waves, completing the proof of Theorem~\ref{surgery}. At the end of the section we explain what goes wrong for the larger set $K$ of \eqref{fr:K}.

\begin{thm}\label{fr:quarticthm}
For $0<\epsilon<1/31$ and $k\ge2/\epsilon$ the polynomial $F_{\epsilon,k}$ of \eqref{fr:svfour} is globally rank-one convex and strongly quasiconvex in some connected neighborhood of $K_*$ in the sense of \eqref{fr:strong}. Its restriction to $K_*$ cannot be approximated uniformly by restrictions of globally quasiconvex integrands.
\end{thm}
\begin{proof}
The estimate \eqref{fr:svlh} proves rank-one convexity. For any globally quasiconvex $\G$, \eqref{fr:explicitgap} and the periodic test map $W$ give
\[
 2\sup_{K_*}|\G-F_{\epsilon,k}|
 \ge F_{\epsilon,k}(0)-\fint_{Q_0} F_{\epsilon,k}(DW)\dx
 =\frac{1-31\epsilon}{4},
\]
since $\G(0)\le\fint_{Q_0}\G(DW)\dx$ and $\{0\}\cup\tor\subset K_*$. It remains to prove \eqref{fr:strong}. The fourth row enters the polynomial only through $\epsilon|Y_4|^2$. In the constraint it has a different role. It forces the smoothed third row to vary slowly at every scale, even where we have no such control of the first two rows.

Take $A,\varphi,V$ as in the proof of Theorem~\ref{fr:surgery}, now for $U=\{d_{K_*}<\delta\}$. Put $F=F_{\epsilon,k}$ and use $Y_t,H_t,w_t$ as in Section~\ref{corner-surgery}. Write $E=\|D\varphi\|_2^2$ and $z_t=w_t-w_{\ell t}$, $\ell>1$, as in \eqref{low}. Then
\begin{equation}\label{fr:thirdrow}
 \sup_{x\in\R^2,\,t>0}\sqrt t\,|D[c(Y_t)](x)|=o(1)\qquad(\delta\downarrow0).
\end{equation}
Indeed a limit after normalization is an entire $K_*$-gradient, by $K_*^{\qc}=K_*$ and the compactness argument following \eqref{normalize}. Any solution of the form \eqref{fr:profile} with $ab>0$ has $S=0$ on an open set where $uv\ne0$, hence is a unit wave by the proof of Lemma~\ref{fr:ode}. Proposition~\ref{fr:exclude} rules out this possibility since $K_*\subset K$. If one of $u,v$ is identically zero, then $w(x_1+x_2)+z(x_1-x_2)=0$ forces both $w,z$ to be constant. Thus every such limit has constant third row. Smooth convergence of the averages after normalization at scale $\sqrt{2t}$ gives \eqref{fr:thirdrow}.

First fix $R$ and consider any ball of radius $R\sqrt t$. Write $a,b_2,c$ as in Section~\ref{fr:heritage} and $m_{12}(B)$ for the minor of the first two rows. With $|Y|\le4$, the contribution of the cubic to $D^2F(Y)[B,B]$ is
\begin{align*}
 &-2c(Y)m_{12}(B)-2c(Y)B_{12}B_{21}\\
 &\hspace{15mm}{}-2c(B)\big(a(Y)b_2(B)+b_2(Y)a(B)\big).
\end{align*}
Since $|c(Y)|\le4$ and $B_{12}^2+B_{21}^2\le\dist(B',L_3)^2$, the penalty with $k\ge2/\epsilon$ absorbs the second term. By Young's inequality the third is bounded below by
\[
 -(\epsilon/2)|B|^2-C_\epsilon|c(B)|^2 .
\] In the first term we may replace $c(Y_t)$ by its value at the center of the ball with error $o_R(1)|B|^2$ by \eqref{fr:thirdrow}. For $B=Dq$ with $q$ supported in the ball the integral of the frozen term is zero since $m_{12}$ is a null Lagrangian. Consequently
\begin{equation}\label{fr:ballrough}
 \int H_t[Dq,Dq]\dx\ge\epsilon\|Dq\|_2^2-C_\epsilon\|c(Dq)\|_2^2
\end{equation}
for small enough $\delta$. If the oscillation of $Y_t$ on the ball is at most $\sigma$, with $\sigma>0$ sufficiently small depending on $\epsilon,k$, we can freeze the entire Hessian with error at most $\epsilon$. By \eqref{fr:svlh} and Plancherel this gives the lower bound $\epsilon\|Dq\|_2^2$ without the last term.

We next estimate the set of points and times where we need \eqref{fr:ballrough}. Use the same scaled lattice covering and partition as in \eqref{local-heat}, and let $U_t$ be the union of balls on which the oscillation of $Y_t$ exceeds $\sigma$. We claim
\begin{equation}\label{fr:unions}
 \int_0^\infty |U_t|\,\frac{\mathrm dt}{t}\le C_{R,\sigma}E .
\end{equation}
If $x\in U_t$, then
\[
 \sigma^2\le4R^2t\sup_{|y-x|\le2R\sqrt t}|Dw_t(y)|^2
 \le C_R t\, e^{t\Delta}(|Dw_{t/2}|^2)(x).
\]
For the last inequality use Jensen's inequality for $e^{(t/2)\Delta}$ and bound its kernel centered at $y$ by $C_R$ times that at time $t$ centered at $x$. Integrating proves \eqref{fr:unions}. Hence
\begin{equation}\label{fr:badc}
 \int_0^\infty\!\int_{U_t}|D[c(Y_t)]|^2\dx\dt\le o_{R,\sigma}(1)E
\end{equation}
by \eqref{fr:thirdrow}, uniformly in the test map as $\delta\downarrow0$.

Apply the two ball estimates to $\chi_i q$ and sum as in \eqref{local-heat}. On the balls with oscillation greater than $\sigma$ use
\[
 |c(D(\chi_i q))|^2\le 2\chi_i^2|c(Dq)|^2+C|q|^2|D\chi_i|^2 .
\]
By \eqref{partition-id} and the bounded overlap we obtain
\[
 \int H_t[Dq,Dq]\dx
 \ge \tfrac{\epsilon}{2}\|Dq\|_2^2-\frac{C}{R^2t}\|q\|_2^2
              -C\int_{U_t}|c(Dq)|^2\dx .
\]
Here we have retained only half of the common coefficient $\epsilon$. The constant $C$ may depend on $\epsilon,k$ but is independent of $R,\sigma$ and $\delta$. In particular the factor $C_{R,\sigma}$ in \eqref{fr:unions} will occur only in a term tending to zero with $\delta$.

For $q=z_te_j$ the gradient identity $D(z_te_j)=\partial_jz_t$ gives $c(Dq)=\partial_j[c(Y_t)-c(w_{\ell t})]$. Thus the sum of the last integrals over $j$, integrated in time, is at most
\[
 2\int_0^\infty\!\int_{U_t}|D[c(Y_t)]|^2\dx\dt+
 C\int_0^\infty\|Dw_{\ell t}\|_2^2\dt\le \big(o_{R,\sigma}(1)+C/\ell\big)E .
\]
Using the same estimate for the discarded part $w_{\ell t}$ as in the proof of Lemma~\ref{heatlemma}, we obtain from \eqref{flow}
\[
 \int [F(DV)-F(A)]\dx\ge
 \left(\tfrac{\epsilon}{4}(1-\ell^{-1/2})^2
       -C\ell^{-1/2}-CC_\ell/R^2-o_{R,\sigma}(1)\right)E .
\]
With $\epsilon,k,\sigma$ fixed, choose $\ell$ and then $R$ sufficiently large. Finally decrease $\delta$ to obtain \eqref{fr:strong} with $\beta=\epsilon/8$. The neighborhood is connected because $K_*$ is path connected.
\end{proof}

There is an instructive distinction between the last theorem and Theorem~\ref{fr:surgery}. For the larger set $K$ the small waves
\[
 (\lambda\sin x_1,\lambda\sin x_2,\lambda^2\sin(x_1+x_2),\lambda^2\sin(x_1-x_2))
\]
are admissible for $0\le\lambda\le\kappa$. Their gradients remain in $K$ as $\lambda$ decreases to zero. Write $W_\lambda$ for this map. The distance term in \eqref{fr:svfour} vanishes, and the same moment calculation as in \eqref{fr:explicitgap} gives
\[
 \fint_{Q_0} F_{\epsilon,k}(DW_\lambda)\dx
 =-\frac{\lambda^4}{4}+
 \epsilon\left(\lambda^2+\frac{13}{4}\lambda^4+
                   2\lambda^6+\frac32\lambda^8\right).
\]
For $0<\lambda\le\kappa$ this is strictly negative if
$\epsilon<\lambda^2/(4+13\lambda^2+8\lambda^4+6\lambda^6)$.
With $\lambda,\epsilon,k$ fixed we can now cut off the waves on expanding squares by letting $\lambda$ decrease smoothly to zero in a strip of width equal to the square root of the side length. The extra derivative terms tend uniformly to zero. Hence the same polynomial cannot be quasiconvex in a neighborhood of this larger $K$ for such $\epsilon$. Passing to the smaller hull $K_*$ is essential here for the quartic with the fourth-row penalty.

\section{Laminates, supports and locality}\label{laminates}

Theorem~\ref{failure} concerns a prescribed sequence. If only the distribution of gradients is prescribed, can one choose a new sequence with affine trace and gradients uniformly close to the constraint? Corollaries~\ref{trace-rigidity} and~\ref{fr:law} exclude this for the periodic laws of Sections~\ref{torus} and~\ref{four}, respectively. We recall why the answer is positive for laminates on a compact quasiconvex set, and make precise the Hausdorff convergence of the supports.

Return to $\M$ with arbitrary $N,n$. Recall that a compactly supported probability measure $\mu$ with barycenter $A$ is a laminate if $f(A)\le\int f\dd\mu$ for every finite rank-one convex $f$ on $\M$. A prelaminate is obtained from a point mass by finitely many barycentric splittings on rank-one segments. We retain only branches of positive weight and allow a splitting of part of the mass at a point, as in \cite{MS}. We say the construction takes place in $O$ if all its splitting segments are contained in $O$.

\begin{prop}[M\"uller and \v Sver\'ak]\label{MS}
If $\mu$ is a laminate supported in a compact set $E$ and $O$ is an open neighborhood of $H=E^{\rc}$, then $\mu$ is a weak star limit of prelaminates constructed in $O$ with the same barycenter as $\mu$.
\end{prop}
\begin{proof}
Here is a short version of \cite[Theorem~2.1 and Lemmas~2.2--2.3]{MS}. The set $H$ is compact since it is closed and contained in $\co E$. Shrinking $O$ if necessary, we may suppose it bounded. We first recall why a function $g$ rank-one convex on every rank-one segment contained in $O$ has a global rank-one convex extension from some neighborhood of $H$. Choose $H\subset V\Subset O$ with $V$ open. For every $X\in\partial V$ there is a global rank-one convex function negative on $H$ and positive at $X$, by separation and a shift by a constant. Take the maximum $p$ of finitely many of them to have $p>0$ on $\partial V$. Then
\[
 G=\begin{cases}\max(g,Mp)&\text{in }V,\\ Mp&\text{elsewhere}\end{cases}
\]
has the required property for large $M$. Indeed $g$ is continuous by separate convexity, the formulas agree in a collar of the boundary, and convexity on a line is local.

For $X\in O$ let $\mathcal P_X(O)$ denote the prelaminates with root $X$ constructed in $O$. Given $f\in\mathrm C(\overline O)$ put $g(X)=\inf_{\theta\in\mathcal P_X(O)}\int f\dd\theta$. Then $g$ is bounded, $g\le f$ and $g$ is rank-one convex in $O$ by joining two trees after a first splitting. Since $A=\bar\mu\in H$, the preceding extension gives
\[
 \inf_{\theta\in\mathcal P_A(O)}\int f\dd\theta
 =g(A)=G(A)\le\int G\dd\mu=\int g\dd\mu\le\int f\dd\mu .
\]
The competitors with root $A$ form a convex family, since we may reserve a fraction of the root mass for a second construction. Separation of measures on $\overline O$ proves the assertion.
\end{proof}

\subsection{The Hausdorff statement}
There is a distinction between the outer bound on the supports and Hausdorff convergence. We record the exact strengthening.

\begin{cor}\label{haus}
With the notation of Proposition~\ref{MS}, let $A=\bar\mu$ and let $C$ be the connected component of $H$ containing $A$. There are prelaminates $\mu_j$ with $\bar\mu_j=A$, $\mu_j\rightharpoonup^*\mu$ and
\[
 d_{\mathrm H}(\supp\mu_j,C)\longrightarrow0 .
\]
Here $d_{\mathrm H}$ denotes Hausdorff distance. All splitting segments may be kept within distance $1/j$ of $C$. In particular the limit is the whole hull when $E=\supp\mu$ or, more generally, when $H$ is connected.
\end{cor}
\begin{proof}
Apply Proposition~\ref{MS} in the open $1/j$-neighborhoods of $H$, choosing the measures within $1/j$ of $\mu$ in a fixed metric for weak convergence on probabilities on $H_1$. The union of the splitting segments and the root is connected and contains $A$. Every subsequential Hausdorff limit of these compact trees is a connected subset of $H$ containing $A$, hence lies in $C$. In particular their maximal distance from $C$ tends to zero, and $\supp\mu\subset C$. If $E=\supp\mu$, a separation of $H$ into two compact parts would leave one part disjoint from $E$. The locally constant function taking value one near this part and zero near the other is rank-one convex on the union of the two disjoint neighborhoods. Extending it as in the proof of Proposition~\ref{MS} contradicts the definition of $H$.

Pass to a subsequence so that the trees are within $1/j$ of $C$. To obtain the other half of Hausdorff convergence take a finite $1/j$-net of $C$. In the open $1/j$-neighborhood of $C$ every net point can be reached from $A$ by a polygonal path with sides parallel to coordinate matrices, since the neighborhood is open and connected. Subdivide the sides if necessary. At each step from $X$ to $Y$ split mass between $Y$ and $X-\tau(Y-X)$, taking $\tau>0$ small enough to stay in the neighborhood. The fraction reaching $Y$ is $\tau/(1+\tau)>0$. Reserve a total mass tending to zero at the root, divide it equally among the finitely many paths and perform the original construction with the rest. Every net point is now a leaf of positive mass, and all leaves are within $1/j$ of $C$. The extra mass does not affect weak star convergence.
\end{proof}

For a general containing set $E$ one cannot replace $C$ by $H$. For example take $\mu=\delta_0$ and $E=\{0,I\}$ in two by two matrices. Then $E^{\rc}=E$ by the entries and determinant. Even if only the leaves were required to approach $E$, the whole trees would have to lie in $(E_\delta)^{\rc}$ for arbitrarily small $\delta$, by Jensen's inequality applied to each subtree and convexity along its splitting segment. These hulls shrink to $E$ by separation and compactness. A connected tree cannot then reach both parts. More generally, if the leaves converge to $H$ in Hausdorff distance, the trees lie in $(H_\delta)^{\rc}$ for every fixed $\delta>0$ and all sufficiently large indices. Since $H^{\rc}=H$, the trees then converge to $H$ as well. Hence $H$ must be connected.

By M\"uller and \v Sver\'ak~\cite[Lemma~3.2]{MS} a finite tree can be realized on a cube by Lipschitz maps which are affine on countably many open pieces covering the cube up to a null set, with the affine boundary values of its root, gradients as close as desired to its leaves and the prescribed proportions in disjoint small neighborhoods of them. For completeness, write a splitting as $B_+=A+(1-t)a\otimes e$, $B_-=A-ta\otimes e$, $0<t<1$, $|e|=1$. In orthonormal coordinates $x=se+y$, $y\perp e$, take
\[
 h(x)=1-\delta\|y\|_\infty-\max\{ts,-(1-t)s\}.
\]
On the bounded polytope $\{h>0\}$ the map $Ax+ah(x)$ has trace $Ax$. Its gradients are within $\delta|a|$ of $B_+,B_-$ on the sides $s<0,s>0$, respectively, with fractions $t,1-t$ by slicing in $s$. Fill the cube up to a null set by disjoint translated and dilated copies using Vitali's theorem. For each further splitting repeat on the appropriate affine regions, translating both endpoints by the inherited gradient error. For partial splittings cut each relevant affine piece by a hyperplane to reserve the required volume fraction. All insertions preserve the boundary values and the Lipschitz bounds follow from the common bound for the gradients on the pieces, or by first making finitely many insertions and then taking a uniform limit. Choose the sum of the gradient errors along each branch less than $1/j$ and less than half the distance between any two distinct leaves of the $j$th prelaminate. Tiling by shrinking copies and taking a diagonal sequence gives homogeneous gradient generators. Their essential gradient ranges can therefore be made to converge to $C$ in Hausdorff distance. The constructions in Proposition~\ref{MS} and Corollary~\ref{haus} allow us to choose the oscillations. They give no estimate on the change of a given sequence of maps.

\subsection{Generation on the hull of the four waves}
For the constraint $K_*$ in \eqref{fr:Kstar} we can characterize the measures for which the preceding construction is possible. We use the notation of Section~\ref{four}.

\begin{cor}\label{cross-law}
Let $\mu$ be a homogeneous gradient Young measure supported on $K_*$ with barycenter $A$. The following are equivalent.
\begin{enumerate}
\item There are uniformly Lipschitz maps $V_j$ on $Q$ with trace $Ax$ whose gradients generate $\mu$ homogeneously and satisfy $\|d_{K_*}(DV_j)\|_{\mathrm L^\infty(Q)}\to0$.
\item The measure $\mu$ is a laminate.
\item Either $\mu$ is a point mass or, for some $c\in[-1,1]$, it is supported on
\[
 \{X(u,v,c,-c):uv=0,\quad u^2+v^2\le1-c^2\}.
\]
\end{enumerate}
\end{cor}
\begin{proof}
Since $K_*^{\rc}=K_*$, the construction following Corollary~\ref{haus} proves (ii) implies (i). Suppose (i) holds and $\mu$ is not a point mass. For each $\kappa\in(0,1)$ the set $K$ in \eqref{fr:K} contains $K_*$. By Corollary~\ref{fr:law} and the observation following Theorem~\ref{fr:hullresult}, $\mu$ gives no mass to $\{u>\kappa,\ v>\kappa\}$. For $s,t\in\{-1,1\}$ the transformation
\[
 X(u,v,w,z)\longmapsto X(su,tv,st w,st z)
\]
is induced by changing signs of components of the maps and preserves $K_*$. Applying the same argument to the four choices of signs and letting $\kappa\downarrow0$ gives $uv=0$ almost surely. Hence $z=-w$ and the minor identity for $wz$ gives $0=\operatorname{Cov}(w,z)=-\Var w$. Taking $c=\E w$, the inequality $S\ge0$ gives $u^2+v^2\le1-c^2$, proving (iii).

Finally suppose (iii) holds, omitting the trivial case of a point mass. By the minor identity for $uv$ we have $(\E u)(\E v)=\E(uv)=0$. Suppose $\E v=0$. Since $v=0$ off $\{u=0\}$, the conditional mean of $v$ on this set is zero whenever it has positive mass. For a rank-one convex integrand, Jensen's inequality in $v$ on this part replaces $v$ by zero without increasing the integral. The resulting measure is supported on a single rank-one line, so Jensen's inequality in $u$ finishes the proof. If $\E u=0$ interchange the two variables.
\end{proof}

For instance, splitting equally between $X(1,0,0,0)$ and $X(-1,0,0,0)$ gives the barycenter of the periodic law $\mu_W$. For $\mu_W$ itself we have $uv\ne0$ almost surely, so (iii) fails. This distinction between the barycenter and the measure persists even though the two hulls in \eqref{fr:Kstar} coincide.

\subsection{Locality and Morrey's question}
For the connected six-row set $K$ of \eqref{defK} every laminate supported on $K$ is a point mass. Indeed the polynomial $P$ of \eqref{poly-wave} vanishes on $K$ and $P-\tau|\cdot|^2$ is rank-one convex on a neighborhood for small $\tau>0$, by the strict inequality on rank-one matrices there. Since $K^{\rc}=K$, the extension used in Proposition~\ref{MS} gives Jensen's inequality for this function. In fact for a laminate $\mu$ with barycenter $A$ this gives
\[
 -\tau |A|^2\le-\tau\int |X|^2\dd\mu(X),
\]
since $A\in K$. Thus the variance is zero. The law of the gradient of \eqref{wave} is a nontrivial homogeneous gradient Young measure supported on this same set.

In a given matrix size, every finite rank-one convex integrand is quasiconvex if and only if every homogeneous $\mathrm W^{1,\infty}$ gradient Young measure is a laminate. The forward implication is Jensen's inequality. For the reverse implication take the laws of gradients of periodic perturbations of affine maps. See also \cite[Sections~4.6--4.7]{ML}.

If these equivalent statements hold, every such measure $\mu$ supported on a compact quasiconvex set $E$ has generators $Dv_j$ on the unit cube with trace $v_j(x)=\bar\mu x$ and $\|d_E(Dv_j)\|_\infty\to0$. Indeed $E^{\rc}=E$ and we may use the preceding construction. Consequently failure of this generation property gives a negative answer to Morrey's question in that size. The obstructions in Sections~\ref{heat} and~\ref{corner-surgery} have this stronger form. Failure to modify a prescribed sequence alone does not give this implication.

By a result of the third author~\cite[Theorem~2]{Kri99}, if quasiconvexity of smooth integrands can be characterized by the vanishing of a local operator, then every finite rank-one convex integrand is quasiconvex. Here the value of the operator at a matrix depends only on the integrand in an arbitrarily small neighborhood of that matrix. The converse follows by testing the Legendre--Hadamard condition on smooth functions.

In Theorem~\ref{surgery} we require quasiconvexity in \emph{one} connected neighborhood of the whole constraint. This allows test maps for which $A+D\varphi$ ranges far from $A$. If rank-one convexity implied quasiconvexity in a given size, every continuous function quasiconvex in an open neighborhood of a compact quasiconvex set would admit a global quasiconvex extension from a smaller neighborhood. Indeed it is rank-one convex on every segment of rank-one direction contained in the open set, as one sees by using test maps which are piecewise affine on parallel strips and cutting them off near the boundary. The extension argument in Proposition~\ref{MS} applies. Thus a positive answer to Morrey's question in two by two matrices would settle both the extension problem near compact quasiconvex sets and the affine-boundary generation problem in that size. The additional requirement in M\"uller's question is agreement with the prescribed maps off sets of vanishing measure.

For instance, Harris, Kirchheim and Lin~\cite[Theorem~2.4 and Corollary~3.3]{HKL} prove that every homogeneous gradient Young measure supported on the upper triangular matrices is a laminate. The same holds on $\{\det X=0,\ X_{11}>0\}$, after interchanging columns in their result. For compact quasiconvex constraints in either set we can modify the prescribed maps by Theorem~\ref{thm:planepos}\,(i) and (ii). Indeed on a compact subset of the latter set $X_{11}\ge\kappa|X|$ for some $\kappa>0$. Our argument in (ii) also allows the vertex under this bound. For general compact quasiconvex sets in two by two matrices it remains to prove or disprove \eqref{fixed-cost}.

\end{document}